\documentclass[11pt]{article}

\usepackage[utf8]{inputenc}
\usepackage{amsthm,amssymb}
\usepackage{graphicx}
\usepackage{enumerate}
\usepackage{tikz}
\usepackage{pgfplots}
\usepackage{mathrsfs}
\usepackage{braket}
\usepackage[colorinlistoftodos]{todonotes}

\usepackage{latexsym}
\usepackage{amscd}
\usepackage{amsmath}
\usepackage{hyperref}
\usepackage{bm}

\numberwithin{equation}{section}

\theoremstyle{definition} \newtheorem{theorem}{Theorem}[section]
\theoremstyle{definition} \newtheorem*{theorem*}{Theorem}
\theoremstyle{definition} \newtheorem{lemma}[theorem]{Lemma}
\theoremstyle{definition} \newtheorem*{lemma*}{Lemma}
\theoremstyle{definition} \newtheorem{proposition}[theorem]{Proposition}
\theoremstyle{definition} 
\theoremstyle{definition} 
\theoremstyle{definition} \newtheorem{corollary}[theorem]{Corollary}
\theoremstyle{definition} 
\theoremstyle{definition} \newtheorem{example}[theorem]{Example}
\theoremstyle{definition} \newtheorem{definition}[theorem]{Definition}
\theoremstyle{definition} \newtheorem{remark}[theorem]{Remark}

\newcommand{\CC}{\mathbb{C}}
\newcommand{\ZZ}{\mathbb{Z}}
\newcommand{\NN}{\mathbb{N}}

\newcommand{\E}{\mathcal{E}}

\newcommand{\SSSS}{\operatorname{S}}
\newcommand{\Sp}{\operatorname{Sp}}
\newcommand{\SO}{\operatorname{SO}}
\renewcommand{\O}{\operatorname{O}}
\newcommand{\GL}{\operatorname{GL}}

\newcommand{\QFl}{\operatorname{QFl}}
\newcommand{\Fl}{\operatorname{Fl}}

\newcommand{\rank}{\operatorname{rank}}
\newcommand{\fS}{\mathfrak{S}}

\newcommand{\bS}{\overleftarrow{\mathfrak{S}}\hspace{-0.5mm}}

\newcommand{\ann}{\operatorname{ann}}
\newcommand{\spanning}{\textnormal{-span}}

\newcommand{\flags}[2]{\Fl^{#1}_{#2}}

\newcommand{\pflags}[1]{\Fl_{#1}}

\newcommand{\Lflags}[1]{\operatorname{LFl}_{#1}}
\newcommand{\Oflags}[1]{\operatorname{OFl}_{#1}}

\newcommand{\clorb}{C}
\newcommand{\clvar}{Y}

\newcommand{\cell}[1]{C^{\mathsf{#1}}}
\newcommand{\var}[1]{X^{\mathsf{#1}}}
\newcommand{\coh}[1]{R_{\mathsf{#1}}}
\newcommand{\invgrcell}{IGC}
\newcommand{\invgr}{IGX}

\newcommand{\groupType}{{\bm\alpha}}
\newcommand{\symType}{{\bm\tau}}

\newcommand{\Atype}{\text{A}}
\newcommand{\Btype}{\text{B}}
\newcommand{\Ctype}{\text{C}}
\newcommand{\Dtype}{\text{D}}

\newcommand{\AItype}{\text{AI}}
\newcommand{\AIItype}{\text{AII}}
\newcommand{\AIIItype}{\text{AIII}}
\newcommand{\BItype}{\text{BI}}
\newcommand{\CItype}{\text{CI}}
\newcommand{\CIItype}{\text{CII}}
\newcommand{\DItype}{\text{DI}}
\newcommand{\DIIItype}{\text{DIII}}

\newcommand{\permA}{S^{\Atype}}
\newcommand{\permB}{S^{\Btype}}
\newcommand{\permC}{S^{\Ctype}}
\newcommand{\permD}{S^{\Dtype}}
\newcommand{\permX}{S^{\groupType}}
\newcommand{\altX}{W^{\groupType}}
\newcommand{\altY}{W^{\symType}}

\newcommand{\altA}{W^{\Atype}}
\newcommand{\altB}{W^{\Btype}}
\newcommand{\altC}{W^{\Ctype}}
\newcommand{\altD}{W^{\Dtype}}

\newcommand{\AFl}[1]{\flags{\Atype}{#1}}
\newcommand{\BFl}[1]{\flags{\Btype}{#1}}
\newcommand{\CFl}[1]{\flags{\Ctype}{#1}}
\newcommand{\DFl}[1]{\flags{\Dtype}{#1}}

\newcommand{\qflags}[1]{\QFl_{#1}}
\newcommand{\Lqflags}[1]{\operatorname{LQFl}_{#1}}
\newcommand{\Oqflags}[1]{\operatorname{OQFl}_{#1}}
\newcommand{\AQFl}[1]{\qflags{#1}^{\Atype}}
\newcommand{\BQFl}[1]{\qflags{#1}^{\Btype}}
\newcommand{\CQFl}[1]{\qflags{#1}^{\Ctype}}
\newcommand{\DQFl}[1]{\qflags{#1}^{\Dtype}}

\definecolor{darkred}{rgb}{0.7,0,0} % darkred color
\newcommand{\defn}[1]{{\color{darkred}\emph{#1}}}

\newcommand{\id}{\mathsf{id}}
\newcommand{\sort}{\mathrm{sort}}

\newcommand{\sh}{\mathrm{sh}}

\newcommand{\sqf}{\mathrm{sqf}}
\newcommand{\wt}{\mathrm{wt}}

\newcommand{\qquand}{\qquad\text{and}\qquad}
\newcommand{\quand}{\quad\text{and}\quad}

\newcommand{\gammaNC}{\gamma_{\mathsf{nc}}}
\newcommand{\cyc}{\mathrm{cyc}}
\newcommand{\bcyc}{\mathrm{bcyc}}
\newcommand{\dcyc}{\mathrm{dcyc}}
\newcommand{\gammaClosed}{\gamma_{\mathsf{cl}}}

\newcommand{\hs}{\,}
\renewcommand{\neg}{\mathrm{neg}}

\newcommand{\cV}{\mathcal{V}}
\newcommand{\cVX}{\cV^\groupType}
\newcommand{\cVfpf}{\cV_{\mathsf{fpf}}}
\newcommand{\I}{I}
\newcommand{\fkS}{\fS}
\newcommand{\Ifpf}{I_{\mathsf{fpf}}}
\newcommand{\Jfpf}{I^{\mathsf{npf}}_{\mathsf{fpf}}}
\newcommand{\C}{\Omega}
\newcommand{\CX}{\C^\symType}

\newcommand{\iR}{\widehat\cR}
\newcommand{\iRD}{\smash{\underline{\iR}}^\Dtype}
\newcommand{\xleq}{\bfx_{\leq 0}}
\newcommand{\F}{\mathcal{F}}

\newcommand{\eval}{\mathrm{eval}}
\newcommand{\bLambda}{\overleftarrow{\Lambda}\hspace{-0.5mm}}
\newcommand{\bfx}{\mathbf{x}}
\newcommand{\bfz}{\mathbf{z}}
\newcommand{\quot}{\mathsf{quot}}
\newcommand{\cH}{\mathcal{H}}

\newcommand{\ellinv}{\ell_{\mathsf{inv}}}

\newcommand{\cZ}{\mathcal{Z}}
\newcommand{\cR}{\mathcal{R}}
\newcommand{\modu}{\ (\mathrm{mod}\ }
\newcommand{\PP}{\ZZ_{>0}}
\newcommand{\pos}{\mathrm{pos}}
\newcommand{\GammaX}{\Gamma^\symType}

\newcommand{\fpf}{\mathsf{fpf}}
\newcommand{\rev}{{\tt rev}}
\newcommand{\ba}{\begin{aligned}}
\newcommand{\ea}{\end{aligned}}
\newcommand{\bei}{\begin{itemize}}
\newcommand{\eei}{\end{itemize}}
\newcommand{\be}{\begin{equation}}
\newcommand{\ee}{\end{equation}}

\newcommand{\cF}{\Fl}

\newcommand{\Aut}{\mathrm{Aut}}

\newcommand{\cO}{\mathcal{O}}
\newcommand{\cABrion}{\mathcal{W}}
\newcommand{\gammaDense}{\gamma_{\mathsf{dense}}}

\newcommand{\iF}{\widehat F}

\usepackage{bbm}
\usetikzlibrary{arrows.meta}

\newtheorem{mainthm}{Theorem}

\newcommand{\FF}{\mathbb{F}}
\newcommand{\sigmaD}{\sigma_{\Dtype}}
\newcommand{\zVex}{z_{\mathsf{vex}}}
\renewcommand{\part}{\mu}

\usepackage{fullpage}

\begin{document}

\title{Schubert polynomials and weak order for classical symmetric pairs}
\author{
Eric Marberg \\ {\tt eric.marberg@gmail.com}
 \and 
 Brendan Pawlowski \\ {\tt br.pawlowski@gmail.com}
}

\date{}

\maketitle

\begin{abstract}
A clan is a matching on a finite set with signs attached to each isolated vertex. Various families of clans parametrize the $K$-orbits in $G/B$ for  classical symmetric pairs $(G,K)$.
This paper introduces a uniform definition of clan Schubert polynomials and Stanley symmetric functions when $G$ is a general linear group, special orthogonal group, or symplectic group.  We characterize these polynomials (outside type AIII) by a geometric stability property.
We also derive explicit formulas for the polynomials indexed by noncrossing clans using Richardson varieties and back-stable Schubert polynomials. These formulas lead to various symmetric function identities, which yield tableau formulas for weighted counts of maximal paths in the weak order graphs of all classical symmetric pairs. Finally, we show how to recover various families of involution Schubert polynomials and Stanley symmetric functions from our constructions. As applications, we obtain some enumerative results for involution words, resolving several conjectures. 
\end{abstract}

\tableofcontents

\section{Introduction}

This work studies \defn{Schubert polynomials}
for symmetric pairs $(G,K)$ in the classical types listed in Table~\ref{vv-fig}. 
We identify families of polynomials (or more precisely, formal power series), uniquely determined by a stability property outside type AIII, that represent the cohomology classes of the closures of the $K$-orbits in the flag variety $G/B$. Such polynomials have been considered previously when $G=\GL(n)$, but are new in the other types.

The objects of interest have a uniform construction that follows 
from a general cohomology formula of Brion \cite{Brion2001}.
The main novelty of our work is to identify
explicit formulas in certain \defn{noncrossing} cases
for each type. These are analogous to the simple formulas for 
\defn{vexillary Schubert polynomials} in classical Schubert calculus.

\subsection{Motivation}
\label{mot-sect}

Before discussing our main results more precisely, 
we explain some enumerative applications
that serve as motivation.

Fix a positive integer $n$. 
Write $\altA_n=S_n$, $\altB_n$, and $\altD_n$ for the 
classical Weyl groups (see Section~\ref{sch-prelim-sect} for the definitions) and let $w^\Atype_0$, $w^\Btype_0$, and $w^\Dtype_0$ 
denote their longest elements. 
(Type C is omitted in this discussion since it coincides with type B at the Weyl group level.)
In the usual one-line notation for these groups, we have 
\be\label{longest-eq}
w^\Atype_0 = n\cdots 321,\qquad
w^\Btype_0 = \bar 1\bar 2\bar 3\cdots \bar n,
\qquand
w^\Dtype_0 = \begin{cases}
\bar 1\bar 2\bar 3\cdots \bar n&\text{if $n$ is even},\\
 1\bar 2\bar 3\cdots \bar n&\text{if $n$ is odd}.
\end{cases}
\ee
 There are elegant product formulas for the number of reduced words 
 for these elements, which we now review.
 
 For each type $\groupType \in \{\Atype, \Btype,\Dtype\}$
let $\cR^\groupType(w)$ 
be the set of reduced words for $w \in \altX_n$.
A variant of this set is relevant for type D.
Write the Coxeter generators for $\altD_n$ when $n\geq 2$ as 
\[t_{-1} = (1,-2)(-1,2)\quand t_i = (i,i+1)(-i,-i-1)\text{ for $i=1,2,\dots,n-1$},
\] 
taking the relevant generating set to be empty when $n=1$.
We view the elements of $\cR^\Dtype(w)$ as minimal-length
 sequences $a=(a_1,a_2,\dots,a_k)$ with
\[a_i \in \{-1,1,2,\dots,n-1\}\quand w=t_{a_1}t_{a_2}\cdots t_{a_k} \in \altD_n.\]
Define $\underline a = (|a_1|,|a_2|,\dots,|a_k|)$ and set 
$\underline\cR^\Dtype(w) = \bigl\{\underline a : a \in \cR^\Dtype(w)\bigr\}$.
Then it holds that
\[
\ba
|\cR^\Atype(w^\Atype_0)| &=\frac{\tbinom{n}{2}!}{1^{n-1}\cdot 3^{n-2}\cdot 5^{n-3}\cdots (2n-5)^2 \cdot (2n-3)^1},
\\[-12pt]\\
|\cR^\Btype(w^\Btype_0)| &=\frac{(n^2)!}{1^1 \cdot 2^2\cdot 3^3\cdots (n-1)^{n-1}\cdot  n^n \cdot (n+1)^{n-1} \cdots (2n-3)^3\cdot (2n-2)^2 \cdot (2n-1)^1},
\\[-12pt]\\
|\underline\cR^\Dtype(w^\Dtype_0)|&=\frac{(n^2-n)!}{
1^1 \cdot 2^2\cdots (n-2)^{n-2}\cdot (n-1)^{n-1}\cdot  n^{n-1} \cdot (n+1)^{n-2} \cdots (2n-3)^2 \cdot (2n-2)^1
}.
\ea
\]
Stanley \cite{Stanley} proved the first identity and conjectured the second,
which Haiman proved  in 
\cite[Thm.~5.12]{Haiman}. The third identity is due to Billey and Haiman
\cite[Prop.~3.9]{billey-haiman}.
Experts will recognize these product expressions as instances of the \defn{hook length formula} for the number $f^\lambda$ of standard tableaux of shape $\lambda$. In this notation, the three formulas may be compactly written as
\be
|\cR^\Atype(w^\Atype_0)| =f^{(n-1,\dots,3,2,1)},
\qquad
|\cR^\Btype(w^\Btype_0)| =f^{(n^n)},
\qquand
|\underline\cR^\Dtype(w^\Dtype_0)|=f^{(n^{n-1})}.
\ee
Bijective proofs of these formulas appear in \cite{EG,Haiman} (see also \cite[Props.~3.3 and 3.9]{billey-haiman}).

This article arose from our interest 
in proving similar enumerative identities 
for two different analogues of reduced words.
To explain the first of these,
suppose $W$ is a Coxeter group with simple generators
$\{s_i\}_{i \in I}$ and length function $\ell : W\to \{0,1,2,\dots\}$.
The \defn{Demazure product} of $W$ is the associative operation $\circ : W\times W \to W$ 
that has $s_i \circ s_i = s_i$ for each $i \in I$
and $v\circ w = vw $ for each $v,w \in W$ with $\ell(vw) =\ell(v) + \ell(w)$.
An \defn{involution word} for $z=z^{-1} \in W$ 
is a minimal-length sequence $(a_1,a_2,a_3,\dots,a_k)$ with $a_i \in I$ and 
$z=
s_{a_k}\circ \cdots \circ s_{a_3}\circ s_{a_2} \circ s_{a_1}\circ s_{a_2}\circ s_{a_3}\circ\cdots \circ s_{a_k}.
$
 The term ``involution word'' comes from \cite{HMP1},
 but the same definition has appeared under different names, using slightly different conventions, in several places
 \cite{CJW,HH,HuZhang1, HuZhang2,H2,RichSpring}.
 
  For each $\groupType \in \{\Atype, \Btype,\Dtype\}$
let $\iR^\groupType(z)$ 
be the set of involution words for $z=z^{-1} \in \altX_n$,
 and define \[\iRD(z) = \Bigl\{\underline a : a \in \iR^\Dtype(z)\Bigr\}.\]
 Each of the long elements $w^\groupType_0$ is an involution, and the sets 
 $\iR^\Atype(w^\Atype_0)$, $\iR^\Btype(w^\Btype_0)$, and $\iRD(w^\Dtype_0)$
 are again in bijection with certain families of standard tableaux.
 To state things precisely,
let $m$ be the odd element of $\{n-1,n\}$, and for each integer $k\geq 0$ define
\[
\ba
 \Delta(2k)&=
2^1 \cdot 4^2\cdots (2k-2)^{k-1}\cdot (2k)^{k}\cdot (2k+2)^{k-1} \cdots (4k-4)^2\cdot (4k-2)^1,
\\[-10pt]\\
\Delta(2k+1)&=2^1 \cdot 4^2\cdots (2k-2)^{k-1}\cdot (2k)^{k}\cdot (2k+2)^{k}\cdot (2k+4)^{k-1} \cdots (4k-2)^2\cdot (4k)^1,
\ea
\] 
interpreting $\Delta(0)=\Delta(1)=1$.
If $\lambda$ and $\mu$ are both partitions then write $f^{(\lambda,\mu)}= \binom{|\lambda|+|\mu|}{|\lambda|} f^\lambda f^\mu$ for the number of standard bitableaux of shape $(\lambda,\mu)$. Finally, set $r = \lfloor \frac{n-1}{2}\rfloor$ and $s = \lceil \frac{n-1}{2}\rceil$.
The following theorem is one application of our main results.

\begin{mainthm}[{See Corollary~\ref{size-cor} and Theorem~\ref{size-cor2}}]
\label{main1}
It holds that
\[
\ba
|\iR^\Atype(w^\Atype_0)| &=\frac{\lfloor n^2/4\rfloor!}{1^{n-1} \cdot 3^{n-3} \cdot 5^{n-5}\cdots m^{n-m}} 
&&= f^{((r,\dots,3,2,1),(s,\dots,3,2,1))},
\\[-12pt]\\
|\iR^\Btype(w^\Btype_0)| &=\frac{\tbinom{n+1}{2}!}{1^{n}\cdot 3^{n-1}\cdot 5^{n-2}\cdots (2n-3)^2 \cdot (2n-1)^1}
&&= f^{(n,\dots,3,2,1)},
\\[-12pt]\\
|\iRD(w^\Dtype_0)|&=\frac{\lfloor n^2/2\rfloor!}{1^{n-1} \cdot 3^{n-3}\cdot 5^{n-5} \cdots m^{n-m} \cdot \Delta(n)}
&&=
f^{(n , \dots,3 , 2, 1)\ominus \lceil n/2\rceil},
\ea
\]
where $\lambda \ominus b$ means the partition $\lambda $ with its last part of size $b$ removed.
\end{mainthm}

Actually, only the type D identity in this theorem is new.
This was conjectured in our paper \cite{MP2019},
which proved the type B identity.
This, in turn, was itself conjectured in our work with Hamaker \cite{HMP1}, which first proved the type A identity. 

There is a tableau formula for $|\iR^\Atype(z)|$ when $z$ is any \defn{vexillary} involution in $S_n$, and the results 
 in \cite{HMP4} provide a bijective proof of these identities. While the proof of the formula for $|\iR^\Btype(w^\Btype_0)|$ in \cite{MP2019}
is bijective, the argument is quite elaborate and does not generalize to other signed involutions. The methods in this paper are algebraic and geometric rather than bijective, but they give formulas for 
$|\iR^\Btype(z)|$ and $|\iRD(z)|$ in a wider range of cases than previously known; see Section~\ref{invword-sect}.

Our other enumerative applications concern the \defn{weak order graph} associated to a symmetric pair $(G,K)$ in \cite{Brion2001}.
Here, we let $G$ be one of the classical groups $\GL(n)$, $\SO(n)$, or $\Sp(n)$ defined over the complex numbers $\CC$, with $n$ even in the symplectic case.
Choose a Borel subgroup $B\subseteq G$ along with a holomorphic involution of $G$, and let $K$ be the subgroup of fixed points of that involution. Then $K$ acts on the flag variety $G/B$ with finitely many orbits. This set of orbits has a directed graph structure
with edges labeled by simple generators of the corresponding Weyl group.

The details of this construction are reviewed in 
Section~\ref{clan-sch-sect}.
Each directed path in the resulting \defn{weak order graph}
determines a reduced expression for an element of the Weyl group,
and the elements that correspond to the directed paths 
from a given orbit $\cO$ to the unique dense $K$-orbit determine the Schubert expansion
of the cohomology class of the closure $\overline{\cO}$.

Our results let us compute exact formulas for the number of maximal directed
paths in several weak order graphs. These counts, surprisingly, also correspond to families of standard tableaux. For example, 
fix integers $p,q \geq0$ and let $\delta(n) = (n,\dots,3,2,1)$. Consider the partitions \[
\eta=(\underbrace{\lfloor p/2\rfloor,\dots,\lfloor p/2\rfloor}_{\lceil q/2\rceil\text{ parts}}),
\quad
 \kappa=(\underbrace{\lceil p/2\rceil,\dots, \lceil p/2\rceil}_{\lfloor q/2\rfloor\text{ parts}}),
 \quad
 \delta_F = \delta(\lfloor n/2\rfloor),
 \quand
 \delta_C= \delta(\lceil n/2\rceil).
 \]

\begin{mainthm}[{See Theorem~\ref{closed-thm} and Corollary~\ref{size-cor}}]
\label{main2}
The number of maximal directed paths  in the weak order graph of $(G,K)$
is given (in the following non-exhaustive list of cases) by 
\[
\begin{cases}
f^{(\delta_F,\delta_C)}&\text{when $(G,K)=(\GL(n+1), \O(n+1))$, or} 
\\
&\text{when $(G,K)=(\GL(n+2), \Sp(n+2))$ with $n$ even;} 
\\[-12pt]\\
2^{  \lfloor (n+1)/2\rfloor}  f^{(\delta_F,\delta_C)}
&\text{when $(G,K)=(\GL(n+1), \GL(\lceil \frac{n+1}{2}\rceil)\times \GL(\lfloor \frac{n+1}{2}\rfloor))$;}
\\[-12pt]\\
f^{(\eta,\kappa)}&
\text{when $(G,K)=(\SO(p+q),\SSSS(\O(p) \times \O(q)))$ with $p+q $ odd, or} \\
&\text{when $(G,K)=(\Sp(p+q),\Sp(p) \times \Sp(q))$ with $p$ and $q $ both  even.}
\end{cases}
\]
\end{mainthm}

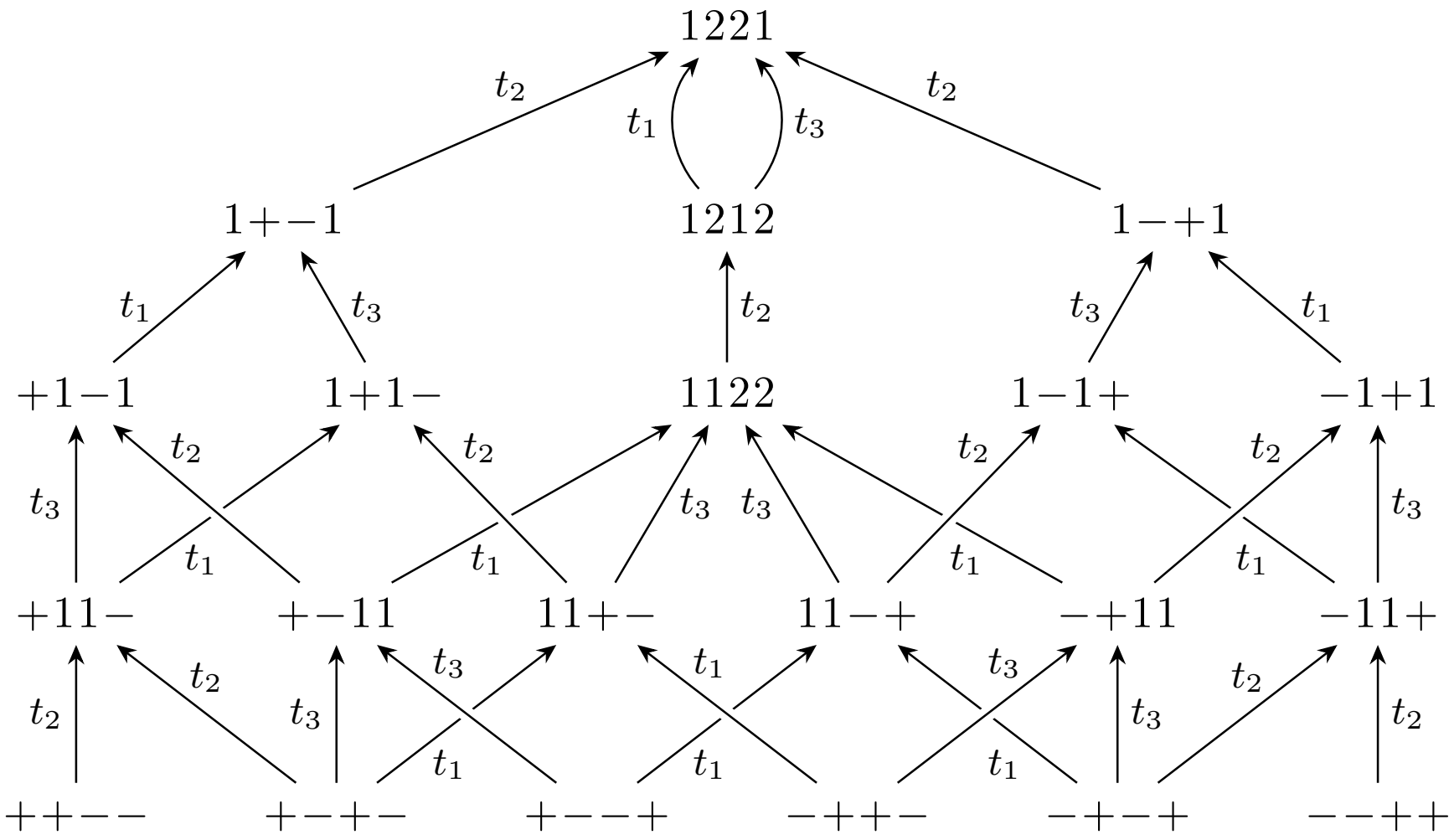
\begin{figure}
\begin{center}
\begin{tikzpicture}[
  x=0.75pt,y=0.75pt,
  orbital/.style={inner xsep=1.5pt,inner ysep=2.3pt,outer sep=.7pt,
                  font=\fontsize{10}{12}\selectfont,
                  text height=7pt,text depth=1pt},
  pair name/.style={inner sep=0pt,font=\fontsize{10}{12}\selectfont},
  order edge/.style={line width=.48pt,-{Stealth[length=4.4pt,width=3.7pt]}},
  overpass/.style={preaction={draw=white,line width=3.4pt,-}},
  edge name/.style={inner sep=0pt,outer sep=0pt,
                    font=\fontsize{9}{10.5}\selectfont}
]

\def\AIIIword#1{\ifx#1\relax\else
  \mathord{#1}\mkern1mu\expandafter\AIIIword\fi}
\newcommand{\AIIIclan}[4]{%
  \node[orbital] (#1) at (#2,#3) {$\AIIIword#4\relax\mkern-1mu$};}

\newcommand{\AIIIedge}[5][]{%
  \draw[order edge,#1] (#2) -- node[edge name,#5] {$t_{#4}$} (#3);}

\AIIIclan{A}{-195}{0}{++--}
\AIIIclan{B}{-117}{0}{+-+-}
\AIIIclan{C}{ -39}{0}{+--+}
\AIIIclan{D}{  39}{0}{-++-}
\AIIIclan{E}{ 117}{0}{-+-+}
\AIIIclan{F}{ 195}{0}{--++}

\AIIIclan{G}{-195}{60}{+11-}
\AIIIclan{H}{-117}{60}{+-11}
\AIIIclan{I}{ -39}{60}{11+-}
\AIIIclan{J}{  39}{60}{11-+}
\AIIIclan{K}{ 117}{60}{-+11}
\AIIIclan{L}{ 195}{60}{-11+}

\AIIIclan{M}{-195}{126}{+1-1}
\AIIIclan{N}{-103}{126}{1+1-}
\AIIIclan{O}{   0}{126}{1122}
\AIIIclan{P}{ 103}{126}{1-1+}
\AIIIclan{Q}{ 195}{126}{-1+1}

\AIIIclan{R}{-133}{178}{1+-1}
\AIIIclan{S}{   0}{178}{1212}
\AIIIclan{T}{ 133}{178}{1-+1}
\AIIIclan{U}{   0}{236}{1221}

\AIIIedge{A}{G}{2}{midway,left=3pt}
\AIIIedge{B}{G}{2}{midway,above=5pt}
\AIIIedge{B}{H}{3}{midway,left=3pt}
\AIIIedge{E}{K}{3}{midway,right=3pt}
\AIIIedge{E}{L}{2}{midway,above=5pt}
\AIIIedge{F}{L}{2}{midway,right=3pt}
\AIIIedge{B}{I}{1}{pos=.23,xshift=7pt,yshift=-3pt}
\AIIIedge{C}{J}{1}{pos=.23,xshift=7pt,yshift=-3pt}
\AIIIedge{E}{J}{1}{pos=.23,xshift=-7pt,yshift=-3pt}
\AIIIedge[overpass]{C}{H}{3}{pos=.77,xshift=7pt,yshift=3pt}
\AIIIedge[overpass]{D}{I}{1}{pos=.77,xshift=7pt,yshift=3pt}
\AIIIedge[overpass]{D}{K}{3}{pos=.77,xshift=-7pt,yshift=3pt}

\AIIIedge{G}{M}{3}{midway,left=3pt}
\AIIIedge{G}{N}{1}{pos=.23,xshift=7pt,yshift=-3pt}
\AIIIedge[overpass]{H}{M}{2}{pos=.77,xshift=7pt,yshift=3pt}
\AIIIedge{H}{O}{1}{pos=.23,xshift=7pt,yshift=-3pt}
\AIIIedge[overpass]{I}{N}{2}{pos=.77,xshift=7pt,yshift=3pt}
\AIIIedge{I}{O}{3}{midway,right=4pt}
\AIIIedge{J}{O}{3}{midway,left=4pt}
\AIIIedge{K}{O}{1}{pos=.23,xshift=-7pt,yshift=-3pt}
\AIIIedge[overpass]{J}{P}{2}{pos=.77,xshift=-7pt,yshift=3pt}
\AIIIedge{L}{P}{1}{pos=.23,xshift=-7pt,yshift=-3pt}
\AIIIedge[overpass]{K}{Q}{2}{pos=.77,xshift=-7pt,yshift=3pt}
\AIIIedge{L}{Q}{3}{midway,right=3pt}

\AIIIedge{M}{R}{1}{midway,left=6pt}
\AIIIedge{N}{R}{3}{midway,right=4pt}
\AIIIedge{O}{S}{2}{midway,right=3pt}
\AIIIedge{P}{T}{3}{midway,left=4pt}
\AIIIedge{Q}{T}{1}{midway,right=6pt}

\AIIIedge{R}{U}{2}{midway,above=4.5pt}
\AIIIedge{T}{U}{2}{midway,above=4.5pt}
\draw[order edge] (S) to[bend left=42] node[edge name,midway,left=3pt] {$t_{1}$} (U);
\draw[order edge] (S) to[bend right=42] node[edge name,midway,right=3pt] {$t_{3}$} (U);
\end{tikzpicture}%
\end{center}
\caption{Weak order graph for $(G,K)=(\GL(4),\,\GL(2)\times\GL(2))$ (type AIII). 
The vertices are all standard $(2,2)$-clans (see Section~\ref{clans-flags-sect}) and the parameters used in Theorem~\ref{main2} are $n=3$, $\delta_F=(1)$, and $\delta_C=(2,1)$.
A patient reader can count the maximal directed paths starting from each of the six bottom vertices. Proceeding from left to right, this shows that the total number of maximal directed paths is $2 + 8 + 6 +6 + 8 + 2 = 32$,
which is equal to $4 = 2^{\lfloor (n+1)/2\rfloor}$ times $8=f^{(\delta_F,\delta_C)}$.
}\label{fig-AIII}
\end{figure}

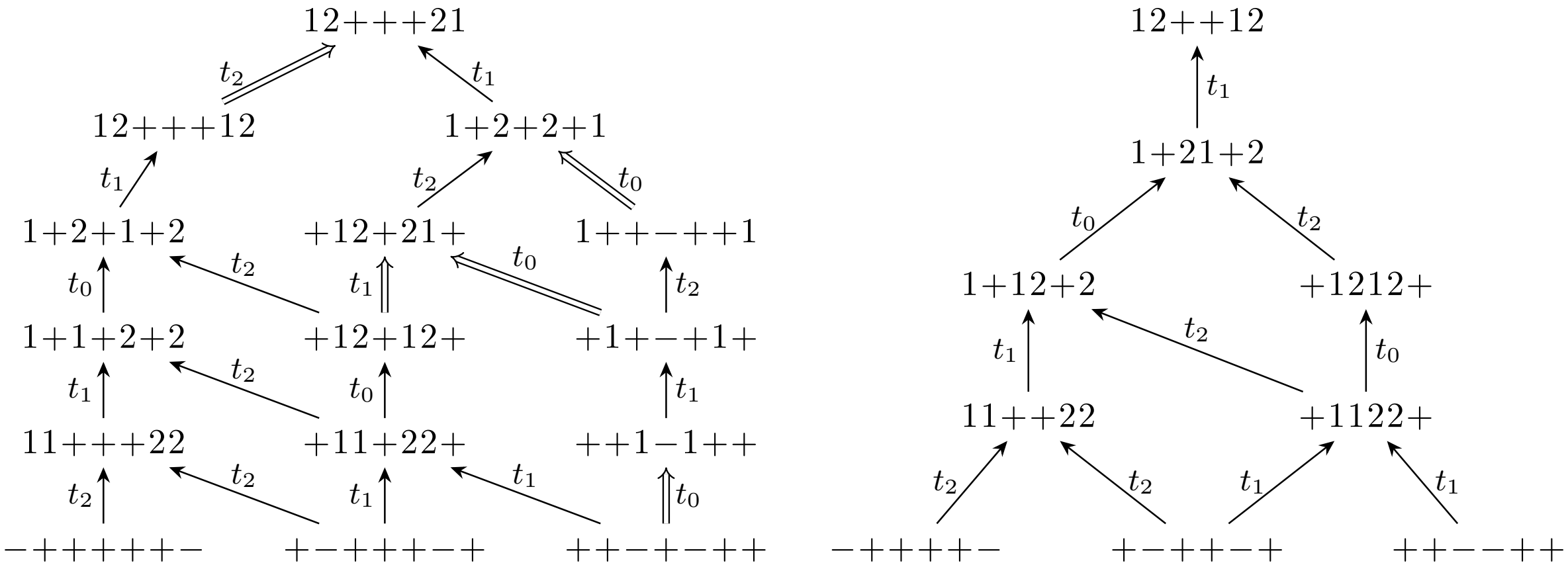
\begin{figure}
\begin{center}
\begin{tikzpicture}[
  x=1pt,y=1pt,
  orbital/.style={inner xsep=1.3pt,inner ysep=2.3pt,outer sep=.7pt,
                  font=\fontsize{10}{12}\selectfont,
                  text height=7pt,text depth=1pt},
  pair name/.style={inner sep=0pt,font=\fontsize{10}{12}\selectfont},
  order edge/.style={line width=.48pt,-{Stealth[length=4.4pt,width=3.7pt]}},
  degree two/.style={line width=.44pt,double distance=1.25pt,
                     -{Implies[length=5.3pt,width=5.8pt]}},
  edge name/.style={midway,inner sep=.65pt,outer sep=0pt,
                    font=\fontsize{9}{10.5}\selectfont}
]
\def\WOword#1{\ifx#1\relax\else
  \mathord{#1}\mkern1mu\expandafter\WOword\fi}
\newcommand{\WOclan}[4]{%
  \node[orbital] (#1) at (#2,#3) {$\WOword#4\relax\mkern-1mu$};}

\newcommand{\WOarrow}[5][order edge]{%
  \draw[#1] (#2) -- node[edge name,#5] {$t_{#4}$} (#3);}

\begin{scope}[x=80pt,y=30pt]
  \WOclan{B00}{-1}{0}{-+++++-}
  \WOclan{B01}{ 0}{0}{+-+++-+}
  \WOclan{B02}{ 1}{0}{++-+-++}
  \WOclan{B10}{-1}{1}{11+++22}
  \WOclan{B11}{ 0}{1}{+11+22+}
  \WOclan{B12}{ 1}{1}{++1-1++}
  \WOclan{B20}{-1}{2}{1+1+2+2}
  \WOclan{B21}{ 0}{2}{+12+12+}
  \WOclan{B22}{ 1}{2}{+1+-+1+}
  \WOclan{B30}{-1}{3}{1+2+1+2}
  \WOclan{B31}{ 0}{3}{+12+21+}
  \WOclan{B32}{ 1}{3}{1++-++1}
  \WOclan{B40}{-.75}{4}{12+++12}
  \WOclan{B41}{ .50}{4}{1+2+2+1}
  \WOclan{B50}{ 0}{5}{12+++21}

  \WOarrow{B00}{B10}{2}{left=2pt}
  \WOarrow{B01}{B10}{2}{above=1.7pt}
  \WOarrow{B01}{B11}{1}{left=2pt}
  \WOarrow{B02}{B11}{1}{above=1.7pt}
  \WOarrow[degree two]{B02}{B12}{0}{right=2pt}

  \WOarrow{B10}{B20}{1}{left=2pt}
  \WOarrow{B11}{B20}{2}{above=1.7pt}
  \WOarrow{B11}{B21}{0}{left=2pt}
  \WOarrow{B12}{B22}{1}{right=2pt}

  \WOarrow{B20}{B30}{0}{left=2pt}
  \WOarrow{B21}{B30}{2}{above=1.7pt}
  \WOarrow[degree two]{B21}{B31}{1}{left=2pt}
  \WOarrow[degree two]{B22}{B31}{0}{above=3.6pt}
  \WOarrow{B22}{B32}{2}{right=2pt}

  \WOarrow{B30}{B40}{1}{left=2.8pt}
  \WOarrow{B31}{B41}{2}{left=4pt}
  \WOarrow[degree two]{B32}{B41}{0}{right=5.7pt}
  \WOarrow[degree two]{B40}{B50}{2}{left=8.9pt}
  \WOarrow{B41}{B50}{1}{right=4pt}
\end{scope}

\begin{scope}[xshift=231pt,x=80pt,y=37.5pt]
  \WOclan{C00}{-1}{0}{-++++-}
  \WOclan{C01}{ 0}{0}{+-++-+}
  \WOclan{C02}{ 1}{0}{++--++}
  \WOclan{C10}{-.60}{1}{11++22}
  \WOclan{C11}{ .60}{1}{+1122+}
  \WOclan{C20}{-.60}{2}{1+12+2}
  \WOclan{C21}{ .60}{2}{+1212+}
  \WOclan{C30}{0}{3}{1+21+2}
  \WOclan{C40}{0}{4}{12++12}

  \WOarrow{C00}{C10}{2}{left=3pt}
  \WOarrow{C01}{C10}{2}{right=3.7pt}
  \WOarrow{C01}{C11}{1}{left=3.7pt}
  \WOarrow{C02}{C11}{1}{right=3pt}

  \WOarrow{C10}{C20}{1}{left=2pt}
  \WOarrow{C11}{C20}{2}{above=2pt}
  \WOarrow{C11}{C21}{0}{right=2pt}

  \WOarrow{C20}{C30}{0}{left=3.7pt}
  \WOarrow{C21}{C30}{2}{right=3.7pt}
  \WOarrow{C30}{C40}{1}{right=2pt}
\end{scope}
\end{tikzpicture}%
\end{center}
\caption{Weak order graphs when $(G,K)$ is $(\SO(7),\,\SSSS(\O(5)\times\O(2)))$ (left, type BI) and $(\Sp(6),\,\Sp(4)\times\Sp(2))$ (right, type CII). 
The vertices on the left and right are respectively all symmetric $(5,2)$-clans and strict symmetric $(4,2)$-clans (see Section~\ref{op-sect}).
In both cases the Weyl group is $\altB_3=\altC_3$, whose simple generators are $t_0=(-1,1)$, $t_1=(1,2)(-1,-2)$, and $t_2=(2,3)(-2,-3)$. 
The type BI graph has $10 = \binom{5}{2}$ maximal chains, which is the number of standard bitableaux of shape $((2),(3))= (\eta,\kappa)$ for $(p,q)=(5,2)$.
The doubled arrows in this graph indicate degree 2 edges; edge degrees are irrelevant to the path count. 
The type CII graph has $6=\binom{4}{2}$
maximal chains, which is the number of standard bitableaux of shape $((2),(2))= (\eta,\kappa)$ for $(p,q)=(4,2)$.
}\label{fig-BC}
\end{figure}

Figures~\ref{fig-AIII} and \ref{fig-BC} show examples of weak order graphs that are small enough for the path counts in this theorem to be confirmed by direct inspection.
The $G=\GL$ cases of Theorem~\ref{main2} follow from earlier work \cite{BurksPawlowski,HMP1}. Theorem~\ref{closed-thm} (via Table~\ref{enum-fig}) actually derives a closed tableau formula for the  
(weighted) count of the maximal directed paths  in the weak order graph
of every classical symmetric pair $(G,K)$ in Table~\ref{vv-fig}. This statement involves some additional notation, which we omit in this introduction for brevity.
The connection between directed path counts and tableaux is mysterious,
since we are not aware of any simple relationship between the relevant weak order graphs
and known graph structures on tableaux.
It would be interesting to find an explanation of this phenomenon, as well as  bijective proofs of the corresponding identities.

\subsection{Overview}

We now summarize this article's main results, which give the theorems in the previous section as corollaries.
These statements concern the cohomology classes of $K$-orbit closures
for the following classical symmetric pairs $(G,K)$.

Write 
$\groupType\in\{\Atype,\Btype,\Ctype,\Dtype\}$
for the
type of $G \in \{\GL(n), \SO(2n+1),\Sp(2n),\SO(2n)\}$ and 
let 
\[ \symType \in \{\AItype,\AIItype,\AIIItype,\BItype,\CItype,\CIItype,\DItype,\DIIItype\}\] denote the type of
$(G,K)$ as in Table~\ref{vv-fig}. In all eight cases one can index the orbits by
certain \defn{clans} (see Table~\ref{clan-fig} and Theorem~\ref{clan-thm}). 
A clan is a matching of a
finite totally ordered set, with a sign attached to each isolated vertex.
We can write a clan as a word $(c_1,c_2,\dots,c_N)$ where each $c_i$ is an integer or a sign $\pm$.
Any integer that appears as a letter must occur exactly twice, so that matching integers indicate the blocks of the relevant matching.

Let $\clvar_\gamma^\symType$ be the closure of the orbit indexed by a clan
$\gamma$. Form a subset $\cABrion^\symType(\gamma)$ of the Weyl group
by multiplying successive edge labels along each directed path from
$\gamma$ to the dense orbit in the weak order graph.
Every reduced word for $w\in\cABrion^\symType(\gamma)$ labels such a path,
and the number $d_\gamma^\symType(w)$ of degree two edges in the path is
independent of the reduced word. Brion's formula \cite{Brion2001} (see Theorem~\ref{brion-thm}) gives the cohomology class expansion
\be\label{brion-eq0}\textstyle
 [\clvar_\gamma^\symType]=
 \sum_{w\in\cABrion^\symType(\gamma)} 2^{d_\gamma^\symType(w)}[X_{w^{-1}}^\groupType] \in H^*(\Fl_n^\groupType).
\ee
Here $\Fl_n^\groupType \cong G/B$ denotes the flag variety of $G$
 and $X_{w}^\groupType\subseteq \Fl^\groupType_n$ denotes the Schubert variety of $w \in \altX_n$. When $\symType \in \{ \AItype,\AIItype\}$, 
we construct $\clvar_\gamma^\symType$ in a nonstandard flag variety $\tilde \Fl_n$ (see Section~\ref{A-rem}), and so to interpret \eqref{brion-eq0}  one should identify
the integral cohomology rings $H^*(\Fl_n^\Atype)\cong H^*(\tilde \Fl_n)$.

Replacing each Schubert class on the right side of \eqref{brion-eq0} by the corresponding \defn{Schubert polynomial} or \defn{Stanley symmetric function} (see Section~\ref{sch-prelim-sect}) suggests the definitions
\[\textstyle
 {\widehat \fS}_\gamma^\symType =
 \sum_{w\in\cABrion^\symType(\gamma)}2^{d_\gamma^\symType(w)}
        \fS_{w^{-1}}^\groupType
 \qquad\text{and}\qquad
 \iF_\gamma^\symType =
 \sum_{w\in\cABrion^\symType(\gamma)}2^{d_\gamma^\symType(w)} F_{w^{-1}}^\groupType .
\]
These \defn{clan Schubert polynomials} and \defn{clan Stanley symmetric functions} can be explicitly evaluated using the descriptions of  $\cABrion^\symType(\gamma)$ and $d_\gamma^\symType$ available in 
\cite{CJW,HM,M2025}. Both objects have been previously 
studied in the types $\symType \in \{\AItype,\AIItype,\AIIItype\}$ that have $G=\GL(n)$ (see, e.g., \cite{BurksPawlowski,HMP1,WyserYong0,WyserYong}).

Outside type AIII, one 
can distinguish ${\widehat \fS}_\gamma^\symType$ among the many
polynomials representing $[Y_\gamma^\symType]$ 
by a stability property.
Specifically, we may characterize ${\widehat \fS}_\gamma^\symType$
by requiring it to represent the cohomology class
of a relevant orbit closure
 in a sequence of larger flag varieties.
To state things precisely, set $\gamma_0=\gamma$ and  for each integer $m > 0$ form a new clan $\gamma_m$ by the formula
\[
 \gamma_m:=
 \begin{cases} (a_1,a_2,\dots,a_m,\gamma,a_m,\dots,a_2,a_1)
   &\text{if } \symType\in\{\AItype,\AIIItype,\BItype,\CItype,\DItype\},
   \\
   (a_1,b_1,a_2,b_2,\dots,a_m,b_m,\gamma,a_m,b_m,\dots,a_2,b_2,a_1,b_1)
   &\text{if } \symType\in\{\AIItype,\CIItype,\DIIItype\},
   \end{cases}
\]
where $a_i$ and $b_i$ are distinct integers not occurring in the one-line representation of $\gamma$.
Let $\coh{\groupType}$ be the ring generated by the Schubert polynomials for type $\groupType \in \{\Atype,\Btype,\Ctype,\Dtype\}$.
There is a distinguished homomorphism
$\rho_{n}^\groupType : \coh{\groupType} \to H^*(\Fl_n^\groupType)$
sending the Schubert polynomial of each $w\in \altX_n$ to the corresponding Schubert class in the integral cohomology ring (see Section~\ref{sch-prelim-sect}).
%We assume $\symType\neq\AIIItype$ below.

\begin{mainthm}[{See Theorem~\ref{clan-sch-thm}}] 
If $\symType\neq\AIIItype$, then
${\widehat \fS}_\gamma^\symType$ is the unique element of  $\coh{\groupType}$  satisfying
\[
 \rho_{n+km}^\groupType({\widehat \fS}_\gamma^\symType)=[Y_{\gamma_m}^\symType] \in H^*(\Fl_{n+km}^\groupType)
 \quad\text{for all }m\geq 0,
\]
where $k =1$ for $\symType \in \{\AItype,\BItype,\CItype,\DItype\}$ and $k=2$ for $\symType\in\{\AIItype,\CIItype,\DIIItype\}$.
\end{mainthm}

When
$\symType\in\{\AItype,\AIItype\}$, this result follows from work
of Wyser and Yong~\cite{WyserYong}.
The key fact underlying this theorem is that passing from $\gamma$ to $\gamma_m$ replaces
each summand index $w$ in Brion's formula by $w\times 1^{km}$, with the same coefficient.
Both ${\widehat \fS}_\gamma^\symType$ and $\iF_\gamma^\symType$
are therefore unchanged. For type AIII, the same operation preserves the
relevant Stanley symmetric function but can change the Schubert polynomial
(see Remark~\ref{a3-remk}).

Theorem~\ref{clan-sch-thm} lets us verify formulas for ${\widehat \fS}_\gamma^\symType$
by checking them in cohomology in all sufficiently large ranks.
We use this to derive identities for 
clan Schubert polynomials and clan Stanley symmetric functions indexed by
\defn{noncrossing} clans, in which no two pairs
occur in the relative order $a,b,a,b$ in the one-line representation.

In types AIII, CI, and DIII,
results of Wyser~\cite{Wyser2012,Wyser2013} let us identify the orbit closure of each noncrossing clan  as a 
Richardson variety, and then prove that ${\widehat \fS}_\gamma^\symType$ is a product
of two Schubert polynomials.
In types $\BItype$, $\CIItype$, and $\DItype$, the
orbit closure of a noncrossing clan is the intersection of an isotropic flag variety with a
single type A inverse Grassmannian Schubert variety. Using this fact, we show in Theorem~\ref{thm:symmetric-case} that
${\widehat \fS}_\gamma^\symType$ is a specialization of a
\defn{back-stable Schubert polynomial}.
These results have the following consequences for clan Stanley symmetric functions.

\begin{mainthm}[{See Theorem~\ref{cR-cor}}]
\label{main3}
For each noncrossing clan \(\gamma\) in these six types, it holds that
\[
 \iF_\gamma^\symType =
 \begin{cases}
  s_\lambda s_\mu &\text{if }\symType=\mathrm{AIII},\\
  Q_\lambda Q_\mu &\text{if }\symType=\mathrm{CI},\\
  P_\lambda P_\mu &\text{if }\symType=\mathrm{DIII},\\
  S_\lambda &\text{if }\symType\in\{\mathrm{BI},\mathrm{CII},\mathrm{DI}\}
 \end{cases}
\]
for certain partitions $\lambda$ and $\mu$ depending on $\gamma$ and $\symType$.
\end{mainthm}

Here $s_\lambda$ denotes the usual \defn{Schur function}, $P_\lambda$ and
$Q_\lambda$ are the \defn{Schur $P$- and $Q$-functions}, and $S_\lambda$ is the \defn{Schur $S$-function} obtained from $s_\lambda$ by 
applying the ring homomorphism that sends $s_{(r)} \mapsto Q_{(r)}$ for all $r>0$.

Theorem~\ref{closed-thm} gives a similar formula for the sum 
$\sum_\gamma \iF_\gamma^\symType$ over the clan indices of all closed orbits in the weak order graph. 
One can extract the path counts in Theorem~\ref{main2} from this result.
To count involution words as in Theorem~\ref{main1},
we consider (a generalization of) the following notion of \defn{involution Stanley symmetric functions} for classical groups.

For each $z=z^{-1}\in \altX_n$ let 
$ \iF^\groupType_z=\sum_{w} F_{w^{-1}}^\groupType$ where the sum is over the shortest
elements $w\in \altX_n$ with $z=w\circ w^{-1}$. 
Theorem~\ref{alt-prop} identifies a clan $\gamma$, type $\symType$, and integer $N(z) \geq 0$ such that 
\[ \iF_z^\groupType = 2^{-N(z)} \iF_\gamma^\symType.\]
Moreover, 
outside type A,
the associated clan $\gamma$ is noncrossing precisely when 
$z$ is a \defn{vexillary} signed permutation (see Proposition~\ref{vex-prop}). Combining Theorem~\ref{main3} with these observations
(plus results in \cite{HMP4,HMP5} for type A) gives an explicit formula for  $ \iF_z^\groupType$ 
in all vexillary cases (see Theorem~\ref{vex-thm}).
Taking square-free coefficients in these formulas leads
to the enumerative identities in Theorem~\ref{main1},
following some intermediate technical results needed to count flattened words in type D.

\subsection{Outline}

Here is an outline of the rest of this paper.
Section~\ref{prelim-sect} contains background material on flag varieties,
Schubert varieties, Schubert polynomials, and Stanley symmetric functions for classical groups.

Section~\ref{ocp-sect} reviews a uniform parametrization of the orbits for the symmetric pairs $(G,K)$ in classical type (see Theorem~\ref{clan-thm}).
 The same section introduces clan Schubert polynomials to represent the cohomology classes of the closures of these orbits.
These polynomials recover existing constructions for $G=\GL(n)$ and are new for $G=\SO(2n+1)$, $\Sp(2n)$, and $\SO(2n)$.
We prove a stability result that uniquely characterizes these polynomials outside type AIII (see Theorem~\ref{clan-sch-thm}).

Section~\ref{noncr-sect} derives our closed formulas for clan Schubert polynomials and their stable limits in the cases when the relevant clan index is {noncrossing}. 
Section~\ref{app-sect} discusses applications of these formulas, such as the ones explained in the first part of this introduction.
In Section~\ref{ssffi-sect}, we also introduce an algebraic definition of \defn{involution Stanley symmetric functions} for all classical types. By relating these functions to the stable limits of clan Schubert polynomials, we are able to derive explicit formulas for the cases indexed by vexillary involutions and longest elements. 

\subsection*{Acknowledgements}

The first author was partially supported by Hong Kong RGC grant 16304625.

\subsection*{Statement on AI Use}

When writing this article, the authors used GPT-6.3 Astra
 for proofreading and verifying mathematical correctness, as well as for identifying proofs of some results and improving exposition.
Any relevant AI-generated material has been carefully reviewed by the human authors before being incorporated into the manuscript.

\section{Preliminaries}\label{prelim-sect}

In this section we review a standard construction of Schubert classes
and Schubert polynomials for flag varieties of classical groups. 
Our discussion follows the approach of \cite{FP}.

\subsection{Schubert varieties}

Let $n$ be a positive integer, define $[n]=\{1,2,\dots,n\}$ with $[0]=\varnothing$, and write $\NN = \{0,1,2,\dots\}$.
A \defn{complete flag} in an $n$-dimensional $\CC$-vector space $V$ is a chain of inclusions of subspaces 
\begin{equation*}
F_\bullet = (0 = F_0 \subseteq F_1 \subseteq \cdots \subseteq F_n =V), \quad \text{where $\dim F_i = i$ for all $i$}.
\end{equation*}
A \defn{complete quotient flag} in $V$ is a decreasing chain of  quotient spaces 
\begin{equation*}
E^\bullet = (V = E^n \twoheadrightarrow \cdots \twoheadrightarrow E^1 \twoheadrightarrow E^0 = 0), \quad \text{where $\dim E^i = i$ for all $i$}.
\end{equation*}
These notions are equivalent via
the correspondence 
\be\label{ker-eq} F_\bullet\leftrightarrow E^\bullet 
\quad\text{where $F_i := \ker(V\twoheadrightarrow E^{n-i})$ and $E^i = V/F_{n-i}$.}
\ee
However, it will be convenient to work with both conventions, 
with separate notations for each. 

Let $\Fl(V)$ be the variety of complete flags $F_\bullet$ in $V$.
Then set $\pflags{n}=\Fl(\CC^n)$ while writing  $\qflags{n}$ for the variety of complete quotient flags in $\CC^n$.
Given $E^\bullet \in \qflags{n}$ and $F_\bullet \in \pflags{n}$, there is a canonical map $F_i \to E^j$ for each $i,j\in[n]$, namely 
\be\label{canonical-eq}
F_i \hookrightarrow \cdots \hookrightarrow F_n = \CC^n = E^n \twoheadrightarrow \cdots \twoheadrightarrow E^j.\ee
In the next definition, we use the notation $M_{[i][j]}$ to mean the upper-left $i \times j$ corner of a matrix $M$, and also identify $w \in S_n$ with the $n\times n$ permutation matrix
that has a one in position $(i,w(i))$ for each $i \in [n]$. With this convention $
\rank w_{[i][j]} = \#\{a \leq i : w(a) \leq j\}.$

\begin{definition} \label{def-schubert}
The \defn{Schubert cell} associated to a permutation $w \in S_n$ and a flag $E^\bullet \in \qflags{n}$ is
\begin{equation*}
C_w(E^\bullet) = \Bigl\{F_\bullet \in \pflags{n} : \rank(F_i \to E^j) = \rank w_{[i][j]} \text{ for $i,j \in [n]$} \Bigr\},
\end{equation*}
and the corresponding \defn{Schubert variety} is 
\[X_w(E^\bullet) %= \overline{C_w(E^\bullet)}
= \Bigl\{F_\bullet \in \pflags{n} : \rank(F_i \to E^j) \leq \rank w_{[i][j]} \text{ for $i,j \in [n]$} \Bigr\}
.\]
\end{definition}

The Schubert cells 
are the distinct $B$-orbits on $\pflags{n}$, where $B\subseteq \GL(n)$ is the Borel subgroup stabilizing $E^\bullet$.  
The variety $X_w(E^\bullet)$ is the closure of 
$C_w(E^\bullet)$ in the Zariski topology on $\Fl_n$.

\begin{remark}\label{schubert-rmk}
Fix a basis $e_1,e_2,\dots,e_n$  for
 $\CC^n$.
 Set $E_0=\widetilde E_0=0$
and for each $j \in [n]$ define  
\[
\ba
E_j &= \langle e_1,e_2,\dots,e_{j}\rangle := \CC\spanning\{e_1,e_2,\dots,e_{j}\}, \\
\widetilde E_j &= \langle e_{n-j+1},e_{n-j+2},\dots,e_n\rangle,
\ea
\qquad
\ba
 E^j &=\CC^n/\widetilde E_{n-j} ,
 \\
  \widetilde E^j &= \CC^n/E_{n-j}.
  \ea\]
  Then $E_\bullet$ and $\widetilde E_\bullet$ are complete flags
  while $E^\bullet $ and $\widetilde E^\bullet$ are complete quotient flags.
If $i,j \in [n]$ then
$\rank(F_i\to \widetilde E^j) = \dim F_i -\dim \ker(F_i\to  \widetilde E^j) = i - \dim (F_i \cap E_{n-j}).$
On the other hand,   if $w^\Atype_0 = n\cdots 321 \in S_n$ 
then 
$ \rank w_{[i][j]} = i - \rank\,(w^\Atype_0 w)_{[i][n-j]}.$
Thus
\be C_{w}(\widetilde E^\bullet)= \Bigl\{F_\bullet \in \pflags{n} : \dim(F_i \cap E_j) = \rank\,(w^\Atype_0w)_{[i][j]} \text{ for $i,j \in [n]$} \Bigr\}.
\ee
Similarly, we have 
\be C_{w}( E^\bullet)= \Bigl\{F_\bullet \in \pflags{n} : \dim(F_i \cap \widetilde E_j) = \rank\,(w^\Atype_0w)_{[i][j]} \text{ for $i,j \in [n]$} \Bigr\}.
\ee
In the notation of \cite[\S2.1]{Wyser2012},
 our Schubert cell $C_{w}(\widetilde E^\bullet)$
recovers  $X_{w^\Atype_0w}^0$ 
while $C_w(E^\bullet)$ recovers the opposite Schubert cell $X_0^w$, and one has
$
 X_{w}(\widetilde E^\bullet)=X_{w^\Atype_0w}
 $
 and
 $ 
 X_{w}(E^\bullet)=X^w.
$ 
\end{remark}

The same rank conditions can be used to describe Schubert cells in flag varieties associated to other groups. Choose a basis $e_1,e_2, \ldots, e_n$ of $\CC^n$. Next fix the symmetric and skew-symmetric bilinear forms $\langle \cdot , \cdot \rangle_{\pm}$ on $\CC^n$ to be the ones defined as follows:
\be\label{pm-form}
\langle e_i, e_j \rangle_+ = \delta_{j,n-i+1} \quad \text{and} \quad \langle e_i, e_j \rangle_- = \delta_{j,n-i+1} \begin{cases} 1 & \text{if $i < j$} \\ -1 & \text{if $i > j$} \\ 0 & \text{if $i = j$.} \end{cases}
\ee
We use these forms to define the complex orthogonal and symplectic groups:
\be\label{g-def}
\ba
\O(n) &= \Bigl\{g \in \GL(n) : \langle gv, gw \rangle_+ = \langle v,w \rangle_+ \text{ for $v,w \in \CC^n$}\Bigr\},\\
\Sp(n) &= \Bigl\{g \in \GL(n) : \langle gv, gw \rangle_- = \langle v,w \rangle_- \text{ for $v,w \in \CC^n$}\Bigr\}.
\ea\ee
The skew-symmetric form above is non-degenerate precisely when $n$ is even.
 For this reason, we assume that $n$ is even when discussing $\Sp(n)$.

\begin{definition}
Choose a non-degenerate bilinear form $\langle \cdot, \cdot \rangle$ on $\CC^n$ 
that is symmetric or skew-symmetric.
A subspace $V \subseteq \CC^n$ is \defn{isotropic} with respect to this form  if $\langle v,w \rangle = 0$ for all $v,w \in V$. 
A complete flag $F_\bullet \in \pflags{n}$ is called \defn{isotropic} if the subspace 
 \[ F_{n-i}^\perp = \Bigl\{ v \in \CC^n : \langle v ,w\rangle = 0\text{ for all }w \in F_{n-i}\Bigr\}
 \quad\text{is equal to $F_i$ for all $i$.}\] 
 A quotient flag $E^\bullet \in \qflags{n}$ is \defn{isotropic} if the dual flag $E^*_\bullet \in \Fl((\CC^n)^*)$  
 is isotropic.
Here, the \defn{dual flag} $E^*_\bullet$ has  $E^*_i = (E^i)^*$ and isotropy in $(\CC^n)^*$ is defined
 relative to the form induced by $\langle\cdot,\cdot\rangle$.
\end{definition}
A partial flag $F_1 \subseteq \cdots \subseteq F_{\lfloor n/2 \rfloor}$ where each $F_i$ is an $i$-dimensional isotropic subspace uniquely determines an isotropic complete flag, by setting $F_i = F_{n-i}^\perp$ for $i > \lfloor n/2 \rfloor$. Moreover, every isotropic flag arises this way.

\begin{definition} \label{lo-def}
The \defn{Lagrangian flag variety} $\Lflags{n}$
and  \defn{orthogonal flag variety} $\Oflags{n}$ are the subvarieties of all flags in $\pflags{n}$ 
that are isotropic for $\langle\cdot,\cdot\rangle_-$ and $\langle \cdot, \cdot \rangle_+$, respectively.
\end{definition}

Similarly, we define $\Lqflags{n}$ and $\Oqflags{n}$ to be the subvarieties of quotient flags 
in  $\qflags{n}$
which are isotropic relative to the forms $\langle\cdot,\cdot\rangle_-$ and $\langle\cdot,\cdot\rangle_+$, respectively.
We will only consider $\Lflags{n}$ and $\Lqflags{n}$ when $n$ is even.

The abstract flag varieties $G/B$, where $G$ is a connected complex reductive algebraic group of classical type
 and $B \subseteq G$ is a Borel subgroup, can be realized concretely in terms of these isotropic flag varieties as follows. 
% \eric{i think this notation is never used:}
% When $v_1, v_2,\ldots, v_n$ are linearly independent vectors, let $[v_1,v_2, \ldots, v_n]$ denote the flag with $i$th subspace $\CC\spanning\{ v_1,v_2, \ldots, v_i \}$. %Let $e_1, \ldots, e_{2n}$ be the standard basis of $\CC^{2n}$. 
 Define
\be\label{isotro-eq}
\ba
\AFl{n} &= \pflags{n},\\
\BFl{n} &= \Oflags{2n+1},\\ 
\CFl{n} &= \Lflags{2n},\\ 
\DFl{n} &= \Bigl\{ F_\bullet \in \Oflags{2n} : \dim\bigl(F_n \cap \langle e_1,\dots,e_n\rangle\bigr) \in n+2\ZZ\Bigr\}.
%\text{the connected component of $[e_1,e_2, \ldots, e_n] $ in $\Oflags{2n}$.}
\ea
\ee
These varieties are isomorphic to $G/B$ for $G=\GL(n)$, $\SO(2n+1)$, $\Sp(2n)$, and $\SO(2n)$, respectively. 
The parity condition in type D defines a single connected component of 
the disconnected variety $\Oflags{2n}\cong \O(2n)/B$.
We also let
\be\label{qflags-eq}
\ba
\AQFl{n} &= \qflags{n},\\
\BQFl{n} &= \Oqflags{2n+1},\\ 
\CQFl{n} &= \Lqflags{2n},\\ 
\DQFl{n} &= \Bigl\{ E^\bullet \in \Oqflags{2n} : \dim\bigl(\ker(\CC^{2n}\twoheadrightarrow E^n) \cap \langle e_1,\dots,e_n\rangle\bigr) \in 2\ZZ\Bigr\}.
\ea
\ee
The  quotient flag variety $\qflags{n}^\groupType$ is isomorphic to 
$\pflags{n}^\groupType$ via the correspondence in \eqref{ker-eq},
except in type D when $n$ is odd where 
the isomorphism $\DFl{n}\cong \DQFl{n} $  differs from \eqref{ker-eq} by a twist.
Our component convention for this case ensures that the Schubert cells in type D have the intended Weyl group indices, however.

Let $S_n$ be the symmetric group of bijections $[n]\to[n]$.
Next, define permutation groups 
\begin{align*}
&\permA_n = S_n ,\\ 
&\permB_n = \Bigl\{w \in S_{2n+1} : w(2n+2-i) = 2n+2-w(i) \text{ for all $i \in [2n+1]$}\Bigr\},\\
&\permC_n = \Bigl\{w \in S_{2n} : w(2n+1-i) = 2n+1-w(i) \text{ for all $i \in [2n]$}\Bigr\},\\ 
&\permD_n = \Bigl\{w \in \permC_n : w(2n+1-i) \in [n]\text{ for an even number of $i \in [n]$}\Bigr\}.
\end{align*}
 Recall \cite[\S10.2]{FultonYoung} that 
if $E_\bullet,F_\bullet \in \Fl_n$ then a unique element $w \in S_n$ has $\dim(E_i \cap F_j) = \rank w_{[i][j]}$ for all $i,j\in[n]$.
Define $\pos(E_\bullet,F_\bullet) = w \in S_n$ to be this permutation.

\begin{proposition}\label{pos-prop}
If $\groupType \in \{\Atype, \Btype, \Ctype, \Dtype\}$
and  $E_\bullet,F_\bullet \in \flags{\groupType}{n}$ then $\pos(E_\bullet,F_\bullet) \in \permX_n$.
\end{proposition}

\begin{proof}
Suppose $E_\bullet,F_\bullet \in \Oflags{N}$ or $E_\bullet,F_\bullet \in \Lflags{N}$
for some $N$ and $w = \pos(E_\bullet,F_\bullet) \in S_N$.
Then 
\be\label{pos-eq1}\ba\dim(E_{N-i} \cap F_{N-j})
&=
\dim(E_{i}^\perp \cap F_{j}^\perp) = N - \dim\bigl( (E_{i}^\perp \cap F_{j}^\perp)^\perp\bigr)
= N - \dim( E_{i} + F_{j})
\\&= N - i - j + \dim( E_{i} \cap F_{j}).
\ea
\ee
We have $w(i) = j$ for $i, j \in [N]$ if and only if 
\be\label{pos-eq2}
\dim( E_{i} \cap F_{j}) - \dim( E_{i} \cap F_{j-1}) -\dim( E_{i-1} \cap F_{j}) +
 \dim( E_{i-1} \cap F_{j-1})=1,
 \ee
 where we take $E_0=F_0=0$.
The relation \eqref{pos-eq1} implies that \eqref{pos-eq2} holds if and only if
{\small \[
 \dim( E_{N-i} \cap F_{N-j}) 
 - \dim( E_{N-i} \cap F_{N+1-j})
 -\dim( E_{N+1-i} \cap F_{N-j})
 + \dim( E_{N+1-i} \cap F_{N+1-j}) =1,
 \]}%
 which means that $w(i) = j$ if and only if $w(N+1-i) = N+1-j$,
so $w(N+1-i) = N+1-w(i)$ for all $i\in[N]$.
 Taking $N=2n+1$ when $\groupType=\Btype$ and $N=2n$ 
 when $\groupType=\Ctype$,
 we conclude that $\pos(E_\bullet,F_\bullet) \in \permX_n$
 when $\groupType \in\{\Btype,\Ctype\}$.
 
 Finally, let  $E_\bullet,F_\bullet \in \DFl{n}$
 and $w=\pos(E_\bullet,F_\bullet)$.
The argument above gives $w \in \permC_n$.
 Since $E_\bullet$ and $F_\bullet$ are in the same connected component of $\Oflags{2n}$, we have $\dim(E_n \cap F_n) \in n +2\ZZ$.
 Thus 
 \[ \# \{ i\in [n] : w(i) > n\} = n - \rank w_{[n][n]} = n - \dim(E_n \cap F_n) \in 2\ZZ.\]
 Since $ \# \{ i\in [n] : w(i) > n\}  = \#\{ i \in [n] : w(2n+1-i) \in [n]\}$ 
 as $w \in \permC_n$, we have $w \in \permD_n$.
 \end{proof}

\begin{definition}
For each $\groupType \in \{\Atype, \Btype, \Ctype, \Dtype\}$, define the \defn{type $\groupType$ Schubert cell} associated to 
the permutation $w \in \permX_n$ and reference flag $E^\bullet \in \qflags{n}^{\groupType}$ to be the intersection
$$\cell{\groupType}_w(E^\bullet) = C_w(E^\bullet) \cap \flags{\groupType}{n}$$
and form the \defn{type $\groupType$ Schubert variety} $\var{\groupType}_w(E^\bullet) = \overline{\cell{\groupType}_w(E^\bullet)}$
 as its closure.
\end{definition}

\begin{remark}
Of the rank conditions imposed on $\cell{\groupType}_w(E^\bullet)$ from Definition~\ref{def-schubert}, only those with $i \leq n$ are required because of the isotropy of the flags.
\end{remark}

\subsection{Schubert polynomials}\label{sch-prelim-sect}

Let  $[\pm n] =  \{1,2, \ldots, n, -1,-2, \ldots, -n\}$.
Our definitions of the Weyl groups $\permX_n$ are convenient for defining general Schubert varieties, but awkward notationally. We therefore also define 
\begin{align*}
\altB_n = \altC_n &= 
\Bigl\{\text{bijections } w : [\pm n]\to [\pm n] \text{ with }w(-i) = -w(i)\text{ for all }i \in [ n]\Bigr\},
\\
\altA_n &=\Bigl\{ w\in \altB_n : w(i) \in [n]\text{ for all } i \in [n]\Bigr\},
\\
\altD_n &= \Bigl\{w \in \altB_n : w(i) < 0\text{ for an even number of }i \in [n]\Bigr\}.
\end{align*}
We view $\altX_n$ as a Coxeter group with simple generating set 
\[
S = \begin{cases} 
\{ t_1,t_2,\dots,t_{n-1}\} &\text{ in type A}  \\
\{ t_0,t_1,t_2,\dots,t_{n-1}\} &\text{ in types B and C}  \\
\{ t_{-1}, t_1,t_2,\dots,t_{n-1}\} &\text{ in type D for $n\geq 2$}
\end{cases}
\]
where $t_i = (i,i+1)(-i,-i-1)$ for $i \in [n-1]$, $t_0 = (-1,1)$, and $t_{-1}= (1,-2)(-1,2)$.
When $n=1$ the group $\altD_n$ is trivial and we take $S=\varnothing$ to be empty.

The order-preserving 
bijections $ [2n]\to [\pm n]$ and $[2n+1]\to \{0\}\sqcup [\pm n] $ induce   isomorphisms
 $\permX_n \cong \altX_n$ for each type $\groupType$, and we will switch between elements of $\permX_n$ and $\altX_n$ without comment unless it seems necessary to make the distinction.

We now consider the cohomology rings $H^*(\flags{\groupType}{n}) :=H^*(\flags{\groupType}{n}; \ZZ)$ of the   flag varieties $\flags{\groupType}{n}$, and the cohomology classes Poincar\'e dual to the Schubert varieties $\var{\groupType}_w(E^\bullet)$. 
Since the class of  $\var{\groupType}_w(E^\bullet)$
 depends on $w \in \permX_n$
but not on the choice of reference flag $E^\bullet\in \qflags{n}^{\groupType}$, it will usually be denoted as just
$
[\var{\groupType}_w] \in H^\ast(\flags{\groupType}{n}).
$

Following the convention in \cite{billey-haiman}, we will represent these classes as elements of certain larger rings.
Let $x_1,x_2,\dots$ and $z_1,z_2,\dots$ be sequences of commuting variables.
Write $\Lambda$ for the usual Hopf algebra of 
symmetric functions over $\ZZ$ of bounded degree in the $z$-variables.
For each partition $\lambda$, let $s_\lambda \in \Lambda$ be the corresponding
\defn{Schur function}. Assume $n\geq 1$ and define 
\be\label{he-eq}
\textstyle
h_n = s_{(n)}= \sum_{i_1\leq \dots \leq i_n} z_{i_1}\cdots z_{i_n} 
\quand e_n = s_{(1^n)}
= \sum_{i_1< \dots < i_n} z_{i_1}\cdots z_{i_n} .
\ee
Let $\Lambda_P$ and $\Lambda_Q$ be the Hopf subalgebras of $\Lambda$
with respective $\ZZ$-bases provided by the  \defn{Schur $P$-functions} $P_\lambda$ and \defn{Schur $Q$-functions} $Q_\lambda$, which are indexed by strict partitions $\lambda$. Then set 
\be\label{q-eq}\textstyle q_n=Q_{(n)}=2P_{(n)} = \sum_{a+b=n} e_a h_b,\quad\text{where }e_0=h_0=q_0:=1.
\ee
For the standard definitions of $s_\lambda$, $P_\lambda$, $Q_\lambda = 2^{\ell(\lambda)}P_\lambda$, and  $\Lambda_Q\subsetneq \Lambda_P\subsetneq \Lambda$, see \cite[\S{III.8}]{Macdonald}.

\begin{definition}
For each classical type $\groupType \in \{\Atype,\Btype,\Ctype,\Dtype\}$ 
let $\coh{\groupType}$ be the ring given by
\be\label{coh-eq}\ba
\coh{\Atype} &= \ZZ[\bfx]:=\ZZ[x_1, x_2,x_3, \ldots],\\
\coh{\Btype} = \coh{\Dtype} &= \Lambda_P[\bfx]:=\Lambda_P\otimes_\ZZ\ZZ[\bfx],\\
\coh{\Ctype}&= \Lambda_Q[\bfx]:=\Lambda_Q\otimes_\ZZ\ZZ[\bfx].
\ea\ee
\end{definition}
For each $n\in\PP$ and classical type $\groupType\in\{\Atype,\Btype,\Ctype,\Dtype\}$, there are surjective ring homomorphisms \[\rho^{\groupType}_n : \coh{\groupType} \to H^*(\flags{\groupType}{n})\] defined as follows. Let $\E_\bullet = \E_{\bullet}^{\Atype}$ be the flag of tautological vector bundles over $\pflags{n}$. Also let 
\[ 
\E_{-n}^{\Btype} \subseteq \cdots \subseteq \E_{-1}^{\Btype} \subseteq \E_{0}^{\Btype} \subseteq \E_{1}^{\Btype} \subseteq \cdots \subseteq \E_{n}^{\Btype}
\] 
be the restriction of $\E_\bullet$ from $\AFl{2n+1}$ to $\BFl{n}$. Finally, for $\groupType \in \{\Ctype, \Dtype\}$, let 
\[ 
\E_{-n}^{\groupType} \subseteq \cdots \subseteq \E_{-1}^{\groupType} \subseteq \E_{1}^{\groupType} \subseteq \cdots \subseteq \E_{n}^{\groupType}
\]
 be the restriction of $\E_{\bullet}$ from $\AFl{2n}$ to $\flags{\groupType}{n}$. 
 Then $\rho^{\groupType}_n$ is determined \cite[\S2]{billey-haiman} by the formula 
\be\label{rho-def-eq}
\rho^{\groupType}_n(x_i) = \begin{cases}
c_1((\E_{i}^{\groupType}/\E_{i-1}^{\groupType})^*) & \text{if $1 \leq i \leq n$}\\ 
0 & \text{if $i > n$}
\end{cases}
\ee
in all types,
along with, for types $\groupType \in \{\Btype,\Ctype,\Dtype\}$, the identities
\be\label{Qe-eq}
\rho^{\Btype}_n\bigl(P_{(i)}\bigr) = \tfrac{1}{2} c_i((\E_{-1}^{\Btype})^*),
\quad
\rho^{\Ctype}_n(q_i) =  c_i((\E_{-1}^{\Ctype})^*),
\quand
\rho^{\Dtype}_n\bigl(P_{(i)}\bigr) = \tfrac{1}{2} c_i((\E_{-1}^{\Dtype})^*) 
.
\ee
Here 
$c_i$ is the relevant \defn{Chern class}  and we interpret $\E_{0}^{\Atype}=0$, $\E_{0}^{\Ctype}=\E_{-1}^{\Ctype}$
and $\E_{0}^{\Dtype}=\E_{-1}^{\Dtype}$. 
The map $\rho_n^\groupType$ is surjective since 
its image contains all Schubert classes (see Definition~\ref{sch-def} below).

%maybe cite ``Algebro ? Geometric applications of schur s- and q-polynomials''

\begin{lemma}\label{rho-e-lem}
Suppose $\groupType \in \{\Btype,\Ctype,\Dtype\}$ and $\xi_i =\rho^\groupType_n(x_i)$ for $i \in [n]$. Then for all $i\geq 1$ one has
\[\rho_n^\groupType(q_i) = (-1)^i e_i(\xi_1,\dots,\xi_n)
\qquand 
e_i(\xi_1^2,\dots,\xi_n^2)= 0.
\]
\end{lemma}

These identities are  implicit in  \cite[Chapter VI]{FP}. Below is a short proof.

\begin{proof}
Define $E(t) := \sum_{i\geq 0} e_i t^i= \prod_{i=1}^\infty (1+z_it)$ and $H(t) :=\sum_{i\geq 0} h_i t^i=\prod_{i=1}^\infty \tfrac{1}{1-z_it}$.
Then we have  $q(t) :=\sum_{i\geq 0} q_i t^i=E(t)H(t)$ 
and $q(t)q(-t)=1$ by \eqref{q-eq}.

Our conventions ensure that $\E_{0}^{\groupType} = (\E_{-1}^{\groupType})^\perp$
under the relevant bilinear form,
so there is an isomorphism $\E_n^\groupType / \E_0^\groupType \cong (\E_{-1}^\groupType)^*$. Using the filtration
$
0 = \E^\groupType_0 /\E^\groupType_0 \subset \E^\groupType_1 /\E^\groupType_0 \subset \dots \subset \E^\groupType_n /\E^\groupType_0\cong (\E_{-1}^\groupType)^*$,
the argument in the proof of \cite[Thm.~3.2]{Fulton} shows that 
\[\textstyle
\sum_{i=0}^\infty c_i((\E_{-1}^{\groupType})^*) t^i = c_t ((\E_{-1}^{\groupType})^*) = \prod_{i=1}^n \Bigl(1+c_1(\E^\groupType_i/\E^\groupType_{i-1})t\Bigr).\]
The quotient line bundles satisfy $c_1(\E^\groupType_i/\E^\groupType_{i-1}) = -c_1((\E^\groupType_i/\E^\groupType_{i-1})^*) = -\xi_i$
by \cite[Rem.~3.2.3(a)]{Fulton}, so
\[\textstyle  \sum_{i=0}^\infty \rho_n^\groupType(q_i) t^i=\rho^\groupType_n(q(t)) 
=\prod_{i=1}^n (1-\xi_i t). 
\]
Negating the formal parameter $t$ gives $\rho^\groupType_n(q(-t)) = \prod_{i=1}^n (1+\xi_i t)$, so  we also have 
\[ \textstyle 1 = \rho^\groupType_n(1) = \rho^\groupType_n(q(t)q(-t)) = \rho^\groupType_n(q(t))\rho^\groupType_n(q(-t)) =
\prod_{i=1}^n (1-\xi_i^2 t^2).
\]
The lemma follows by comparing coefficients of the powers of $t$ in these displayed equations.
\end{proof}

The homomorphisms $\rho^{\groupType}_n$ interact nicely with the pullback maps $(i_{n}^{\groupType})^* : H^*(\flags{\groupType}{n+1}) \to H^*(\flags{\groupType}{n})$ induced by the natural inclusions $i_{n}^{\groupType} : \flags{\groupType}{n} \hookrightarrow \flags{\groupType}{n+1}$. 
Since $(i_{n}^{\groupType})^* \circ \rho_{n+1}^{\groupType} = \rho_{n}^{\groupType}$ for all $n$ \cite[\S2]{billey-haiman}, there is a ring homomorphism 
\be\label{inv-lim-eq}\coh{\groupType} \to \varprojlim_m H^*(\flags{\groupType}{m}; \ZZ)\ee
to the inverse limit of the system of cohomology rings $H^*(\flags{\groupType}{m}; \ZZ)$
with respect to the maps $(i^{\groupType}_{m})^*$.

The following notion of stability for Weyl group elements is useful for dealing with these inverse limits.
Fix $w \in \altX_n$, and for $m \in \NN$ define $w \times 1^m$ to be the element of $\altX_{n+m}$ satisfying
\begin{equation*}
(w\times 1^m)(i) = \begin{cases} 
    w(i) & \text{if $i \in [n]$}\\
    i & \text{if $i  \in [m+n]\setminus[n]$.}
\end{cases}
\end{equation*}
We have $w\times 1^0=w$ and when $m=1$ we simply write $w\times 1$.

\begin{definition}[\cite{billey-haiman}]
\label{sch-def}
For each $\groupType \in \{\Atype, \Btype, \Ctype, \Dtype\}$
the \defn{Schubert polynomial} $\fS^{\groupType}_w$ of $w \in \altX_n$ is the unique element of $\coh{\groupType}$ that is sent by $\rho^\groupType_{n+m}$ to the class $[\var{\groupType}_{w \times 1^m}] \in H^*(\flags{\groupType}{n+m})$ for all $m \in \NN$.
\end{definition}

 Explicit monomial expansions for $\fS^{\groupType}_w$ are provided in \cite{billey-haiman,Manivel}.
The Schubert polynomials form a $\ZZ$-basis of $\coh{\groupType}$ while the Schubert classes $[\var{\groupType}_w] $ for $w \in \altX_n$ form a $\ZZ$-basis of $H^*(\flags{\groupType}{n})$. Thus, 
any nonzero linear combination of Schubert polynomials must have nonzero image under $\rho_n^\groupType$ for all sufficiently large $n$.
In particular,
\be\label{ker-rho-eq}
\ker (\rho^\groupType_n) \supseteq \ker (\rho^\groupType_{n+1})\text{ for all $n\geq 1$}
\quand 
\textstyle\bigcap_{n =1}^\infty \ker (\rho^\groupType_n)= 0.
\ee
 This implies that the 
homomorphism in \eqref{inv-lim-eq}
is injective.

\begin{definition}[\cite{billey-haiman,Stanley}]
\label{f-def}
For each $\groupType \in \{\Btype, \Ctype, \Dtype\}$, the \defn{Stanley symmetric function} of $w \in \altX_n$ is  
\begin{equation*}
F^\groupType_w = \fS^\groupType_w(x_1 = x_2 = \cdots = 0)\in \begin{cases}
\Lambda_P&\text{if }\groupType\in\{\Btype,\Dtype\} \\
\Lambda_Q&\text{if }\groupType\in\{\Ctype\}.
\end{cases}
\end{equation*}
In type A, the \defn{Stanley symmetric function} of $w \in S_n$ is 
\begin{equation*}
\textstyle F^\Atype_w = \lim_{m\to\infty} \fS^\Atype_{1^m\times w}(z_1,z_2,\dots,z_{m},0,0,\dots,0) \in \Lambda
\end{equation*}
where the limit is in the sense of formal power series
and $1^m\times w \in S_{m+n}$ is the permutation fixing $i \in [m]$
while sending $m+i \mapsto m + w(i)$ for $i \in[n]$.
\end{definition}

As with $\fS^\groupType_w$, the symmetric function $F^\groupType_w$
can be given a much more explicit formula; see \cite{billey-haiman,Manivel,Stanley}.
Both  $\fS^\groupType_w$ and $F^\groupType_w$ are homogeneous of degree $\ell(w)$.
The definitions imply that 
\be\label{terminal-stab-eq}
\fS^{\groupType}_w = \fS^{\groupType}_{w\times 1^m}
\quand F^{\groupType}_w = F^{\groupType}_{w\times 1^m}\qquad\text{for all $w \in \altX_n$ and $m \in \NN$},\ee so if desired one can index both objects by elements $w$ of 
an infinite rank version $\altX_\infty$ of the relevant Weyl group. 
We sometimes write $\fS_w = \fS^\Atype_w$
and
$F_w = F^\Atype_w$.
It is also immediate that 
\be\label{initial-stab-eq}
F^\Atype_w = F^\Atype_{1^m\times w}\qquad\text{for all }w \in S_n\text{ and }m \in \NN,
\ee
but this stability property does not extend to the other types $\groupType \in \{\Btype,\Ctype,\Dtype\}$.

The formula $w^\diamond := t_0 w t_0$
defines an involution of  the Coxeter group $\altD_n$.
The ring $\coh{\Dtype} = \Lambda_P[\bfx]$ has a related involution $\sigmaD$ defined by 
\be\label{sigmaD-eq} \sigmaD(x_1)=-x_1,\quad \sigmaD(x_i)=x_i\text{ if }i>1,
\quand 
\sigmaD(f) = f(x_1,z_1,z_2,z_3,\dots)\text{ for }f \in \Lambda_P.
\ee

\begin{lemma}[{\cite[Lem.~4.4 and Cor.~4.10]{billey-haiman}}]
\label{d-schub-lem}
If $w \in \altD_n$ then $\fS^\Dtype_{w^\diamond} = \sigmaD( \fS^\Dtype_w)$ and $F^\Dtype_{w^\diamond} = F^\Dtype_w$.
\end{lemma}

Let $\Lambda(\xleq)$ be the Hopf algebra of bounded degree symmetric functions in the commuting variables $x_0,x_{-1},x_{-2},\dots$.
For any $f \in \Lambda$ set $f(\xleq) := f(x_0,x_{-1},x_{-2},\dots)\in\Lambda(\xleq)$.
The ring \be\bLambda_{n} :=\Lambda(\xleq)\otimes_\ZZ\ZZ[x_1,x_2,\dots,x_n]\ee
contains a variant of $\fS_w$ introduced in \cite{LLS},
which we recall here.
As our definition, we take the coproduct formula \cite[Thm.~3.14]{LLS}:

\begin{definition}[\cite{LLS}]
\label{back-stable-def}
 The \defn{back-stable Schubert polynomial} of $w \in S_n$ is the finite sum
\[\bS_w = \sum_{\substack{u,v \in S_n \\ uv = w \\ \ell(u)+\ell(v)=\ell(w)}} F_u(\xleq) \fS_v \in \bLambda_n.
\]
\end{definition}
\subsection{Grassmannian cases}

Throughout this section we fix a type $\groupType \in \{\Btype, \Ctype, \Dtype\}$.

\begin{definition}
Let $w$ be an element of $\permX_n$ or $ \altX_n$. This element is \defn{0-Grassmannian} if 
\[w(1) <w(2)< \cdots < w(n).\] We say that  $w $  is \defn{inverse 0-Grassmannian} if $w^{-1}$ is 0-Grassmannian. 
\end{definition}

An element $w \in \permX_n$ is 0-Grassmannian precisely when  the rank conditions determining whether $F_\bullet \in \var{\groupType}_w(E^\bullet)$ depend only on $F_n$. 
Thus, when $w $ is 0-Grassmannian and $F_n = F_n'$, one has $F_\bullet \in \var{\groupType}_w(E^\bullet)$ if and only if $F_\bullet' \in \var{\groupType}_w(E^\bullet)$. 
Likewise, $w$ being inverse $0$-Grassmannian means that the rank conditions determining whether $F_\bullet \in \var{\groupType}_w(E^\bullet)$ depend only on $E^n$. 

\begin{definition}
When $1\neq w \in \altX_n$ is 0-Grassmannian and $k \in [n]$ is maximal with $w(k) < 0$, the \defn{shape} of $w$ is the integer partition
\begin{equation*}
\lambda_\groupType(w) = \begin{cases}
    (|w(1)|,|w(2)|, \ldots, |w(k)|) & \text{if $\groupType = \Btype$\text{ or }\Ctype}\\ 
    (|w(1)|-1,|w(2)|-1, \ldots, |w(k)|-1) & \text{if $\groupType = \Dtype$.} 
\end{cases}
\end{equation*}
The \defn{shape} of $1\in \altX_n$, which is also 0-Grassmannian, is the empty partition $\lambda_\groupType(1) = \emptyset$.
\end{definition}

We ignore trailing zeros (such as those occurring in type D shapes) in  all partitions.

\begin{proposition}[\cite{billey-haiman}]\label{gr-pq-prop}
Suppose 
 $w \in \altX_n$ is  0-Grassmannian with $\lambda=\lambda_\groupType(w)$. Then 
\begin{equation*}
\ell^\groupType(w)=\ell^\groupType(w^{-1}) = |\lambda|\quand
F^\groupType_w =F^\groupType_{w^{-1}} = \begin{cases}
    Q_{\lambda} & \text{if $\groupType = \Ctype$}\\ 
    P_{\lambda} & \text{if $\groupType = \Btype\text{ or } \Dtype$,} 
\end{cases}
\end{equation*}
where $\ell^\groupType : \altX_n\to\NN$ denotes the Coxeter length function.
\end{proposition}

\begin{proof}
The formulas provided for $F^\groupType_w$ are contained in \cite[Props.~3.13 and 3.14]{billey-haiman}. We have $F^\groupType_w=F^\groupType_{w^{-1}}$ when
$\groupType \in \{\Btype, \Ctype, \Dtype\}$ by \cite[Cors.~3.5 and 3.11]{billey-haiman}.
\end{proof}

The following 
convention for inverse Grassmannian Schubert varieties will be useful later.

\begin{definition}\label{invgr-def}
Given a set $I \subseteq [n]$ and an $|I|$-dimensional subspace $V \subseteq \CC^n$, define 
\[
\invgrcell_I(V) = \Bigl\{F_\bullet \in \pflags{n} : \dim(F_i \cap V) = \#(I \cap [i]) \text{ for $i \in [n]$}\Bigr\}
\quand
\invgr_I(V) = \overline{\invgrcell_I(V)}.\]
\end{definition}

The set $\invgrcell_I(V)$ is generally a union of Schubert cells, while $\invgr_I(V)$ is a single Schubert variety.
To specify this, given $I \subseteq [n]$, let $I^c = [n]\setminus I$ and define $g_I \in S_n$ to be the permutation 
\be \label{d-eq} 
g_I = \sort_<(I^c)\sort_<(I) \in S_n.\ee
This is a \defn{Grassmannian permutation}.
For example,
$
g_{\{1,4,6\}} = 2357146$ if $n=7$.

\begin{proposition}\label{invgr-prop}
Suppose  $I \subseteq [n]$ and $V\subseteq \CC^n$ is an $|I|$-dimensional subspace.
Let $E^\bullet \in \qflags{n}$ be any quotient flag with $\ker(\CC^n\twoheadrightarrow E^{n-|I|})=V$.
Then
$\invgr_I(V)=X_{w}(E^\bullet)$ for $w =g_I^{-1}\in S_n$.
\end{proposition}

\begin{proof}
Set $k = |I|  $. 
The \defn{essential set} of $w$ is contained in column $n-k$, so
\begin{equation*}
X_{w}(E^\bullet) = \Bigl\{F_\bullet \in \pflags{n} : \rank(F_i \to E^{n-k}) \leq \rank w_{[i][n-k]} \text{ for $i \in [n]$}\Bigr\}
\end{equation*}
by \cite[Prop.~3.6.6]{Manivel}.
Since $\rank(F_i \to E^{n-k}) = i - \dim \ker(F_i \to E^{n-k}) = i - \dim(F_i \cap V)$ and $\rank w_{[i][n-k]} = \#(I^c \cap [i])$, an equivalent description is 
\begin{equation*}
X_{w}(E^\bullet) = \Bigl\{F_\bullet \in \pflags{n} : \dim(F_i \cap V) \geq \#(I \cap [i]) \text{ for $i \in [n]$}\Bigr\}.
\end{equation*}
Thus $\invgrcell_I(V) \subseteq X_{w}(E^\bullet)$. As $\invgrcell_I(V) $ contains the Schubert cell $C_{w}(E^\bullet)$ since it is defined by a subset of the rank conditions defining the cell, taking closures gives $\invgr_I(V)=X_{w}(E^\bullet)$.
\end{proof}

\section{Orbits, classes, and polynomials}
\label{ocp-sect}

Let $G$ be a classical group of type $\groupType \in \{\Atype,\Btype,\Ctype,\Dtype\}$, meaning concretely either $\GL(n)$, $\SO(2n+1)$, $\Sp(2n)$, or $\SO(2n)$ for a fixed integer $n \in \NN$.
Suppose $K \subseteq G$ is a \defn{symmetric subgroup}
consisting of the fixed points for a holomorphic involution of $G$,
and let $B\subseteq G$ be a Borel subgroup preserved by this involution.
Then $K$ acts on the flag variety $G/B$ with finitely many orbits.

We restrict the possibilities for $(G,K)$   to 8 different classical families (involving some additional rank parameters),
which we label using the symbol $\symType \in \{\AItype,\AIItype,\AIIItype,\BItype,\CItype,\CIItype,\DItype,\DIIItype\}$. 
In this section, 
 we discuss various parametrizations of 
 the finite set of $K$-orbits in   $G/B$ and 
 explicit formulas for the cohomology classes of their closures. 
 Our main new result (Theorem~\ref{clan-sch-thm})
 constructs an analogue of \defn{Schubert polynomials} for such orbit closures.

\subsection{Clans and flags}\label{clans-flags-sect}

Let $X$ be a totally ordered finite set. 
Recall that a \defn{perfect matching} on $X$ is a set of pairwise disjoint 2-element subsets (called \defn{blocks}) whose union is $X$.
A \defn{clan} on $X$ is a triple \[\gamma=(I_+, I_-, M)\] where 
 $I_+$ and $I_-$ are disjoint finite subsets of $X$ and 
 $M $ is a perfect matching on the complement of $I_+ \sqcup I_-$ in $X$.
Given $\gamma= (I_+,I_-,M)$, 
we write $I_+(\gamma) = I_+$, $I_-(\gamma)=I_-$, and $M(\gamma)=M$.

Assume $\gamma$ is a clan with base set $X = \{a_1<a_2<\dots<a_n\}$.
A \defn{one-line representation} of  $\gamma$ is a tuple $(\varepsilon_1,\varepsilon_2,\dots,\varepsilon_{n})$
where each $\varepsilon_i$ is   an integer or a $+$ or $-$ symbol,
such that 
$I_\pm(\gamma)$ is the set of letters $a_i$ with $\varepsilon_i=\pm$ and 
$M(\gamma) $ consists of all 2-element sets
$\{a_i, a_j\}$ with $\varepsilon_i = \varepsilon_j \in \ZZ$.
We  set
\be\label{clan-stats-eq}
\ba
\gamma(i;\pm) &= \# \Bigl\{ x \in I_\pm(\gamma) : x\leq a_i\Bigr\} + \#\Bigl\{ \{x,y\}\in M(\gamma) : x<y\leq a_i\Bigr\},
 \\
\gamma(i;j) &= \#\Bigl\{  \{x,y\} \in M(\gamma): x\leq a_i\text{ and }a_j<y\text{ and }x<y\Bigr\},
\ea
\ee
for any $i,j \in [n]$. These statistics are determined by any one-line representation of $\gamma$.

\begin{example}
The 14 distinct clans with base set $X=\{1,2,3\}$ have one-line representations
\[ 
\ba
&(1,1,+),&& (1,1,-),&& (1,+,1),&& (1,-,1),&& (+,1,1),&& (-,1,1),&&(+,+,+), \\
&(+,+,-),&&(+,-,+),&&(-,+,+),&&(+,-,-),&&(-,+,-),&&(-,-,+),&&(-,-,-).
\ea
\]\end{example}

When $p,q \in \NN$, 
a \defn{$(p,q)$-clan} on $X$ means a clan $\gamma=(I_+,I_-,M)$ that has $|I_+| - |I_-| = p-q$ and $|X|=p+q$.
A \defn{standard $(p,q)$-clan} means a $(p,q)$-clan on  $X=\{1,2,\dots,p+q\}$. 
Any clan whose base set has not been specified
is assumed to be standard.
The \defn{length} of a clan is the size of $X$.

\begin{definition}  \label{clan-orb-def}
  Let $V_+$ and $V_-$ be   $\CC$-vector spaces with $p=\dim(V_+) $ and $ q	=\dim(V_-)$.
   Write  $\pi$ for the linear projection $V_+ \oplus V_-\to V_+$ with kernel $V_-$.
For each $(p,q)$-clan $\gamma$, set
\[
    \clorb_\gamma(V_+, V_-) = \left\{ F_\bullet \in \Fl(V_+ \oplus V_-) : 
    \ba
                                &\dim(F_i \cap V_+) = \gamma(i;+) \text{ for all $i \in [p+q]$},\\
                                &\dim(F_i \cap V_-)= \gamma(i;-) \text{ for all $i \in [p+q]$},\\
                                &\dim(\pi(F_i) + F_j) = j+\gamma(i;j) \text{ for all $1\leq i < j \leq p+q$}
                                \ea
                                \right\},
\]
and define $\clvar_\gamma(V_+,V_-)$ to be the Zariski closure of $\clorb_\gamma(V_+,V_-)$ in $\Fl(V_+ \oplus V_-)$.
\end{definition}

\begin{remark}\label{clan-rmk}
For a fixed choice of $V_+ \oplus V_- = \CC^{n}$, the sets $\clorb_\gamma(V_+,V_-)$ are exactly the orbits of the group 
$\SSSS(\GL(V_+) \times \GL(V_-)) \cong \SSSS(\GL(p)\times \GL(q))$ acting on $\Fl_n $. These are also the orbits for the action of $\GL(V_+)\times \GL(V_-)$ since scalars act trivially.
More specifically, 
if we take $V_+ = \CC\spanning\{e_1,e_2,\dots,e_p\}
$ and $ V_- = \CC\spanning\{e_{p+1},e_{p+2},\dots,e_n\}$
where $e_1,e_2,\dots,e_n$ is the standard basis of $\CC^n$, then
our definition of $\clorb_\gamma(V_+, V_-)$
recovers the set $Q_\gamma$ defined in \cite[Thm.~3.2]{Wyser2013}. 
\end{remark}

However, the construction in Definition~\ref{clan-orb-def} can be used to do much more: for \emph{any} classical group $G$ 
and symmetric subgroup $K$ of type $\symType$, there is a choice of complementary subspaces
$(V_+, V_-)$, a set of clans $\GammaX$,
and a flag variety $\cF^\symType \cong G/B $ such that
$ \gamma \mapsto \clorb_\gamma(V_+,V_-) \cap \cF^\symType$ is a bijection from $\GammaX$ to the set of $K$-orbits in $\cF^\symType$.

To make this correspondence work for all classical symmetric pairs $(G,K)$, we need to choose $\cF^\symType$ in a nonstandard way for two cases in type A (see Section~\ref{A-rem}).
Outside this situation,  $\cF^\symType$ will be the relevant isotropic flag variety from \eqref{isotro-eq}.
Tables~\ref{vv-fig} and \ref{clan-fig} explain how to choose $V_+$, $V_-$, $\GammaX$, and $\cF^\symType$, and  Theorem~\ref{clan-thm} contains our precise assertion about the $K$-orbits in $\cF^\symType$.

\subsection{Special conventions} \label{A-rem}

Types AI and AII refer to the cases when 
 $G=\GL(n)$ and $K$ is the orthogonal group $\O(n)$ or symplectic group $\Sp(n)$ (with $n$ even).
 For these groups,
 the customary indexing sets for the $K$-orbits on $G/B$
  are the involutions and fixed-point-free involutions in $S_n$.  
 However, using the following small cheat, we can index these orbits using clans in the same way as in our other cases. 
 
The direct sum $ \CC^n\oplus (\CC^n)^* $  has two non-degenerate bilinear forms given by 
 \be 
 ( v\oplus f,  w \oplus g)_\pm = g(v) \pm f(w)
 \qquad\text{for }v,w \in \CC^n\text{ and }f,g \in (\CC^n)^*.
 \ee 
The form with sign $+$ 
 is symmetric while the form with sign $-$ is skew-symmetric.
For each sign $\varepsilon \in \{\pm\}$ choose a separate non-degenerate bilinear form 
 \be
 \label{bra-ket-eq}
 [\cdot,\cdot]_\varepsilon: \CC^n\times \CC^n\to \CC
 \ee that 
 is symmetric or skew-symmetric according to the same convention. 
The non-degeneracy assumption requires $n$  to be even
 when $\varepsilon=-$.
 Let
\begin{align}
\label{o-def}
\O_\Delta(n) &= \Bigl\{ g \in \GL(n) : [gu,gv]_+ =[u,v]_+\text{ for all }u,v \in \CC^n\Bigr\} \cong \O(n), 
\\
\label{sp-def}
\Sp_\Delta(n) &= \Bigl\{ g \in \GL(n) : [gu,gv]_- =[u,v]_-\text{ for all }u,v \in \CC^n\Bigr\} \cong \Sp(n).
\end{align}
We take $K$ to 
be these groups in the AI and AII cases of Table~\ref{vv-fig}.

 Now fix a choice of $\varepsilon$. Define $\lambda_u\in (\CC^n)^*$ by the formula $\lambda_u(v) = [u,v]_\varepsilon$ for $u,v \in \CC^n$ and set
 \be\label{VV-eq}
 V_+ = \bigl\{ u \oplus \lambda_u  : u \in \CC^n \bigr\} 
 \quand
 V_- = \bigl\{ (-u) \oplus \lambda_u : u \in \CC^n \bigr\} .
 \ee
 These subspaces are both $n$-dimensional with
 \be\label{VV-eq2}
  \CC^n\oplus (\CC^n)^* = V_+ \oplus V_-,
  \qquad 
 \CC^n \cap V_\pm = (\CC^n)^* \cap V_\pm = 0,
 \qquand
  V_- = V_+^\perp\ee
  where for any subspace $U \subseteq  \CC^n\oplus (\CC^n)^*$ we let \[U^\perp = \bigl\{ w \in \CC^n\oplus (\CC^n)^* : ( u,w)_\varepsilon=0\text{ for all }u \in U\bigr\}.\] 
Conversely, any subspaces $V_\pm$ that satisfy \eqref{VV-eq2} and are interchanged by the map $v \oplus f \mapsto (-v) \oplus f$
must arise as \eqref{VV-eq} for some choice of form \eqref{bra-ket-eq}.

\begin{definition}\label{tilde-fl-def}
Define  $\tilde \Fl_n \subseteq \Fl( \CC^n\oplus (\CC^n)^*)$ 
to be the subvariety of complete flags $F_\bullet$  that are 
 isotropic 
for $(\cdot,\cdot)_\pm$ and have middle term $F_n=(\CC^n)^*$.
\end{definition}

The elements of $\tilde \Fl_n$ are the same for either choice of $\pm$.
We let $\GL(n)$ act on $\CC^n\oplus (\CC^n)^\ast$, and hence on $\tilde \Fl_n$, 
by sending $g \mapsto g\oplus (g^{-1})^\ast$.
Here
$g^* $ is the dual of $g \in \GL(n)$, that is,
 the linear map $(\CC^n)^* \to (\CC^n)^*$ with
   $g^* \lambda : v \mapsto \lambda( gv)$.

Our ultimate goal is to give a parametrization of the $\O(n)$- and $\Sp(n)$-orbits in 
$\Fl_n=\GL(n)/B$, but Theorem~\ref{clan-thm} will instead construct
the $\O_\Delta(n)$- and $\Sp_\Delta(n)$-orbits in $\tilde \Fl_n$ using certain clans.
So our final bookkeeping task is to explain how to identify the flag varieties $\Fl_n$ and $\tilde \Fl_n$.
This is done in the following way.
 Given $E_\bullet \in \Fl_n  $ define a new flag $\tilde{E}_\bullet \in \Fl( \CC^n\oplus (\CC^n)^*)$ with
\be\label{delta-eq}
\tilde{E}_i = \ann(E_{n-i})  \quad \text{and} \quad \tilde{E}_{n+i} =  E_i\oplus  (\CC^n)^*\quad\text{for $i\in[n]$,}
\ee
where $\ann(V) \cong (\CC^n/V)^*$ is the annihilator  $\bigl\{ f \in (\CC^n)^* : f(v)=0\text{ for all }v \in V\bigr\}$. 

\begin{proposition}\label{delta-prop}
The assignment $ E_\bullet \mapsto \tilde{E}_\bullet$ defines an isomorphism 
$
\Delta_n : \Fl_n \to \tilde \Fl_n.
$
\end{proposition}

\begin{proof}
Note for $0\leq i \leq n$ that
$( \tilde E_{n-i}, \tilde E_{n+i} )_\pm = ( \ann(E_i) , E_i )_\pm + ( \ann(E_i), (\CC^n)^* )_\pm = 0
$
as $(\CC^n)^*$ is isotropic for $(\cdot,\cdot)_\pm$ and $( \ann(E_i),E_i )_\pm= 0$ by definition. Thus, 
we have $ \tilde E_\bullet \in \tilde \Fl_n$.
Moreover, the proposed mapping is invertible with inverse
\be\label{delta-inv}
\Delta_n^{-1} : \tilde E_\bullet\mapsto  \Bigl( 0 =\tilde E_{n}\cap\CC^n
\subseteq \tilde E_{n+1}\cap\CC^n\subseteq \dots \subseteq \tilde E_{2n}\cap\CC^n = \CC^n\Bigr).
\ee 
As  $ E_\bullet \mapsto \tilde{E}_\bullet$ is   $\GL(n)$-equivariant, 
we conclude that $\Delta_n :\Fl_n \cong \tilde \Fl_n$ is an isomorphism.
\end{proof}

Write $\Delta_n^* : H^*(\tilde \Fl_n) \xrightarrow{\sim} H^*(\Fl_n) $
for the isomorphism of cohomology rings induced by $\Delta_n$.

\begin{definition}\label{ai-aii-sch-def}
For each $\symType \in \{\AItype,\AIItype\}$ and $w \in S_n$ define  
\[ 
[\var{\symType}_{w}] =(\Delta_n^*)^{-1} [\var{\Atype}_{w}] \in H^*(\tilde \Fl_n)
\quand
\rho^\symType_n = (\Delta_n^*)^{-1} \circ \rho_n^\Atype : \coh{\Atype} \to H^*(\tilde \Fl_n).
\]
\end{definition}

\begin{table}
\begin{center}

\def\hhline{\\ & &&  \\ [-8pt]\hline & && \\ [-8pt]}
\def\gap{\\[-8pt]&&&\\}
\begin{tabular}{| l | l | l | l |}
\hline&&& \\[-8pt]
Type $\symType$ & $G$ & $K$ & Conditions on $(V_+,V_-)$   
\hhline
AI & $\GL(n)$ & $\O_\Delta(n)$ as in \eqref{o-def} & $ V_\pm$ as in \eqref{VV-eq} with $\varepsilon=+$
\gap
AII & $\GL(n)$ with $n$ even & $\Sp_\Delta(n)$ as in \eqref{sp-def} & $ V_\pm$ as in \eqref{VV-eq} with $\varepsilon=-$  
\gap
AIII & $\GL(n)=\GL(p+q)$ & $\GL(p) \times \GL(q)$ & $\dim V_+ = p$ and $\dim V_- =q$
\hhline
BI & $\SO(2n+1)=\SO(p+q)$  & $\SSSS(\O(p) \times \O(q))$ & $\dim V_+ = p$ and $V_- = V_+^\perp$
\hhline
CI & $\Sp(2n)$ & $\GL(n)$ & $V_\pm$ isotropic with $\dim V_\pm =n$ 
\gap
CII & $\Sp(2n) = \Sp(p+q)$ & $\Sp(p) \times \Sp(q)$ &  $\dim V_+ = p$ and $V_- = V_+^\perp$
\hhline 
DI & $\SO(2n) = \SO(p+q)$ & $\SSSS(\O(p) \times \O(q))$ & $\dim V_+ = p$ and $V_- = V_+^\perp$
\gap
DIII & $\SO(2n)$ & $\GL(n)$ &  $V_\pm$ isotropic with $\dim V_\pm = n$ and \\
 & & &  $\dim(V_+\cap \langle e_1,\dots,e_n\rangle) \equiv n \modu 2)$
\gap\hline
\end{tabular}
\end{center}
\caption{Choices of subspaces $V_\pm$ for Theorem~\ref{clan-thm}. We assume that $V_+ \oplus V_-$ is $\CC^{n}\oplus (\CC^n)^\ast$ in types AI and AII, $\CC^{2n}$ in types CI and DIII, and $ \CC^{p+q}$ in the other types.
Column 2 indicates how $n$ is related to $p,q \in \NN$, which must be even in type CII. Orthogonal complements and isotropy are defined relative to $\langle\cdot,\cdot\rangle_+$ in types BI, DI, and DIII and to $\langle\cdot,\cdot\rangle_-$ in types CI and CII.
 }
\label{vv-fig}
\end{table}

\subsection{Orbit parametrizations}\label{op-sect}

Table~\ref{clan-fig} involves some additional clan terminology.
Let $\gamma$ be a clan with one-line representation $(\varepsilon_1,\varepsilon_2,\dots,\varepsilon_{n})$.
We say that $\gamma$ is \defn{matchless} if 
every $\varepsilon_i \in\{+,-\}$, 
 \defn{sign-free} if every $\varepsilon_i \in \ZZ$,
 and \defn{strict} if we do not have $\varepsilon_i = \varepsilon_{n+1-i} \in \ZZ$
 for any $i \in [n]$ with $i\neq n+1-i$.
The \defn{reversal} and \defn{negation} of  $\gamma$
are the clans $\gamma^\rev$ and $-\gamma$ represented by 
$(\varepsilon_n,\dots,\varepsilon_2,\varepsilon_1)
$ and $ (-\varepsilon_1,-\varepsilon_2,\dots,-\varepsilon_{n})$, respectively.
In the second definition, entry-wise negation swaps the symbols $+$ and $-$.

\begin{definition}
Suppose $\gamma$ is a clan with base set $X$.
\bei
\item[(a)] We say that $\gamma$ is \defn{symmetric} if $\gamma=\gamma^\rev$ and the base set is
\[ X = \begin{cases} [\pm n]=\{-n,\dots,-2,-1,1,2,\dots,n\}&\text{when $|X|=2n$ is even}, \\
[\pm n]\sqcup\{0\}=\{-n,\dots,-2,-1,0,1,2,\dots,n\} & \text{when $|X|=2n+1$ is odd}.
\end{cases}
\]

\item[(b)] We say that $\gamma$ is \defn{skew-symmetric} if $-\gamma = \gamma^\rev$ and $X=[\pm n]$ for some $n \in \NN$.

\eei
\end{definition}

We will also need 
two more esoteric clan families.

\begin{definition}We say that a clan $\gamma$ with base set $[\pm n]$ for some $n \in \NN$ is \defn{involutive} if $\gamma$ is sign-free and symmetric of even length
such that 
$ i<0 < j$ for all $ \{i<j\} \in M(\gamma)$. 
\end{definition}

Involutive clans on $[\pm n]$ are in bijection with the involutions $z=z^{-1} \in S_n$ via the map
\be\label{involutive-eq} z \quad \leftrightarrow\quad \gamma = \Bigl(\varnothing,\varnothing, \bigl\{ \{a, -z(a)\} : a \in [n]\bigr\}\Bigl).\ee

\begin{definition}
Suppose $\gamma$ is a strict clan with base set $[\pm n]$.
Then $\gamma$ is \defn{even-strict} if the number of indices $i\in I_+(\gamma) \cap [n]$
 has the same parity as the number of blocks
$\{i,j\}\in M(\gamma)$ with $0<i<j$.
\end{definition}

\begin{table}
\centerline{
\def\hhline{\\ & &  \\ [-8pt]\hline &&  \\ [-8pt]}
\def\gap{\\[-8pt]&&\\}
\begin{tabular}{| l | l | l |}
\hline& & \\[-8pt]
Type $\symType$ & Clan indexing set $\GammaX$ for $K$-orbits & Flag variety $\cF^\symType$
\hhline 
AI &  Involutive $(n,n)$-clans 
& $\tilde \Fl_n$ as in Definition~\ref{tilde-fl-def}
\gap
AII & Strict involutive $(n,n)$-clans 
& $\tilde \Fl_n$  as in Definition~\ref{tilde-fl-def}
\gap
AIII & Standard $(p,q)$-clans with $p+q=n$ & $\flags{\Atype}{n}= \Fl_{n} $ as in \eqref{isotro-eq}
\hhline 
BI & Symmetric $(p,q)$-clans with $p+q=2n+1$ & $ \flags{\Btype}{n}=\Oflags{2n+1}$ as in \eqref{isotro-eq}
\hhline
CI & Skew-symmetric $(n,n)$-clans  & $\flags{\Ctype}{n}=\Lflags{2n}$ as in \eqref{isotro-eq}
\gap
CII & Strict symmetric $(p,q)$-clans with $p+q=2n$ & $  \flags{\Ctype}{n}=\Lflags{2n}$ as in \eqref{isotro-eq}
\hhline 
DI & Symmetric $(p,q)$-clans  with $p+q=2n$ & 
$\flags{\Dtype}{n}\subsetneq \Oflags{2n}$
as in \eqref{isotro-eq}
\gap
DIII & Even-strict skew-symmetric $(n,n)$-clans  & 
$\flags{\Dtype}{n}\subsetneq \Oflags{2n}$ as in \eqref{isotro-eq}
\gap
\hline
\end{tabular}
}
\caption{
Clan indexing sets and flag varieties for Theorem~\ref{clan-thm}. 
The value of $n$ is assumed to be even in type AII and 
the parameters $p,q \in \NN$ must be even in type CII.
}\label{clan-fig}
\end{table}

Now, for each type $\symType \in \{\AItype, \AIItype, \AIIItype, \BItype, \CItype,\CIItype,\DItype,\DIIItype\}$, 
choose $G$, $K$, and $(V_+, V_-)$ as indicated in Table~\ref{vv-fig}. Then let $\GammaX$ and $\cF^\symType$ be as indicated in row $\symType$ of Table~\ref{clan-fig}. Finally, define
\be
\clorb^\symType_\gamma(V_+, V_-) = \clorb_\gamma(V_+, V_-) \cap \cF^\symType \quad \text{and} \quad \clvar^\symType_\gamma(V_+, V_-) = \overline{\clorb^\symType_\gamma(V_+, V_-)}.
\ee
There is an isomorphism from $\cF^\symType$ to the usual flag variety $G/B$
where $B$ is a Borel subgroup. Via this isomorphism, the following result 
gives a parametrization of $K\backslash G/B$.
\begin{theorem}\label{clan-thm}
The map $\gamma \mapsto \clorb^\symType_\gamma(V_+, V_-)$ is a bijection from $ \GammaX$ to the set of
 $K$-orbits  in $\cF^\symType$.
\end{theorem}

\begin{proof}
All cases except types AI and AII were proved by Wyser; specifically, see \cite[Thm.~3.2]{Wyser2013} for type AIII and \cite[Thm.~1.5.8 and Appendix A]{WyserThesis}
for the cases in types B, C, and D. We therefore assume $\symType \in \{\AItype,\AIItype\}$. 

Let $K$ be either $\O_\Delta(n)$ (when $n$ is arbitrary) or $\Sp_\Delta(n)$ (when $n$ is even),
so that $K$ preserves the 
non-degenerate symmetric or skew-symmetric form 
$[\cdot,\cdot]_\varepsilon$ from \eqref{bra-ket-eq}.
Then $V_+$ and $V_-$ are the $n$-dimensional subspaces from \eqref{VV-eq}.
Define $I_K$ to be the set of all involutions in $S_n$ in the orthogonal case when $\varepsilon=1$ and all fixed-point-free involutions in $S_n$ in the symplectic case when $\varepsilon=-1$.

For any two subspaces $V, W \subseteq \CC^n$ we have an associated map $\beta = \beta_{VW} : V \to W^*$ 
  provided by $v \mapsto [ v,\cdot ]_{\varepsilon} |_W$.
Thus, for each $z \in I_K$ we may define a set of complete flags by
\begin{equation*}
Y_z = \Bigl\{E_\bullet \in \Fl_n  : \rank( \beta : E_i \to E_j^*) = \rank z_{[i][j]} \text{ for all $i,j \in [n]$}\Bigr\}.
\end{equation*}
It is known \cite[Chapter 2]{WyserThesis} that as $z$ ranges over all elements of $I_K$, the sets $Y_z$ give the distinct $K$-orbits in $\Fl_n$.

Fix some $z \in I_K$ and define $\gamma$ to be the involutive $(n,n)$-clan given in \eqref{involutive-eq}. 
This clan is 
strict if and only if $z$ has no fixed points, 
so every element of the set of clans for type $\AItype$ or $\AIItype$ in Table~\ref{clan-fig} arises as $\gamma$ for a unique $z \in I_K$.

Now, given a complete flag $E_\bullet \in \Fl_n$ let 
$\Delta_n(E_\bullet ) = \tilde E_\bullet \in \tilde \Fl_n$
where $\tilde E_\bullet$ and $\tilde \Fl_n$ are defined as in Section~\ref{A-rem}.
Since $\Delta_n$ is a $\GL(n)$-equivariant isomorphism $\Fl_n\cong \tilde \Fl_n$,
to prove the theorem it suffices to check that 
$\Delta_n(Y_z) = \clorb_{\gamma}(V_+, V_-) \cap \tilde \Fl_n.$

To show this, let $\pi : V_+\oplus V_- \to V_+$ be the linear projection
with kernel $V_-$. 
Notice from \eqref{VV-eq} that we can write each element of $(\CC^n)^*$
in the form $\lambda_u=[u,\cdot]_\varepsilon$ for a unique $u \in \CC^n$ and that
\[ \pi(\lambda_u) = \tfrac{1}{2} u \oplus \tfrac{1}{2} \lambda_u.\]
Thus $\pi$ restricts to an isomorphism $(\CC^n)^* \xrightarrow{\sim} V_+$. We now claim that 
\be\label{delta-claim}
\clorb_{\gamma}(V_+, V_-) \cap \tilde \Fl_n
=
\left \{ F_\bullet \in \tilde \Fl_n :  \dim(\pi(F_i) + F_j) = j+\gamma(i;j) \text{ for $1\leq i < n < j\leq 2n$}\right\}.
 \ee
 
 To prove this, we first check 
that the constraints involving $\gamma(i;\pm)$ in the definition of $\clorb_{\gamma}(V_+, V_-)$ hold for all elements of $\tilde \Fl_n$. Indeed,
 if $i \in [2n]$ then 
$\gamma(i;+) = \gamma(i;-) =\max\{0, i -n\}$
as every $a \in [n]$ is part of a block in $M(\gamma)$ whose other element is $-b$ for some $b \in  [n]$.
On the other hand, if $F_\bullet \in \tilde \Fl_n$ then $F_i \subseteq (\CC^n)^\ast$ for $i \in [n]$ and $F_{2n-i} = F_i^\perp$.
Thus, if $i \in [n]$ then  \eqref{VV-eq2} implies that
$ F_i \cap V_\pm =0$ 
while if $i=2n-j \in [2n]\setminus[n]$ then 
\[\ba \dim( F_i\cap V_\pm)  &= \dim(F_j^\perp \cap V_\pm)=  \dim(F_j^\perp \cap V^\perp_\mp) = \dim((F_j + V_\mp)^\perp)
\\& = 2n -  \dim(F_j + V_\mp) = 2n - \dim(F_j) - \dim(V_\mp) = n-j = i-n.
\ea
\]
Hence, for any $i \in[2n]$ and $F_\bullet \in \tilde \Fl_n$ we have $\dim(F_i \cap V_\pm)  = \max\{0,i-n\}= \gamma(i;\pm)$.

Next, fix some  $F_\bullet \in \tilde \Fl_n$.
If  $1\leq i < j \leq n$
then $\gamma(i;j) = i$ and $F_i\subsetneq F_j \subseteq (\CC^n)^*$ which is disjoint from $V_+$. In this case, since $\pi$ is injective on $(\CC^n)^*$, we have
\[
\dim(\pi(F_i) + F_{j})  = 
\dim \pi(F_i) + \dim F_{j}  = \dim F_i+ \dim F_{j} =i+j = \gamma(i;j)+j.
\] 
Alternatively,
if
$n\leq i < j \leq 2n$ then $\gamma(i;j) = 2n-j$ and $(\CC^n)^* \subseteq F_i\subsetneq F_j$ so 
\[
\dim(\pi(F_i) + F_{j})  = 
\dim(V_+ + F_{j})  = \dim(\CC^n\oplus (\CC^n)^*) =2n = \gamma(i;j)+j.
\]
This shows that the conditions involving $\gamma(i;j)$ in Definition~\ref{clan-orb-def} hold automatically
if $i\geq n$ or $j\leq n$, proving \eqref{delta-claim}.

To show that $\Delta_n(Y_z)$ coincides with \eqref{delta-claim}, fix some  $E_\bullet \in \Fl_n$
and let $F_\bullet = \Delta_n(E_\bullet)$. 
Suppose  $i \in [n]$ and $j\in[n-1]$.
Then we have $\pi\bigl(\ann(E_{j})\bigr) = \bigl\{ u \oplus \lambda_u : u \in E_{j}^\perp\bigr\}$
where $E_{j}^\perp$ denotes the orthogonal complement in $\CC^n$ relative to the form $[\cdot,\cdot]_\varepsilon$.
Thus
\[
\pi(F_{n-j}) + F_{n+i} = \pi\bigl(\ann(E_{j})\bigr) + \bigl(E_{i}\oplus (\CC^n\bigr)^*)
=
\bigl(E_{j}^\perp + E_{i}\bigr)\oplus (\CC^n)^*
.
\]
We therefore have
\begin{align*}
\dim(\pi(F_{n-j}) + F_{n+i}) &
= n + \dim\bigl(E_{j}^\perp + E_{i}\bigr)\\&
= n + (n-j) + i  - \dim\bigl(E_{j}^\perp \cap E_{i}\bigr)\\
&= 2n + i - j  - \dim \ker\bigl(\beta : E_{i} \to E_{j}^*\bigr)\\
&
= 2n - j + \rank\bigl(\beta : E_{i} \to E_{j}^*\bigr).
\end{align*}
Having $E_\bullet \in Y_z$ means that 
$\rank(\beta : E_i \to E_j^*) = \rank z_{[i][j]}$,
whereas  if $F_\bullet \in \clorb_{\gamma}(V_+,V_-)$ then we require 
$\dim(\pi(F_{n-j}) + F_{n+i}) = n+i + \gamma(n-j; n+i)$.
Hence we just need to check that 
\[
 n -i -j + \rank z_{[i][j]} = \gamma(n-j; n+i) .
\] This is straightforward,
as the right hand side is just 
\[\ba
\gamma(n-j; n+i) &= \# \bigl\{ \{a,-b\} \in M(\gamma): 0<i<a\text{ and }0<j<b\bigr\}\\&=
\# \{ a \in [n] : 0<i<a\text{ and }0<j<z(a)\}.
\ea
\]
This is exactly the number of 1's below the first $i$ rows and to the right of the first $j$ columns in the permutation matrix of $z$,
%
%
%the blocks $\{a,-z(a)\}\in M(\gamma)$ for $ a \in [n]$ correspond exactly to the coordinates $(a,b)$ of the $1$'s in the permutation matrix of $z$. Since we have  $a \leq i$ and $ 2n-j < 2n-b+1$ if and only if $a \leq i$ and $b \leq j$, which means that $(a,b)$ is weakly northwest of $(i,j)$, the blocks of $M(\gamma)$ contributing to $\gamma(i;2n-j)$ are in bijection with the $1$'s contributing to $\rank z_{[i][j]}$.
which by inclusion-exclusion is 
%the total number of $1$'s in the matrix (which is $n$), minus the number of 1's in the first $i$ rows (which is $i$),
%minus the number of $1$'s in the first $j$ columns (which is $j$),
%plus the overcounted number of $1$'s in the top left $i\times j$ block
%(which is $ \rank z_{[i][j]}$), which gives 
 $n -i -j + \rank z_{[i][j]} $.
%This completes the proof.
\end{proof}

Going forward, when $\gamma \in\GammaX$ we set 
$
\clorb^\symType_\gamma:=\clorb^\symType_\gamma(V_+, V_-)
$
and
$
\clvar^\symType_\gamma:=\clvar^\symType_\gamma(V_+, V_-)
$
 for an arbitrary choice of $V_\pm$  as in Table~\ref{vv-fig}. 
As with Schubert classes, this choice has no effect on the associated
cohomology classes $[\clvar^\symType_\gamma] \in H^*(\cF^\symType)$.

\subsection{Clan Schubert polynomials}\label{clan-sch-sect}

Continue to define $\GammaX$ and $\cF^\symType$ as in Table~\ref{clan-fig}
for a fixed   $\symType \in \{\AItype,\AIItype,\AIIItype,\BItype,\CItype,\CIItype,\DItype,\DIIItype\}$.
 Write $\groupType \in \{\Atype,\Btype,\Ctype,\Dtype\}$
 for the classical group type consistent with $\symType$, given explicitly by
 \be\label{consistent-eq}
\groupType=
\begin{cases}
\Atype&\text{if }\symType\in\{\AItype,\AIItype,\AIIItype\},\\
\Btype&\text{if }\symType=\BItype,\\
\Ctype&\text{if }\symType\in\{\CItype,\CIItype\},\\
\Dtype&\text{if }\symType\in\{\DItype,\DIIItype\}.
\end{cases}
\ee
To simplify many later statements, we define
\be
\altY_n := \altX_n,
\qquad 
\coh{\symType} := \coh{\groupType},
\qquad
\fS^{\symType}_w := \fS^{\groupType}_w,
\qquand
F^{\symType}_w := F^{\groupType}_w.
\ee
Definition~\ref{ai-aii-sch-def} has already specified 
$
[\var{\symType}_w]\in H^*(\tilde \Fl_n)
$
and
$
\rho^\symType_n  : \coh{\Atype} \to H^*(\tilde \Fl_n)
$ when $\symType \in \{\AItype,\AIItype\}$.
For classical types $\symType \notin \{\AItype,\AIItype\}$, the flag variety $\cF^\symType$
is the same as the one whose cohomology ring 
contains the relevant Schubert classes, so
we can more directly set 
\be[\var{\symType}_w]:=[\var{\groupType}_w]\qquand \rho^\symType_n := \rho^\groupType_n.\ee

We begin this section by reviewing Brion's formula \cite{Brion2001} for the 
 expansion of  $[\clvar^\symType_\gamma] \in H^*(\cF^\symType)$ 
into Schubert classes.
This involves the following \defn{weak order graph}
defined in \cite[\S1]{Brion2001}  (see also \cite[\S1.4]{WyserThesis}).
Given flags $E_\bullet,F_\bullet \in \Fl_n$, recall the 
definition of the permutation $\pos(E_\bullet,F_\bullet)$
from Proposition~\ref{pos-prop}.
When $\symType \in \{\AItype, \AIItype\}$, to correct for our unorthodox choice of flag variety, we set 
\be
\sigma_\symType(E_\bullet,F_\bullet) = \pos(\Delta_n^{-1} E_\bullet,\Delta_n^{-1}F_\bullet ) \in S_n
\quad
\text{for $E_\bullet,F_\bullet \in \tilde \Fl_n$,}
\ee
where $\Delta_n$ is the map from Proposition~\ref{delta-prop}.
In all other types, let $\sigma_\symType(E_\bullet,F_\bullet)=\pos(E_\bullet,F_\bullet)$
 for $E_\bullet,F_\bullet \in \cF^\symType$. Then  $\sigma_\symType(E_\bullet,F_\bullet) \in \altY_n$ by Proposition~\ref{pos-prop}.
 
\begin{definition}[\cite{Brion2001}]
 The weak order graph of type $\symType$ has  vertex set $\GammaX$
and directed edges labeled by elements $s\in S$ of the set of simple reflections
for the Weyl group $\altY_n $.
Define 
\[ \cR_s = \Bigl\{ (E_\bullet,F_\bullet) \in \cF^\symType\times \cF^\symType : \sigma_\symType(E_\bullet,F_\bullet) \in \{1,s\}\Bigr\} \qquad\text{for each }s \in S,
\]
and let $\pi_i : \cR_s \to \cF^\symType$ for $i \in \{1,2\}$ be the projection
on the $i$th factor. Then 
\[
\beta \xrightarrow{s}\gamma \qquad\text{for $\beta,\gamma \in \GammaX$ and $s \in S$}
\]
is an edge in the weak order graph
if and only if 
\[ \beta\neq \gamma \quand \clvar^\symType_\gamma = \pi_2\bigl(\pi_1^{-1}(\clvar^\symType_\beta)\bigr).
\]
In this case the \defn{degree} of the edge is defined to be the 
generic degree of the map $\pi_1^{-1}(\clvar^\symType_\beta)\to \clvar^\symType_\gamma$ obtained by restricting $\pi_2$,
which is always 1 or 2. 
\end{definition}

The preceding definition is different from (but equivalent to) the description of the weak order graph
in \cite{Brion2001,WyserThesis}. It has the advantage of being formulated directly in terms of the designated flag variety $\cF^\symType$ rather than $G/B$.
Wyser provides many useful examples of weak order graphs in classical types in
\cite[App.~B]{WyserThesis}.

The weak order graph has the following additional properties. First, there is always  a unique sink vertex $\gammaDense \in \GammaX$
indexing the only dense $K$-orbit in $G/B$ (see \cite[Table 2]{M2025}).
If $\gamma \in \GammaX$
and
\[\gamma=\gamma^0 \xrightarrow{s_1}\gamma^1\xrightarrow{s_2} \cdots \xrightarrow{s_k}\gamma^k= \gammaDense\] 
is any directed path to the sink vertex,
then $w=s_1s_2\cdots s_k$
 is  a reduced expression for an element of the Weyl group $\altY_n$.
Define $\cABrion^\symType(\gamma)\subseteq \altY_n$ to consist of   all elements $w$ that arise from paths in this way.

Every reduced expression for $w \in \cABrion^\symType(\gamma)$ labels some path from $\gamma$ to $\gammaDense$, and 
all of these paths have the same number of degree 2 edges, which we denote as
 $d^\symType_\gamma(w)$.
All elements of $\cABrion^\symType(\gamma)$ have the same length,
which is equal to the codimension of $\clvar^\symType_\gamma$ in $\cF^\symType$
(see \cite[Table 4]{M2025}).

The preceding constructions and following theorem
apply to general symmetric pairs in arbitrary type,
though our presentation is only intended to handle the classical cases.

 \begin{theorem}[Brion \cite{Brion2001}]
 \label{brion-thm}
For each $\gamma \in \GammaX $ it holds that 
\[\label{brion}
 \textstyle
 [\clvar^\symType_\gamma] = \sum_{w\in \cABrion^\symType(\gamma)} 2^{d^\symType_\gamma(w)} [\var{\symType}_{w^{-1}}] \in H^*(\cF^\symType).
\]
\end{theorem}

The edges in the weak order graph have combinatorial descriptions
in terms of the relevant clan indices \cite{WyserThesis}. This makes it possible to explicitly describe the sets $\cABrion^\symType(\gamma)$ and give a formula for each map $d^\symType_\gamma$. This is done for 
types AI, AII, and AIII in \cite{CJW}, for types BI, CI, and CII in \cite{HM} (see the corrected arXiv version), and in all classical types in \cite{M2025}. In particular,  \cite[Table~4]{M2025} gives
\be\label{d-fn-eq}
\ba d^\symType_\gamma&=0\quad&&\text{if $\symType \in \{\AIItype,\AIIItype,\CIItype,\DIIItype\}$,}
\\
d^\symType_\gamma(v)&=d^\symType_\gamma(w)\text{ for all $v,w \in \cABrion^\symType(\gamma)$}
\quad&&\text{if $\symType \in \{\AIItype,\AIIItype,\CIItype,\DIIItype,\AItype, \DItype \}$}.
\ea
\ee

The following definitions are natural
given Theorem~\ref{brion-thm}
and can be made comparatively explicit using  \cite{M2025}.  We will have more to say below about the geometric relevance
of these constructions.

\begin{definition}\label{clan-sch-def}
Fix a classical type $\symType$ as in Tables~\ref{vv-fig} and \ref{clan-fig} 
and suppose $\gamma \in \Gamma^\symType$. Then let
\be\label{clan-sch-eq}
\textstyle
 {\widehat \fS}^{\symType }_\gamma = \sum_{w \in \cABrion^\symType(\gamma)} 2^{d^\symType_\gamma(w)}  { \fS}^{\symType }_{w^{-1}}
\qquand
\textstyle
{\iF}^{\symType }_\gamma = \sum_{w \in \cABrion^\symType(\gamma)} 2^{d^\symType_\gamma(w)}  F^{\symType }_{w^{-1}}.
 \ee
\end{definition}
Outside type AIII,
one may characterize the polynomials ${\widehat \fS}^{\symType }_\gamma$
by a stability property
similar to Definition~\ref{sch-def}, as we now explain.
For classical types  $\symType \in \{\AItype, \AIItype, \CItype,\DIIItype\}$, 
we write   $\GammaX_n=\GammaX$ and $\cF^\symType_n=\cF^\symType$
when we wish to indicate the dependence on the rank.
To make this notation well-defined for all $n\in \NN$
we set $\Gamma^{\AIItype}_n = \varnothing$ when $n$ is odd.

For $\symType \in \{\AIIItype, \BItype, \CIItype,\DItype\}$, 
we similarly write  $\GammaX_{p,q} =\GammaX$ and $\cF^\symType_n=\cF^\symType$.
Since the sets $\GammaX_{p,q} $ are disjoint as $p$ and $q$ vary, we may introduce one notation $\GammaX_n $ for all classical types by setting
\[
\Gamma^\AIIItype_n = 
\bigsqcup_{\substack{p,q\in \NN \\p+q=n}} \Gamma^\AIIItype_{p,q},
\qquad
\Gamma^\BItype_n = 
\bigsqcup_{\substack{p,q\in \NN \\p+q=2n+1}} \Gamma^\BItype_{p,q},
\qquad
\Gamma^\CIItype_n = 
\bigsqcup_{\substack{p,q\in 2\NN \\p+q=2n}} \Gamma^\CIItype_{p,q},
\qquad
\Gamma^\DItype_n = 
\bigsqcup_{\substack{p,q\in \NN \\p+q=2n}} \Gamma^\DItype_{p,q}.
\]

\begin{definition}
Given a clan $\gamma=(I_+,I_-,M)$ with base set $[\pm n]$ or $[\pm n]\sqcup \{0\}$, define 
\[
\ba
\gamma \times 1 &= \Bigl(I_+,I_-, M\sqcup \bigl\{\{-n-1,n+1\}\bigr\}\Bigr),
\\
\gamma \times 21 &= \Bigl(I_+, I_-,M\sqcup \bigl\{\{-n-2,n+1\},\{-n-1,n+2\}\bigr\}\Bigr).
\ea
\]
If $\gamma$ has a one-line representation $(c_1,c_2,\dots,c_N)$ then we can write
\[ \gamma \times 1  = (A,c_1,c_2,\dots,c_N,A)
 \quand
\gamma \times 21  = (A,B,c_1,c_2,\dots,c_N,A,B)
\]
 using any distinct $A,B \in \ZZ\setminus \{c_1,c_2,\dots,c_N\}$.
 When $\gamma$ is a clan with base set $[n]$
 and one-line representation $(c_1,c_2,\dots,c_n)$, let $1\times \gamma \times 1$
 be the clan with base set $[n+2]$ and one-line representation \[(A,c_1,c_2,\dots,c_n,A)\quad\text{for any }A \in\ZZ\setminus\{c_1,c_2,\dots,c_n\}.\]
In this last case we have $I_\pm(1\times \gamma \times 1) = 1 + I_\pm(\gamma)$.
\end{definition}

 Let $1_\symType =1$ for $\symType \in \{\AItype,\BItype,\CItype,\DItype\}$ and let $1_\symType =21$ for $\symType \in \{\AIItype,\CIItype,\DIIItype\}$.
For $m\geq 1$ define 
\be
\gamma\times 1_\symType^m = (\gamma\times 1_\symType)\times 1_\symType^{m-1}
\qquad
\text{where}\qquad
\gamma\times 1_\symType^0=\gamma.
\ee
Let $k_\symType \in\{1,2\}$ be the length of the word $1_\symType$.
Notice that $1_\symType$ and $k_\symType$ are only defined for $\symType\neq\AIIItype$.
 \begin{lemma}\label{stab-lem}
 Suppose $\gamma \in \GammaX_n$ for some classical type $\symType$. 
 \bei

 \item[(a)] If $\symType\neq \AIIItype$ and $k=k_\symType$, then  $\gamma\times 1_\symType \in \GammaX_{n+k}$ and it holds that
 \[\cABrion^\symType(\gamma\times 1_\symType) = \Bigl\{w \times 1^k : w \in \cABrion^\symType(\gamma)\Bigr\}
 \quand
 d^\symType_{\gamma\times 1_\symType }(w \times 1^k) = d^\symType_\gamma(w)\text{ for }w \in \cABrion^\symType(\gamma).
 \]

 \item[(b)] If $\symType = \AIIItype$ 
 then $1\times \gamma\times 1 \in \Gamma^\symType_{n+2}$ and
   $\cABrion^\symType(1\times \gamma\times 1) = \Bigl\{1\times w \times 1 : w \in \cABrion^\symType(\gamma)\Bigr\}$.
  \eei
 \end{lemma}

 \begin{proof}
 In part (a), the claim that $\gamma\times 1_\symType \in \GammaX_{n+k}$ 
 is immediate,
 and the other desired identities are   consequences
 of results in \cite{M2025}.
 Specifically, by  \cite[Thms.~1.2 and 1.3]{M2025},
each set $\cABrion^\symType(\gamma)$ is a union of disjoint upper sets of the form
$\left
\{ w \in  \altY_n: \mathsf{gen}^G_K(z,M) \precsim^G_K w
\right \}$
where 
 $\precsim^G_K$ is a type-dependent transitive relation on the Weyl group, $z \in \altY_n$ is the image of $\gamma$ under the modified \defn{Richardson-Springer map} $\psi^G_K : \Gamma^\symType_n \to \altY_n$ defined in \cite[Table~2]{M2025},
 $\mathsf{gen}^G_K(z,M) \in \altY_n$ is a distinguished generator,
and 
 $M$ ranges over a certain set of \defn{$\gamma$-aligned shapes}.

The definitions in \cite[Sections 5, 6, and 7]{M2025} show that passing from $\gamma$ to $\gamma\times 1_\symType$ leaves the set of aligned shapes unchanged, sends $z \mapsto z\times 1_\symType$, and applies  the map $w \mapsto w\times 1^k$ to each generator.
The descriptions in \cite{M2025}
show that $\{ w \in \altY_{n+k} : v\times 1^k \precsim^G_K w\} = \{ w\times 1^k : v \precsim^G_K w \in \altY_n\}$,
which implies 
the formula for $\cABrion^\symType(\gamma\times 1_\symType)$. We have $d^\symType_{\gamma\times 1_\symType }(w \times 1^k)  = d^\symType_{\gamma}(w)$ for $w \in \cABrion^\symType(\gamma)$ by \cite[Prop.~3.13 and Table 4]{M2025}.

One can obtain part (b)
 in a similar way, but more directly this statement is \cite[Prop.~40]{BurksPawlowski}.
 \end{proof}

 Our main application of the preceding lemma is the following theorem.
 
 \begin{theorem}\label{clan-sch-thm}
 Let  $\symType \neq\AIIItype$ be a classical type
and suppose $\gamma \in \GammaX_n$. Set $k=k_\symType \in\{1,2\}$.
 \bei
 \item[(a)] ${\widehat \fS}^{\symType }_\gamma$ is the unique element of $\coh{\symType }$ such that 
 $\textstyle \rho^\symType_{n+k m}  \bigl({\widehat \fS}^{\symType }_{\gamma}\bigr) =   [\clvar^\symType_{\gamma\times 1_\symType^m}] \in H^*(\cF^\symType_{n+k m})$
 for all $m \in \NN$.
 
 \item[(b)] It holds that ${\widehat \fS}^{\symType }_\gamma = {\widehat \fS}^{\symType }_{\gamma\times 1_\symType}$ and ${\iF}^{\symType }_\gamma = {\iF}^{\symType }_{\gamma\times 1_\symType}$.
 \eei
 \end{theorem}
 
  The type AI and AII instances of this result  
   follow from work of Wyser and Yong \cite{WyserYong}, who studied
 the polynomials ${\widehat \fS}^{\AItype }_{\gamma }$ and ${\widehat \fS}^{\AIItype }_{\gamma }$; see also \cite[Thm.~1.1]{MP2020}.
  For the other classical types, this theorem appears to be new, though it is likely known to experts.
  
 \begin{proof}
Lemma~\ref{stab-lem}
implies that ${\widehat \fS}^{\symType }_{\gamma} = {\widehat \fS}^{\symType }_{\gamma\times 1_\symType^m}$ for all $m \in \NN$,
so by Theorem~\ref{brion-thm}
and Definition~\ref{sch-def}
we have
$\rho_{n+km}^\symType\bigl({\widehat \fS}^{\symType }_{\gamma}\bigr) = \rho_{n+km}^\symType\bigl({\widehat \fS}^{\symType }_{\gamma\times 1_\symType^m}\bigr) = [\clvar^\symType_{\gamma\times 1_\symType^m}] \in H^*(\cF_{n+km}^\symType)$.
The polynomial ${\widehat \fS}^{\symType }_\gamma$ is the unique element of $\coh{\symType }$ with this property, since the difference between two such elements 
would be a finite linear combination of Schubert polynomials in  $\bigcap_{m \in \NN} \ker(\rho_{n+km}^\symType)$ which is zero by \eqref{ker-rho-eq}.

This proves part (a). Part (b) follows from Lemma~\ref{stab-lem}
in view of \eqref{terminal-stab-eq}.
\end{proof}

\begin{remark}\label{a3-remk}
Although the preceding result does not apply to type $\symType=\AIIItype$,
the polynomials ${\widehat \fS}^{\AIIItype}_{\gamma}$ are 
still geometrically meaningful: indeed, Theorem~\ref{brion-thm}
implies that 
\be\label{a3-rho-eq} \rho^\Atype_n\bigl({\widehat \fS}^{\AIIItype}_{\gamma}\bigr) =   [\clvar^\AIIItype_{\gamma}] \in H^*(\Fl_{n})\quad\text{for all }\gamma \in \Gamma^\AIIItype_n.
\ee
We also mention that the identities \eqref{terminal-stab-eq} and \eqref{initial-stab-eq} imply through Lemma~\ref{stab-lem} that 
\be
{\iF}^{\AIIItype}_{\gamma} = {\iF}^{\AIIItype}_{1\times \gamma\times 1}.
\ee
The polynomials ${\widehat \fS}^{\AIIItype}_{\gamma}$
(along with an equivariant generalization)
were studied by Wyser and Yong in \cite{WyserYong0}, where they are inductively
defined using certain divided difference operators. 
Burks and Pawlowski \cite[Lem.~50]{BurksPawlowski} supply
a proof that the construction in \cite{WyserYong0} coincides with the polynomial
${\widehat \fS}^{\AIIItype}_{\gamma}$ in Definition~\ref{clan-sch-def}
(compare with \cite[Def.~37]{BurksPawlowski}). 
The result
\cite[Prop.~2.9]{WyserYong0} provides another perspective on the geometric naturality of these polynomials.
\end{remark}

We note one miscellaneous property of 
${\widehat \fS}^{\DItype}_{\gamma}$ and 
${\iF}^{\DItype}_{\gamma}$ before concluding this section.
Recall that $t_0 =(-1,1)$ is the signed permutation interchanging $\pm1$ and fixing $0$, and that $w^\diamond = t_0 w t_0$ for $w \in \altD_n$.
Given any symmetric or skew-symmetric clan $\gamma = (I_+, I_-,M)$, define 
\be\label{gamma-diamond-eq}
\gamma^\diamond = (I_+,I_-,M^\diamond)
\qquad\text{where }
M^\diamond=\Bigl\{\bigl\{ t_0(i), t_0(j)\bigr\} : \{ i,j\} \in M\Bigr\}.
\ee
Also recall the ring involution $\sigmaD : \coh{\Dtype} \to \coh{\Dtype}$ used in Lemma~\ref{d-schub-lem}.

\begin{lemma}
\label{d-clan-schub-lem}
Let $ \gamma \in \Gamma^{\DItype}_{p,q}$. Then $\gamma^\diamond \in \Gamma^{\DItype}_{p,q}$ holds along with
${\widehat \fS}^{\DItype}_{\gamma^\diamond} = \sigmaD\bigl({\widehat \fS}^{\DItype}_{\gamma}\bigr)$ and 
${\iF}^{\DItype}_{\gamma^\diamond}={\iF}^{\DItype}_{\gamma}$ as 
\be\label{d-lem-eq} \cABrion^\DItype(\gamma^\diamond) = 
\Bigl\{w^\diamond : w\in \cABrion^\DItype(\gamma)\Bigr\}
\quand
d^\DItype_{\gamma^\diamond}(w^\diamond)
=
d^\DItype_{\gamma}(w)\text{ for all } w\in \cABrion^\DItype(\gamma).
\ee
\end{lemma}

\begin{proof}
It is evident that $\gamma^\diamond \in \Gamma^{\DItype}_{p,q}$, since this clan is still symmetric with the same signs as $\gamma$.
By Lemma~\ref{d-schub-lem},
it suffices to check the identities \eqref{d-lem-eq}.
These hold because $\gamma_1 \xrightarrow{s} \gamma_2$ is an edge in the weak order graph for type DI if and only if $\gamma_1^\diamond \xrightarrow{s^\diamond} \gamma_2^\diamond$ is also an edge, and both edges have the same degree. These claims follow from \cite[Thm.~3.1]{M2025}.
\end{proof}

\section{Noncrossing formulas}\label{noncr-sect}

Beyond the initial work of Wyser and Yong \cite{Wy13,Wy16,WyserYong0,WyserYong},
the classes $[\clvar^\symType_\gamma]$, polynomials ${\widehat \fS}^{\symType }_{\gamma}$
and symmetric functions ${\iF}^{\symType }_{\gamma}$
have been extensively studied for types $\symType \in \{\AItype,\AIItype\}$
\cite{HMP1,HMP4,HMP5,HMP6,MP2020,Pawlowski}
and (to a lesser degree) type $\symType=\AIIItype$  \cite{BurksPawlowski,CFXY,PechenikWeigandt}. 
Many explicit formulas exist in these cases.
The goal of this section is to extend these formulas
to the remaining classical types.

We focus on the cases with $\symType\notin\{ \AItype, \AIItype\}$,
which can be divided into two families. Assume for the moment that $\gamma \in \Gamma^\symType$ is a \defn{noncrossing} clan,
meaning  there are no blocks $\{a_1,b_1\},\{a_2,b_2\} \in M(\gamma)$ with $a_1<a_2<b_1<b_2$.
Such clans are called \defn{$(1,2,1,2)$-avoiding} in \cite{Wyser2012}.
Then:
\bei

\item[(a)] In types AIII, CI, and DIII, we will see that
$\clvar^\symType_\gamma(V_+, V_-)$ is a \defn{Richardson variety} in $\cF^\symType$
and that ${\widehat \fS}^\symType_\gamma$ is the product of two Schubert polynomials, both labeled by inverse Grassmannian elements of the Weyl group (up to the diagram automorphism in odd rank for type DIII).
This will imply that ${\iF}^\symType_\gamma$ is the product of two Schur functions (in type AIII), two Schur Q-functions (in type CI), or two Schur P-functions (in type DIII).

\item[(b)] Meanwhile, in types BI, CII, and DI,
the variety $\clvar^\symType_\gamma(V_+, V_-)$ is the intersection of $\cF^\symType$ with a  type A inverse Grassmannian Schubert variety.
The polynomial
${\widehat \fS}^\symType_\gamma$, in turn, is a specialization of a type A inverse Grassmannian \defn{back-stable Schubert polynomial},
while
${\iF}^\symType_\gamma$ is a single \defn{Schur $S$-function} arising from a specialization of an ordinary Schur function.
\eei
The following sections explain how to deduce these results from work of Wyser \cite{Wyser2012,Wyser2013}.

\subsection{Types AIII, CI, and DIII}

Recall, from Definition~\ref{invgr-def}, our description of the inverse Grassmannian Schubert variety $\invgr_I(V)$ for subsets $I \subseteq [n]$ and $|I|$-dimensional subspaces $V\subseteq \CC^n$. 
Given a clan $\gamma$, define 
\[ L(\gamma) =\Bigl\{ a : \{a,b\} \in M(\gamma) \text{ with } a< b\Bigr\}
\quand
 R(\gamma) =\Bigl\{ b : \{a,b\} \in M(\gamma) \text{ with } a< b\Bigr\}
.
\]
Recall from \eqref{d-eq} that $g_I = \sort_<(I^c)\sort_<(I) \in S_n$
for $I \subseteq [n]$ where $I^c=[n]\setminus I$.

\begin{theorem}[{\cite[Thm.~3.8 and Rem.~3.9]{Wyser2013}}] \label{thm:richardson}
Fix $p,q\in \NN$ with $p+q=n$.
  Choose complementary subspaces $V_+,V_-\subseteq\CC^{n}$ with $p=\dim(V_+) $ and $ q	=\dim(V_-)$.
Let $\gamma \in \Gamma^\AIIItype_{p,q}$ be noncrossing. Then 
\begin{equation}\label{richardson-eq}
\clvar_\gamma(V_+, V_-) = \invgr_{P}(V_+) \cap \invgr_{Q}(V_-)
\end{equation}
for the sets $P=P(\gamma):= I_+(\gamma) \sqcup R(\gamma)$
and
$Q= Q(\gamma):= I_-(\gamma) \sqcup R(\gamma)$.
\end{theorem}

Notice that $|P|=p$ and $|Q|=q$.

\begin{proof}
We briefly explain how to translate \cite{Wyser2013} to our conventions. 
Let $V_+$ and $V_-$
be as in Remark~\ref{clan-rmk}.
From Remark~\ref{schubert-rmk} and 
 Proposition~\ref{invgr-prop},
we have
$
\clvar_\gamma(V_+, V_-)  = \overline{Q_\gamma}
$ in the notation of \cite{Wyser2013},
along with 
$\invgr_{P}(V_+) = X_{w^\Atype_0 u}$
and
$\invgr_{Q}(V_-)=X^{v}$ 
for $u = g_{P}^{-1}$ and $v = g_{Q}^{-1}$.
The permutations $w^\Atype_0 u$ and $v$ are the ones
denoted $u(\gamma)$ and $v(\gamma)$ in \cite[Rem.~3.9]{Wyser2013};
now invoke \cite[Thm.~3.8]{Wyser2013}.
\end{proof}

When $I =\{a_1<\dots<a_l\} \subseteq [n]$ and $I^c  =[n]\setminus I= \{b_1<\dots<b_k\}$, we define a partition
\be\label{lambda-eq} \lambda^n_I = (k + 1-a_1, k + 2-a_2,\dots,n-a_l) = (b_k-k,\dots,b_3-3,b_2-2,b_1-1)^\top.\ee
This is the usual \defn{shape} of the permutation $g_I^{-1} \in S_n$.
For example, 
$
\lambda^7_{\{1,4,6\}} = (4,2,1)=(3,2,1,1)^\top$.
It is well-known (see \cite[Cor.~2.6.10]{Manivel} or \cite[Prop.~2.5]{WyserYong0}) that the type A Schubert polynomial of 
the inverse Grassmannian permutation $g_I^{-1} \in S_n$ may be expressed as  
\be\label{inv-gr-eq}
\fS^{\Atype}_{g_{I}^{-1}} = s_{\lambda}(X_{\phi})\quad\text{for $\lambda=\lambda^n_I$ and $\phi = \sort_<(I)$,}
\ee where our notation for the \defn{flagged Schur polynomial} $s_{\lambda}(X_{\phi})$ follows \cite[Def.~42]{BurksPawlowski}. One then also has
\be\label{F-gr-eq}
F^{\Atype}_{g_{I}^{-1}} = s_{\lambda}
\quad
\text{for }\lambda=\lambda^n_I.
\ee

Theorem~\ref{thm:richardson} implies the following polynomial and symmetric function
 identities. For matchless clans, these results 
 are already identified explicitly in \cite{BurksPawlowski,WyserYong0}; see \cite[Lem.~50 and Thm.~53]{BurksPawlowski}. 
 
\begin{theorem}\label{AIII-thm}
Let $\gamma \in \Gamma^\AIIItype_{n}$  be noncrossing.
Set $P=P(\gamma)$ and $Q=Q(\gamma)$. 
Then \[
{\widehat \fS}^{\AIIItype}_\gamma = \fS^{\Atype}_{g_{P}^{-1}} \fS^{\Atype}_{g_{Q}^{-1}}
\qquand
{\iF}^{\AIIItype}_\gamma = s_{\lambda} s_{\mu}
\]
for the partitions $\lambda=\lambda^n_P$ and $\mu = \lambda^n_Q$.
\end{theorem}

\begin{proof}
The first identity is implicit in \cite{WyserYong0} (see \cite[Prop.~2.5 and Thm.~3.2]{WyserYong0}); what follows is an alternate proof.
Write $u=g_{P}^{-1}$ and $v=g_{Q}^{-1}$.
The intersection in \eqref{richardson-eq} is proper and reduced \cite[\S2.1]{Wyser2012}
so $[\clvar_\gamma] = [X_u][X_v] \in H^*(\Fl_n)$,
whence $\rho^\Atype_n(\fS^{\Atype}_{u} \fS^{\Atype}_{v}) = 
\rho^\Atype_n(\fS^{\Atype}_{u})\rho^\Atype_n( \fS^{\Atype}_{v}) =  \rho^\Atype_n({\widehat \fS}^{\AIIItype}_\gamma)$
by Definition~\ref{sch-def} and \eqref{a3-rho-eq}.
The map $\rho^\Atype_n : \coh{\Atype}\to H^*(\Fl_n)$ is not injective,
so we cannot immediately deduce the first equality in the result statement. 

Instead, let 
$\cH_n$ be the $\ZZ$-span of all monomials $x_1^{a_1}x_2^{a_2}\cdots x_{n-1}^{a_{n-1}}$ with each exponent $a_i \in \{0,1,2,\dots,n-i\}$. 
The  set $\{ \fS^{\Atype}_w : w \in S_n \}$ is a $\ZZ$-basis for $\cH_n$ by
\cite[Prop.~2.5.3]{Manivel}
and 
 $\rho^\Atype_n$ restricts to an isomorphism of $\ZZ$-modules $\cH_n\to H^*(\Fl_n)$ by \cite[Thm.~3.6.18]{Manivel}.
It follows that ${\widehat \fS}^{\AIIItype}_\gamma \in \cH_n$ 
since $\cABrion^\AIIItype(\gamma)\subseteq S_n$.
To deduce that this is equal to $\fS^{\Atype}_{u} \fS^{\Atype}_{v} $
 we just need to know  that the product is also in $\cH_n$.
 For noncrossing $\gamma$, this containment is exactly \cite[Claim~2.7]{WyserYong0}.

 Our argument to prove the remaining symmetric function identity
 is slightly different from the proof of \cite[Thm.~53]{BurksPawlowski},
 which applies in the matchless case when $P$ and $Q$ are disjoint.
Let $\phi_P = \sort_<(P)$ and $\phi_Q = \sort_<(Q)$.
We have just shown that 
${\widehat \fS}^{\AIIItype}_\gamma = s_{\lambda}(X_{\phi_P}) s_{\mu}(X_{\phi_Q} )$. If we define 
$ 1^m \times \gamma \times 1^m = 1^{m-1}\times (1\times \gamma \times 1)\times 1^{m-1}$ where $1^0\times \gamma\times 1^0=\gamma$,
then $1^m \times \gamma \times 1^m \in \Gamma^\AIIItype_{2m+n}$ is still noncrossing for all $m \in \NN$ and it follows that ${\widehat \fS}^{\AIIItype}_{1^m\times \gamma\times 1^m} = s_{\lambda}(X_{m+\phi_P}) s_{\mu}(X_{m+\phi_Q} )$.
Lemma~\ref{stab-lem} now implies that ${\iF}^{\AIIItype}_\gamma$ is given by replacing each variable $x_i$ by $z_i$ in $\lim_{m\to \infty} s_{\lambda}(X_{m+\phi_P}) s_{\mu}(X_{m+\phi_Q} )$.
It is clear from the tableau definition of $s_\lambda(X_\phi)$ (see, e.g., \cite[Def.~42]{BurksPawlowski}) that this  recovers $s_{\lambda}s_{\mu}$.
 \end{proof}

\begin{example}\label{AIII-ex}
If $n=8$ and 
$\gamma = (1,+,2,2,3,3,-,1)\in  \Gamma^\AIIItype_{4,4}$
in one-line notation, then we have 
$P = \{2,4,6,8\}$ and $Q=\{4,6,7,8\}$
along with
${\widehat \fS}^{\AIIItype}_\gamma = \fS^{\Atype}_{15263748} \fS^{\Atype}_{12354678}$
and
${\iF}^{\AIIItype}_\gamma = s_{(3,2,1)} s_{(1)}$.
\end{example}

Wyser \cite{Wyser2012} uses Theorem~\ref{thm:richardson}  to prove that the $K$-orbit closures
indexed by noncrossing clans in type $\symType \in \{\CItype,\DIIItype\}$ are also  Richardson varieties. From this property, we derive the following
analogues of Theorem~\ref{AIII-thm}.

For any symmetric or skew-symmetric clan $\gamma$, let
\be\label{AB-eq0}
A(\gamma) =\Bigl \{i >0 : i \in I_+(\gamma) \sqcup L(\gamma)\Bigr\}
\quand
B(\gamma) = \Bigl\{i >0: i \in I_-(\gamma) \sqcup L(\gamma)\Bigr\}.
\ee
Given a set $I \subseteq [n]$, let $c_I \in  \altC_n$ 
be the signed permutation given in one-line notation as 
\be c_I = \sort_<(-I)\sort_<(I^c)\qquad\text{where }I^c = [n]\setminus I.\ee
If $I\subseteq\NN$
is any finite set, then we implicitly identify $I$
with the strict partition whose parts are its nonzero elements, for example, letting $\{0,3,6,7\}$ stand for $(7,6,3)$.

\begin{theorem}\label{CI-thm}
Suppose $\gamma \in \Gamma^\CItype_n$ is a noncrossing skew-symmetric $(n,n)$-clan.
Then 
\[
{\widehat \fS}^{\CItype}_\gamma = \fS^{\Ctype}_{v} \fS^{\Ctype}_{w}
\qquand 
{\iF}^{\CItype}_\gamma = Q_{A(\gamma)} Q_{B(\gamma)}
\]
for the signed permutations
$v = c_{A(\gamma)}^{-1}  \in \altC_n $ and  $w = c_{B(\gamma)}^{-1}  \in \altC_n $.
\end{theorem}

\begin{proof}
Let $\gamma' \in \Gamma^\AIIItype_{2n}$ be the clan with the same one-line representation as $\gamma$.
Then define sets $P =P(\gamma')$
and $Q =Q(\gamma')$.
Let $u'\in S_{2n}$ be the image of $u \in \altC_n$ 
under the homomorphism $\altC_n\hookrightarrow S_{2n}$
induced by the order-preserving bijection $[\pm n]\to [2n]$.
Also write $w^\Ctype_0 \in \altC_n$ and $w^\Atype_0 \in S_{2n}$
for the longest elements of each group.
Then $(w^\Ctype_0)' = w^\Atype_0$ and 
one can check that $v' = g_{Q}^{-1}$ and $w' = g_{P}^{-1}$
(as illustrated in Examples~\ref{AIII-ex} and \ref{CI-ex}).
Hence $(w^\Ctype_0 w)' = w^\Atype_0 g_{P}^{-1}$.

In the notation of \cite[Thm.~2.9]{Wyser2012},
we have
$g_{Q}^{-1} = v(\gamma')\in S_{2n}$ and $w^\Atype_0  g_{P}^{-1} = u(\gamma')\in S_{2n}$.
We therefore deduce from \cite[Eq.~(1) and Cor.~3.6]{Wyser2012} that 
\[[\clvar^\CItype_\gamma] = [X^\Ctype_{w^\Ctype_0 (w^\Ctype_0  w)}][X^\Ctype_v] = [X^\Ctype_v][X^\Ctype_{w}] \in H^*(\CFl{n}).\]
More generally, since $\gamma\times 1^m$ is also noncrossing
with $A(\gamma\times 1^m) = A(\gamma)$
and $B(\gamma\times 1^m) = B(\gamma)$,
 we have
 $[\clvar^\CItype_{\gamma\times 1^m}] = [X^\Ctype_{v\times 1^m}][X^\Ctype_{w\times 1^m}] \in H^*(\CFl{n+m})$ for all $m \in\NN$.
 Thus 
\[
\rho^\Ctype_{n+m}(\fS^{\Ctype}_{v} \fS^{\Ctype}_{w})= \rho^\Ctype_{n+m}(\fS^{\Ctype}_{v} )\rho^\Ctype_{n+m}(\fS^{\Ctype}_{w})=[\clvar^\CItype_{\gamma\times 1^m}]
\]
for all $m \in \NN$, so ${\widehat \fS}^{\CItype}_\gamma = \fS^{\Ctype}_{v} \fS^{\Ctype}_{w}$ must hold by Theorem~\ref{clan-sch-thm}.
By Definitions~\ref{f-def} and \ref{clan-sch-def}, we then   have ${\iF}^{\CItype}_\gamma = F^{\Ctype}_{v} F^{\Ctype}_{w}$.
This gives the desired product of Schur $Q$-functions by Proposition~\ref{gr-pq-prop}.
 \end{proof}

\begin{example}\label{CI-ex}
Suppose $n=4$ and 
$\gamma = (1,+,2,2,3,3,-,1)\in  \Gamma^\CItype_4$
in one-line notation, so that
$A(\gamma) = \{1\}$ and $B(\gamma)=\{1,3\}$.
Then, writing $\bar a$ in place of $-a$ in one-line representations of signed permutations, 
we obtain from
Theorem~\ref{CI-thm} that
${\widehat \fS}^{\CItype}_\gamma = \fS^{\Ctype}_{\bar 1234} \fS^{\Ctype}_{\bar 2 3\bar 1 4}$
and
${\iF}^{\CItype}_\gamma = Q_{(1)} Q_{(3,1)}$.
 \end{example}

To state a similar result for type DIII,
we require one technical lemma. 
Fix $m \in \NN$ and set $N=n+2m$.
Writing $e_1,\dots,e_{2N}$ for the standard basis of $\CC^{2N}$, we let
\[
V_+ = \langle e_1,e_2,\dots,e_N\rangle
\qquand
 V_- = \langle e_{N+1},e_{N+2},\dots,e_{2N}\rangle.
 \]
These complementary subspaces satisfy the conditions in Table~\ref{vv-fig}
for rank $N$: they are $N$-dimensional and
isotropic relative to $\langle\cdot,\cdot\rangle_+$ from \eqref{pm-form},
and one has
$\dim(V_+\cap \langle e_1,\dots,e_N\rangle) \equiv N \modu 2)$.
Now, given an ordered basis $b_1,b_2,\dots,b_{2N}$ of $\CC^{2N}$, let $[b_1,b_2,\dots,b_{2N}]^\quot$ be the complete quotient flag with $i$th quotient space $\CC^{2N}/ \langle b_{i+1},b_{i+2},\dots,b_{2N}\rangle$.
Using this notation, we define
\[
E^\bullet = [e_1,\dots,e_{2N}]^\quot
\quand 
F^\bullet =
\begin{cases}  [e_{2N},\dots,e_1]^\quot &\text{if $N$ is even}\\
[e_{2N}, \dots,e_{N+2},e_{N},e_{N+1}, e_{N-1},\dots,e_1]^\quot
&\text{if $N$ is odd}.
\end{cases}
\]
These complete quotient flags 
are isotropic relative to $\langle\cdot,\cdot\rangle_+$ and it holds that
\[
\ker(\CC^{2N}\twoheadrightarrow E^N)  = V_-
\quand
\ker(\CC^{2N}\twoheadrightarrow F^N) = \begin{cases} 
V_+ &\text{if $N$ is even}, \\
\langle e_1,\dots,e_{N-1},e_{N+1}\rangle &\text{if $N$ is odd}.
\end{cases}
\]
Thus, we have $\dim (\ker(\CC^{2N}\twoheadrightarrow E^N)\cap\langle e_1,\dots,e_N\rangle) =0$ along with
\[
\dim (\ker(\CC^{2N}\twoheadrightarrow F^N)\cap\langle e_1,\dots,e_N\rangle) 
=\begin{cases} N &\text{if $N$ is even}, \\
N-1&\text{if $N$ is odd}.
\end{cases}  
\]
The dimension is even in every case, so   $E^\bullet, F^\bullet \in \DQFl{N}$
as specified in \eqref{qflags-eq}.
 Notice that the stabilizers of $E^\bullet$ and $F^\bullet$
are opposite Borel subgroups of $\SO(2N)$.

 Recall the definition of 
 $\gamma^\diamond$ from \eqref{gamma-diamond-eq}.
If $\gamma \in \Gamma^\DIIItype_n$
then $|A(\gamma)| \in 2\ZZ$ while $|B(\gamma)| \in n + 2\ZZ$.

 \begin{lemma}\label{DIII-lem}
Suppose $\gamma \in \Gamma^\DIIItype_n$ 
is a clan index such that
$\gamma$ or $\gamma^\diamond$ is noncrossing.
Let $m \in \NN$ and define $V_+$, $V_-$, $E^\bullet$, $F^\bullet$ as above. Then
$
\clvar^\DIIItype_{\gamma\times (21)^m}(V_+,V_-) =
X^\Dtype_{v\times 1^{2m}}(E^\bullet) \cap X^\Dtype_{w\times 1^{2m}}(F^\bullet) 
$
for
\[v = c_{A(\gamma)}^{-1} \in \altD_n 
\quand
 w =(t_0)^n  c_{B(\gamma)}^{-1} 
 =\begin{cases} 
  c_{B(\gamma)}^{-1}  &\text{if $n$ is even} \\[-12pt]\\
  \Bigl(c^{-1}_{B(\gamma) \mathbin{\triangle} \{1\}}\Bigr)^\diamond
  &\text{if $n$ is odd},
  \end{cases}
  \]
 with $\triangle$ denoting the symmetric set difference.

\end{lemma}

\begin{proof}
Let $N=n+2m$, define $\beta =\gamma\times (21)^m \in \Gamma^\DIIItype_N$,
and write $\beta' \in \Gamma^\AIIItype_{2N}$ for the clan with the same one-line representation as $\beta$. 
Then let 
$
 P =P(\beta')$ and 
$ Q =Q(\beta').
$
It is clear from   \eqref{clan-stats-eq} that for all $i \in[2N]$ we have
$\beta(i;+) = \#(P\cap [i])
$
and 
$\beta(i;-) = \#(Q\cap[i]),
$
so 
taking closures  gives
\[
\clvar^\DIIItype_\beta(V_+, V_-) 
\subseteq \invgr_P(V_+)\cap \invgr_Q(V_-) \cap \DFl{N}.
\]
Writing $\widetilde E^\bullet = [e_{2N},\dots,e_1]^\quot \in \QFl_{2N}$ 
for the quotient flag opposite to $E^\bullet$, we 
then get
\be\label{d3-inc-eq}
\clvar^\DIIItype_\beta(V_+, V_-) 
\subseteq  X_{g_P^{-1}}(\widetilde E^\bullet)\cap X_{g_Q^{-1}}( E^\bullet) \cap \DFl{N}
\ee
by Proposition~\ref{invgr-prop}.

Now define $v$ and $w$ as in the result statement.
Write $u'\in S_{2N}$ for the image of $u \in \altC_N\supseteq \altD_N$
under the  homomorphism $\altC_N\hookrightarrow S_{2N }$
from the proof of Theorem~\ref{CI-thm}.
Let $w^\Dtype_0 \in \altD_N$ 
and $w^\Atype_0 \in S_{2N}$ 
denote the longest elements of each group.
We have $A(\beta)=A(\gamma)$ and $B(\beta)=B(\gamma)$, 
so one checks as in the proof of Theorem~\ref{CI-thm}
that
$(v\times 1^{2m})' = g_{Q}^{-1} \in S_{2N}.$
Similarly, since 
$u' = w^\Atype_0$ when $u = w^\Dtype_0  (t_0)^N= w^\Dtype_0  (t_0)^n$,
we have
 $(w^\Dtype_0 ( w\times 1^{2m}))' = w^\Atype_0 g_{P}^{-1} \in S_{2N}.$
As observed in  Remark~\ref{schubert-rmk},
in the notation of \cite{Wyser2012} we have 
\[
X_{ u}(  E^\bullet) = X^{u} \subseteq \Fl_{2N}
\quand
X_{ u}( \widetilde E^\bullet) = X_{w^\Atype_0u}\subseteq \Fl_{2N}
\quad\text{for all $u \in S_{2N}$.}\] Similarly, as $w^\Dtype_0 E^\bullet = F^\bullet$,
the notation in \cite{Wyser2012} is related to our conventions by
\[
X^\Dtype_{ u}(  E^\bullet) = X^{u}\subseteq \Fl^\Dtype_{N}
\quand
X^\Dtype_{u}(F^\bullet) = X_{w^\Dtype_0u}\subseteq \Fl^\Dtype_{N}
\quad\text{for all $u \in \altD_N$.}\]

Finally, 
we notice that in the language of \cite[Prop.~4.5]{Wyser2012},
the permutation $w^\Atype_0 g_{P}^{-1} $ is a shuffle of 
$N,N-1,\dots,1$ and $2N,2N-1,\dots,N+1$
while $g_Q^{-1}$ is a shuffle of $1,\dots,N$ and $N+1,\dots,2N$. 
Hence, Wyser's argument using \cite[Prop.~4.5]{Wyser2012} in the proof of
\cite[Cor.~4.6]{Wyser2012} shows 
that
\be\label{d-invgr-eq}
\ba X_{g_Q^{-1}}( E^\bullet)\cap \DFl{N} &=X^{g_Q^{-1}}\cap \DFl{N} = X^{v\times 1^{2m}} = X^\Dtype_{v\times 1^{2m}}( E^\bullet),
\\
X_{g_P^{-1}}(\widetilde E^\bullet)\cap \DFl{N} 
&= X_{w^\Atype_0 g_P^{-1}} \cap \DFl{N}  = 
X_{ w^\Dtype_0(w\times 1^{2m})} = 
X^\Dtype_{w\times 1^{2m}}( F^\bullet).
\ea
\ee
Combining \eqref{d3-inc-eq} and \eqref{d-invgr-eq} gives 
\be\label{d3-inc-eq2}
\clvar^\DIIItype_\beta(V_+, V_-) \subseteq X^\Dtype_{v\times 1^{2m}}(E^\bullet) \cap X^\Dtype_{w\times 1^{2m}}(F^\bullet).
\ee
Wyser \cite[Cor.~4.6]{Wyser2012} proves that this inclusion is equality 
when $m=0$ and $\gamma$ is noncrossing.
To prove that equality holds in general, we   check that both sides have the 
same codimension in $\DFl{N}$. 

Write $\ell$ for the Coxeter length function of $\altD_{n+2m}$.
The codimension of
$\clvar^\DIIItype_\beta(V_+, V_-)$ 
is the common value of $\ell(u)$ for all $u \in \cABrion^\DIIItype(\beta)$.
This is the same for all values of $m \in \NN$ by Lemma~\ref{stab-lem}.
On the other hand, the intersection on the right side of \eqref{d3-inc-eq2} is a (nonempty) irreducible Richardson variety
\cite[\S2.1]{Wyser2012}, so its codimension is
$\ell(v\times 1^{2m})+\ell(w\times 1^{2m}) = \ell(v)+\ell(w)$,
which is also the same for all $m \in \NN$.
Thus, we just need to show that the codimensions are equal when $m=0$.
When $\gamma$ is noncrossing, this follows by
Wyser's result.
Assume instead that 
only $\gamma^\diamond$  is noncrossing.
The results in \cite{M2025} supply a formula for the codimension of $\clvar^\DIIItype_{\gamma}(V_+,V_-)$
and we will check directly that this matches $\ell(v)+\ell(w)$. This method also works in the case when $\gamma$ is noncrossing, and would let us bypass \cite[Cor.~4.6]{Wyser2012}.

Since only $\gamma^\diamond$ is noncrossing, we must have $\gamma\neq \gamma^\diamond$.
Hence, there exists $1<l \leq n$ such that 
\be\label{diamond-obs-eq}
I_\pm(\gamma^\diamond) = I_\pm(\gamma),
\quad
\Bigl\{\{-l,-1\},\{1,l\} \Bigr\}\subseteq M(\gamma^\diamond),
\quand
\Bigl\{\{-l,1\},\{-1,l\} \Bigr\}\subseteq M(\gamma)
\ee
while all other blocks of $M(\gamma^\diamond)$ are the same as in $M(\gamma)$. Moreover,
 $\{-l,1\}$ and $\{-1,l\}$ must be the only pair of crossing blocks in $M(\gamma)$. 
 
 Let $M^+$ be the set of ordered pairs $(i,j)$ with $1\leq i<j\leq n$ and $\{i,j\} \in M(\gamma^\diamond)$.
 The noncrossing hypothesis means that 
 $M(\gamma^\diamond)$ consists of exactly $\{i,j\}$ and $\{-i,-j\}$ for each $(i,j) \in M^+$.
 Let $y \in \altD_n$ be the element that interchanges $i$ and $j$ for each $\{i,j\} \in M(\gamma^\diamond)$ while fixing all other $k \in [\pm n]$, and set $z = (w^\Dtype_0y)^\diamond = (t_0)^n(-y^\diamond)=w^\Dtype_0 y^\diamond$.
 Then, by the formulas in \cite[Tables~2 and 4]{M2025}, 
 \[\mathrm{codim}\, \clvar^\DIIItype_{\gamma}(V_+,V_-)= \frac{\ell(z) + \# \{ i \in [n] : -i \leq -y^\diamond(i) < i\}}{2} - \frac{n}{2}.
 \]
To simplify this expression, we first observe that 
 $\ell(z) = \ell(w^\Dtype_0) - \ell(y^\diamond) = n(n-1) - \ell(y)
$
and, by our observations in the previous paragraph,
\[
\ba
 \# \{ i \in [n] : -i \leq -y^\diamond(i) < i\}
& =
 \# \{ i \in [n] : -i < y^\diamond(i) \leq i\}
 \\& =
  \# \{ i \in [n] : -i < y(i) \leq i\} = n - |M^+|.
  \ea
 \]
 Combining these identities  gives
  \[\mathrm{codim}\, \clvar^\DIIItype_{\gamma}(V_+,V_-)= \tbinom{n}{2} - \tfrac{\ell(y)+  |M^+|}{2}.
 \]
 Now, 
 the involution $y$ is in the subgroup $ \langle t_1,t_2,\dots,t_{n-1} \rangle \cong S_n$ and we claim that its length is 
 \[ \textstyle \ell(y) = \sum_{(i,j) \in M^+} (2(j-i)-1).\]
To prove this formula, consider an involution in $S_n$ whose 
2-cycles form a noncrossing matching. Suppose $(a,b)$ is one of the element's  2-cycles with $a<b$, and there are no other 2-cycles $(a',b')$ with $a<a'<b'<b$.
If $b=a+1$ then multiplying by the simple transposition $(a,a+1)$ removes the 2-cycle and decreases the length by one; if $b>a+1$ then conjugating by $(a,a+1)$ decreases the length by two and replaces the 2-cycle by $(a+1,b)$. Either operation results in a shorter involution whose 2-cycles form a noncrossing matching, and the desired length formula follows by induction. Substituting our expression for $\ell(y)$ into the previous codimension formula gives \[\textstyle
\mathrm{codim}\, \clvar^\DIIItype_{\gamma}(V_+,V_-)= 
\tbinom{n}{2} - \sum_{(i,j) \in M^+} (j-i).
\]

On the other hand, by Proposition~\ref{gr-pq-prop} 
and the observations around \eqref{diamond-obs-eq}, we have  
\[ \ell(v) = \sum_{i \in A(\gamma)}(i-1)
=
 \sum_{i\in A(\gamma^\diamond)}(i-1) 
\quand 
\ell(w) = \ell(w^\diamond)=\sum_{j \in B(\gamma)}(j-1) = \sum_{j \in B(\gamma^\diamond)}(j-1)
.\]
Therefore, as $L(\gamma^\diamond)\cap[n] = \{ i : (i,j) \in M^+\}$ and $R(\gamma^\diamond)\cap[n] = \{j : (i,j) \in M^+\}$, we have  
\[\ba  \ell(v) + \ell(w) &\textstyle= \sum_{i \in [n]} (i-1) -  \sum_{(i,j) \in M^+}
 ((i-1) + (j-1)) + 2 \sum_{(i,j) \in M^+} (i-1)
 \\&
 \textstyle= \binom{n}{2}- \sum_{(i,j) \in M^+} (j-i). \ea
 \]
 As this matches our formula for $\mathrm{codim}\, \clvar^\DIIItype_{\gamma}(V_+,V_-)
$, equality holds in \eqref{d3-inc-eq2} for all $m\in\NN$.
 \end{proof}

The preceding technical lemma is needed to prove the following analogue
of Theorem~\ref{CI-thm}.

\begin{theorem}\label{DIII-thm}
Suppose $\gamma \in \Gamma^\DIIItype_n$ 
is such that $\gamma$ or $\gamma^\diamond $ is noncrossing.
Then 
\[
{\widehat \fS}^{\DIIItype}_\gamma = \fS^{\Dtype}_{v} \fS^{\Dtype}_{w}
\qquand 
{\iF}^{\DIIItype}_\gamma = P_{A(\gamma)-1} P_{B(\gamma)-1}
\]
for  the signed permutations
$v = c_{A(\gamma)}^{-1} \in\altD_n$ and  $w =(t_0)^n  c_{B(\gamma)}^{-1} \in\altD_n$.
\end{theorem}

\begin{proof}
Lemma~\ref{DIII-lem} identifies $\clvar^\DIIItype_{\gamma\times (21)^m}$
as a nonempty Richardson variety, so by
 \cite[Eq.~(1)]{Wyser2012} we have  
 \[[\clvar^\DIIItype_{\gamma\times (21)^m}] = [X^\Dtype_{v\times 1^{2m}}][X^\Dtype_{w\times 1^{2m}}] \in H^*(\DFl{n+2m})\quad\text{for all $m \in\NN$.}\]
 Thus 
$
\rho^\Dtype_{n+2m}(\fS^{\Dtype}_{v} \fS^{\Dtype}_{w})= \rho^\Dtype_{n+2m}(\fS^{\Dtype}_{v} )\rho^\Dtype_{n+2m}(\fS^{\Dtype}_{w})=[\clvar^\DIIItype_{\gamma\times (21)^m}]
$
for all $m \in \NN$, so ${\widehat \fS}^{\DIIItype}_\gamma = \fS^{\Dtype}_{v} \fS^{\Dtype}_{w}$ must hold by Theorem~\ref{clan-sch-thm}.

Write $\lambda=A(\gamma)-1$ and $\mu=B(\gamma)-1$.
By Definitions~\ref{f-def} and \ref{clan-sch-def}, we have ${\iF}^{\DIIItype}_\gamma = F^{\Dtype}_{v} F^{\Dtype}_{w}$.
Proposition~\ref{gr-pq-prop} implies that $F^{\Dtype}_{v} = P_{\lambda}$ since $v^{-1}$ is $0$-Grassmannian.
When $n$ is even, it likewise follows that $F^{\Dtype}_{w} = P_{\mu}$.
When $n$ is odd, we have already seen that $  w^\diamond =c_{B(\gamma) \mathbin{\triangle} \{1\}}^{-1}$. As  $(B(\gamma) \mathbin{\triangle} \{1\}) - 1$ represents the same strict partition as $\mu$, 
Proposition~\ref{gr-pq-prop} implies that $F^\Dtype_{w^\diamond}= P_{\mu}$.
It holds in general that $F^\Dtype_{w} = F^\Dtype_{w^\diamond}$ 
\cite[Prop.~3.10]{billey-haiman},
so  ${\iF}^{\DIIItype}_\gamma = F^{\Dtype}_{v} F^{\Dtype}_{w}=P_\lambda P_\mu$ for all $n$.
\end{proof}

\begin{example}
If $n=3$ and we use one-line notation to express
$\gamma = (1,1,-,+,2,2)\in  \Gamma^\DIIItype_3$
then 
$A(\gamma) = \{1,2\}$ and $B(\gamma)=\{2\}$
so Theorem~\ref{DIII-thm} gives
${\widehat \fS}^{\DIIItype}_\gamma = \fS^{\Dtype}_{\bar 2 \bar 1 3} \fS^{\Dtype}_{213}$
and
${\iF}^{\DIIItype}_\gamma = P_{(1)} P_{(1)}$.
\end{example}

Definition~\ref{clan-sch-def} expresses ${\widehat \fS}^{\symType }_\gamma$
as a linear combination of Schubert polynomials.
The product formulas in Theorems~\ref{AIII-thm}, \ref{CI-thm}, and \ref{DIII-thm}
can therefore be used to calculate certain coefficients $c^u_{vw} \in \NN$
appearing in the Schubert multiplication problem 
$[X^\groupType_v] [X^{\groupType}_w] = \sum_{u\in \altX_n} c^u_{vw}[X^{\groupType}_u]$
for types $\groupType \in \{\Atype, \Ctype,\Dtype\}$.
This application is discussed in \cite{Wyser2012,Wyser2013} and further developed in
\cite{PechenikWeigandt} for type A.

\subsection{Types BI, CII, and DI}

Throughout this section, we fix
  $\symType \in \{\BItype, \CIItype, \DItype\}$ and choose
 parameters $p,q \in \NN$. We require that $p+q$ be odd in type BI and even in the other types, and that both $p$ and $q$ be even in type CII. Let
$n = \lfloor \tfrac{p+q}{2}\rfloor
$.
It is then possible 
to choose a $(p,q)$-clan $\gamma \in \Gamma^\symType_n$.
We write $\gamma'\in \Gamma^\AIIItype_{p+q}$ for the standard clan
with the same one-line notation as $\gamma$.

In the following lemma, assume we have a fixed bilinear form on $\CC^N$ for some $N\in \PP$
which is non-degenerate and   symmetric or skew-symmetric.
Given $F_\bullet \in \pflags{N}$, let $F_\bullet^\perp \in \pflags{N}$ be the flag whose component in dimension $i$ 
is the orthogonal complement $F_{N-i}^\perp$ relative to the chosen form.

\begin{lemma} \label{lem:inv-gr-perp}
    Choose  $I \subseteq [N]$, 
    let $J = \{N+ 1 -i : i \in [N]\setminus I\}$, and fix  an $|I|$-dimensional subspace $V \subseteq \CC^N$. Then 
    $\invgrcell_I(V)^\perp= \invgrcell_{J}(V^\perp)$
and $\invgr_I(V)^\perp =\invgr_{J}(V^\perp)$.
\end{lemma}

\begin{proof}
Recall from Definition~\ref{invgr-def}
that $F_\bullet \in \Fl_N$ belongs to $ \invgrcell_I(V)$ precisely
when it holds that $\dim(F_i \cap V) = \#(I \cap [i])$ for all $i\in[N]$. 
In this case,
using the standard facts that 
\[
(U \cap V)^\perp = U^\perp + V^\perp
\quand (U+V)^\perp = U^\perp \cap V^\perp,\]
along with $
\dim(V^\perp) = N - \dim(V)$
and $\dim(U+V) = \dim(U)+\dim(V)  - \dim(U\cap V)$,
we have
\[\ba
\dim(F_{N-i}^\perp \cap V^\perp) &=
N - \dim(F_{N-i}+V) \\&=
N- (N-i) - |I| + \dim(F_{N-i} \cap V)
=
 i  + \#(I \cap [N-i]) - |I|.
\ea\]
Writing $i = \#(I\cap [N-i+1,N]) + \#(I^c\cap [N-i+1,N])$ shows that the last expression  is 
\[\#(I^c\cap [N-i+1,N]) = \#(J\cap [i]).\]
Hence if $F_\bullet \in \invgrcell_I(V)$ then $F_\bullet^\perp \in \invgrcell_{J}(V^\perp)$,
and by symmetry the converse also holds. 
The other assertion in the lemma follows by taking closures.
\end{proof}

Recall the definition of the partition $\lambda_I^n$ from \eqref{lambda-eq}.
Write $G^\BItype = \SO(2n+1)$, $G^\CIItype = \Sp(2n)$, and $G^\DItype= \SO(2n)$ where the orthogonal and symplectic groups preserve
the form $\langle\cdot,\cdot\rangle_\pm$ as in \eqref{g-def}.

\begin{lemma} \label{inc-lem}
Let   $\symType \in \{\BItype, \CIItype, \DItype\}$ and $G=G^\symType$. Suppose $V$ is a $p$-dimensional subspace such
that $\CC^{p+q} = V\oplus V^\perp$
when $V^\perp$ is defined with respect to the form $\langle\cdot,\cdot\rangle_\pm$
 for type $\symType$ in Table~\ref{vv-fig}.
Let $K\subseteq G$ be the stabilizer of $V$.
Finally, choose $I\subseteq [p+q]$ with $|I|=p$ such that the intersection 
\[
\invgr^\symType_I(V) :=     \invgr_{I}(V) \cap \flags{\symType}{n}
\]
is nonempty.
Then the following properties hold:
\bei
\item[(a)] $\invgr^\symType_I(V)$ is equidimensional of codimension $|\lambda_I^{p+q}|$ in $\flags{\symType}{n}$.
\item[(b)] The group $K$ acts transitively on the irreducible components of $\invgr^\symType_I(V)$.
\item[(c)] Every nonempty $K$-stable relatively open subset of $\invgr^\symType_I(V)$ is dense.
\item[(d)] No $K$-stable closed subset of $ \invgr^\symType_I(V)$ with  codimension $|\lambda_I^{p+q}|$ in $\flags{\symType}{n}$ is proper.
\eei
\end{lemma}

\begin{proof}
Consider the universal incidence variety
\[
\cZ_I :=
\left\{
(F_\bullet,U)\in\flags{\symType}{n}\times\operatorname{Gr}_p(\CC^{p+q}):
\dim(F_j\cap U)\ge \#(I\cap[j])
\text{ for all }j
\right\}.
\]
For a fixed flag $F_\bullet \in \flags{\symType}{n}$, the fiber of the projection
\be\label{Z-eq}
\cZ_I\to\flags{\symType}{n}
\ee
is an ordinary Grassmannian Schubert variety, which is irreducible of dimension
$
pq-|\lambda_I^{p+q}|.
$
Since $G$ acts transitively on $\flags{\symType}{n}$, this projection is an associated bundle with that Schubert variety as its fiber. 
Therefore $\cZ_I$ is irreducible with dimension
\be\label{tag1-eq}
\dim(\cZ_I)
=
\dim(\flags{\symType}{n})+pq-|\lambda_I^{p+q}|.
\ee

Let
$
\cO\subseteq\operatorname{Gr}_p(\CC^{p+q})
$
be the open subset of $p$-dimensional  
subspaces $U$ with $\CC^{p+q}=U\oplus U^\perp$.
 This is a single $G$-orbit, 
and  
$
\cZ_I^\circ
:=
\cZ_I\cap(\flags{\symType}{n}\times\cO)
$
is nonempty by the hypothesis $\invgr^\symType_I(V)\neq\varnothing$. Hence $\cZ_I^\circ$ is an irreducible open subset of $\cZ_I$. Moreover, we have
\be\label{tag2-eq}
\cZ_I^\circ\cong G\times^K \invgr^\symType_I(V)
\ee
where the right side is the quotient $G\times \invgr^\symType_I(V)$ by the right $K$-action $(g,F_\bullet)\cdot k=(gk,k^{-1}F_\bullet)$. An isomorphism going right-to-left is the map sending the equivalence class of $(g,F_\bullet)$ to $(gF_\bullet,gV) \in \cZ_I^\circ$.

Now suppose the irreducible components of $\invgr^\symType_I(V)$ had more than one orbit under $K$. The union of the components in each orbit would be a proper closed $K$-stable subset of $\invgr^\symType_I(V)$. Their associated bundles would give a finite covering of $G\times^K \invgr^\symType_I(V)$ by proper closed subsets, contradicting its irreducibility. Thus $K$ acts transitively on these irreducible components, which then must have the same dimension.
As $\cO$ is open in $\operatorname{Gr}_p(\CC^{p+q})$, it has dimension $pq$, so we get
\[
\dim( \invgr^\symType_I(V))
=
\dim(\cZ_I^\circ)-\dim(\cO)
=
\dim(\flags{\symType}{n})-|\lambda_I^{p+q}|
\]
from \eqref{tag1-eq} and \eqref{tag2-eq}.
This proves (a) and (b).

For part (c), recall that a nonempty relatively open subset of $ \invgr^\symType_I(V)$ has dense intersection with some irreducible component.
If such a subset is $K$-stable then part (b) implies that it is dense in every component, so is dense in $\invgr^\symType_I(V)$.
 Similarly, for part (d), notice that a closed subset of $ \invgr^\symType_I(V)$ with full dimension contains an irreducible component, so if such a subset is $K$-stable then part (b) implies
 that it contains every component, so is equal to  $\invgr^\symType_I(V)$.
\end{proof}

Let $\eval_{p,q} : \ZZ[x_1,x_2,\dots,x_{p+q}] \to \ZZ[x_1,x_2,\dots,x_n]\subseteq \ZZ[\bfx]$ be the homomorphism
sending
\be\label{eval-eq}
(x_1,x_2,\dots,x_{p+q})\mapsto \begin{cases}
(-x_n,\dots,-x_2,-x_1,x_1,x_2,\dots,x_n) &\text{if $p+q$ is even}\\
(-x_n,\dots,-x_2,-x_1,0,x_1,x_2,\dots,x_n) &\text{if $p+q$ is odd}.
\end{cases}
\ee
Recall that $1_\BItype=1_\DItype=1$ (so $k_{\BItype}=k_{\DItype}=1$)
 while
 $1_{\CIItype}=21$ (so $k_{\CIItype}=2$).
Our main result in this section relies on the following technical lemma.

\begin{lemma} \label{lem:symmetric-case}
Fix
 a noncrossing clan $\gamma \in \Gamma^\symType_{p,q}$
 where $\symType \in \{\BItype, \CIItype, \DItype\}$, and choose $m \in \NN$.
Write $r=k_\symType m\in\{m,2m\}$ and $\beta = \gamma \times 1_\symType^m$.
Suppose $V$ is a $(p+r)$-dimensional subspace such
that $\CC^{p+q+2r} = V\oplus V^\perp$
when $V^\perp$ is defined with respect to the form $\langle\cdot,\cdot\rangle_\pm$
 for type $\symType$ in Table~\ref{vv-fig}.
Then 
\[
    \clvar^{\symType}_{\beta}(V, V^\perp) = \invgr_{I}(V) \cap \flags{\symType}{n+r}
    \quand
    [\clvar^{\symType}_{\beta}] = \rho_{n+r}^\symType\circ \eval_{p+r,q+r}(\fS_{w})
\]
for the set $I=P(\beta') =  I_+(\beta') \sqcup R(\beta')$ and permutation $w = g_I^{-1} \in S_{p+q+2r}$ from \eqref{d-eq}.
\end{lemma}

\begin{remark}
This lemma
shows that $\clvar^\symType_\beta(V, V^\perp)$ for $\symType \in \{\BItype, \CIItype, \DItype\}$
is the intersection of a type A Schubert variety with a type B/C/D flag variety. However, this
does \emph{not} necessarily mean that $\clvar^\symType_\beta(V, V^\perp)$ is a type B/C/D Schubert variety.
Since $V$ is non-degenerate relative to   $\langle\cdot,\cdot\rangle_\pm$, the defining reference flag is generally not isotropic. 

We also note that although one always has $\clorb^\symType_\gamma = \clorb_{\gamma'} \cap \flags{\symType}{n}$ for $\gamma \in \GammaX$ by Theorem~\ref{clan-thm}, the closure $\clorb^\symType_\gamma$ need not equal $\clorb_{\gamma'} \cap \flags{\symType}{n}$ in general (see \cite[\S 3.2.2]{Wy16}). This lemma provides one class of clans for which those two sets are equal. 
\end{remark}

\begin{proof}
Let $P=P(\gamma')$ and $Q = Q(\gamma')$. 
We write $K$ for the stabilizer of $V$ in the group $G^\symType$ of appropriate rank (depending on $m$).
First assume $m=0$.
Since $\gamma$ is symmetric, we have 
\begin{align*} 
    p+q+1 - P^c &= p+q+1 - (I_-(\gamma') \sqcup L(\gamma'))
    = I_-(\gamma') \sqcup R(\gamma')
    = Q.
\end{align*} 
Lemma~\ref{lem:inv-gr-perp} therefore gives $\invgr_{Q}(V^\perp) \cap \flags{\symType}{n} = \invgr_{P}(V) \cap \flags{\symType}{n}$, since intersecting with $\flags{\symType}{n}$ means all flags satisfy $F_\bullet = F_\bullet^\perp$.
Hence, we deduce from
Theorem~\ref{thm:richardson} that
\be\label{inter-eq}
\clvar_{\gamma'}(V, V^\perp)  \cap \flags{\symType}{n}= \invgr_{P}(V) \cap \invgr_{Q}(V^\perp) \cap \flags{\symType}{n} =  \invgr_{P}(V) \cap \flags{\symType}{n}.
\ee
The set
$
\clorb^\symType_\gamma(V, V^\perp) =  \clorb_{\gamma'}(V, V^\perp)\cap \flags{\symType}{n}
$
 is relatively open in \eqref{inter-eq}, as well as nonempty and $K$-stable by Theorem~\ref{clan-thm}. By Lemma~\ref{inc-lem}, it is therefore dense 
in \eqref{inter-eq} so $ \clvar^{\symType}_{\gamma}(V, V^\perp)
=  \invgr_{P}(V) \cap \flags{\symType}{n}.
$
Equivalently, we have shown that if $m=0$ then
$
   \clvar^{\symType}_{\beta}(V, V^\perp) = \invgr_{I}(V) \cap \flags{\symType}{n+r}.
 $
 
 Now
 let  $M=n+r$ and $N=p+q+2r$
  and suppose $m\geq 0$ is arbitrary. 
  Then   we have
  \[I = (r+P)\sqcup\{p+q+r+1,\dots,N\}\quand\lambda_I^{N} = \lambda_P^{p+q}.\]
Moreover, one can check as in the proof of Lemma~\ref{DIII-lem} that
  $ \clorb^{\symType}_{\beta}(V, V^\perp) \subseteq  \invgrcell_{I}(V) \cap \flags{\symType}{M}$
so 
   $\clvar^{\symType}_{\beta}(V, V^\perp) 
   \subseteq  \invgr_{I}(V) \cap \flags{\symType}{M}$.
The last containment shows that the  intersection $\invgr_{I}(V) \cap \flags{\symType}{M}$ is nonempty,
   so Lemma~\ref{inc-lem} implies that it is $K$-stable with codimension 
 $  |\lambda_I^N| = |\lambda_P^{p+q}|$ in $ \flags{\symType}{M}$.
 This codimension is evidently independent of $m$,
 as is the codimension of 
 $\clvar^{\symType}_{\beta}(V, V^\perp)$ in $ \flags{\symType}{M}$  by Lemma~\ref{stab-lem}.
As these codimensions are equal when $m=0$, they must be equal for all $m \in \NN$, and so 
 the last part of Lemma~\ref{inc-lem}
   implies that $ \clvar^{\symType}_{\beta}(V, V^\perp) = \invgr_{I}(V) \cap \flags{\symType}{n+r}$.

It remains to prove the cohomology class identity.
For this, we first note that the intersection $\clvar^{\symType}_\beta(V, V^\perp) = \invgr_{I}(V) \cap \flags{\symType}{M}$ 
is proper and generically transverse for some choice of $V$. Indeed, by Kleiman transversality there is a nonempty open set $U \subseteq \GL(N)$ such that 
        $g\invgr_{I}(V) \cap \flags{\symType}{M} = \invgr_{I}(gV) \cap \flags{\symType}{M}$ is proper and generically transverse for $g \in U$. This intersection equals $\clvar^{\symType}_\beta(gV, (gV)^\perp)$ provided that $gV \cap (gV)^\perp = 0$. 
        The set of $g \in \GL(N)$ with this property  is nonempty and open, so it intersects $U$ as $\GL(N)$ is irreducible.
        Hence  we can replace $V$ by $gV$ for some $g$ in this intersection.
        
        Let $\iota :\flags{\symType}{M}\hookrightarrow \Fl_{N}$ be the inclusion map.
        By the transversality just discussed, we have
        \[ [\clvar^{\symType}_\beta] = [\clvar^{\symType}_\beta(V,V^\perp)] = \iota^*[\invgr_{I}(V)] .
        \]
      If we choose  $E^\bullet \in \qflags{N}$
        with $\ker(\CC^{N}\twoheadrightarrow E^{q+r}) = V$, then  Proposition~\ref{invgr-prop} gives 
        \[\invgr_{I}(V) = X_w(E^\bullet)
        \quad\text{and so}
        \quad [\clvar^{\symType}_\beta]  =\iota^*\circ \rho_{N}^\Atype(\fS_w).\]
   To finish the proof, it suffices to check that  $\iota^*\circ \rho_{N}^\Atype$ 
    and $\rho^\symType_{M}\circ \eval_{p+r,q+r}$ restrict to the same map on $\ZZ[x_1,\dots,x_N]$.
 
     For this,
       let  $\E_\bullet $ be the flag of tautological vector bundles over $\pflags{N}$ and write 
       \[ \zeta_j  = c_1 ((\E_j/\E_{j-1})^*) = \rho_{N}^\Atype(x_j)\quand \xi_i = \rho^\symType_{M}(x_i).\]
     If we set  $\F_j := \iota^*(\E_j)$ for $j \in [N]$ then      $  (\F_j/\F_{j-1})^* \cong \F_{j-1}^\perp / \F_j^\perp = \F_{N+1-j}/\F_{N-j} $
     so \[\iota^*(\zeta_{j}) = -\iota^*(\zeta_{N+1-j}).\]
     As  \eqref{rho-def-eq} implies that $\iota^*(\zeta_{N+1-i}) 
     = \xi_{M+1-i}$ for $i \in [M]$, we get
\[\iota^* \circ \rho_{N}^\Atype(x_j) = \iota^*(\zeta_j) = \rho^\symType_{M}\circ \eval_{p+r,q+r}(x_j)\]
for all $j \in [N]$ except when $j=M+1$ in type BI. When $\symType=\BItype$ and $N=2M+1$, the value of  
\[\iota^* \circ \rho_{N}^\Atype(x_{M+1})=\iota^*(\zeta_{M+1})=c_1((\E_0^\Btype/\E_{-1}^\Btype)^*)\]
is $0=\rho^\symType_M\circ\eval_{p+r,q+r}(x_{M+1})$ as 
$\E_0^\Btype = (\E_{-1}^\Btype)^\perp$, so
     the Whitney sum formula \cite[Thm.~3.2(e)]{Fulton}
     gives 
     \[ c_1(\E_0^\Btype) = c_1(\E^\Btype_{-1})+c_1(\E_0^\Btype/\E_{-1}^\Btype)
     \quand 0 = c_1(\E_0^\Btype) + c_1((\E_{-1}^\Btype)^*),
     \]
     whence 
     $c_1((\E_0^\Btype/\E_{-1}^\Btype)^*)= c_1(\E^\Btype_{-1}) - c_1(\E^\Btype_0)= c_1(\E^\Btype_{-1}) + c_1((\E^\Btype_{-1})^*)=0$.
\end{proof}

Recall that $\Lambda=\Lambda(\bfz)$ and $\Lambda(\xleq)$ are the 
(formally distinct but isomorphic)
Hopf algebras of bounded degree symmetric functions in the variables $z_1,z_2,z_3,\dots$ and $x_0,x_{-1},x_{-2},\dots$.
 Let 
\[ \ZZ[\bfx]:=\ZZ[x_1,x_2,x_3,\dots] \quand
\Lambda[\bfx] := \Lambda \otimes_\ZZ \ZZ[\bfx].
\]
From \eqref{coh-eq}
we have $\ZZ[\bfx]\subsetneq \coh{\Ctype}=\coh{\CIItype} = \Lambda_Q[\bfx] \subsetneq 
\coh{\Btype}=\coh{\BItype} =\coh{\Dtype}= \coh{\DItype}=
\Lambda_P[\bfx] \subsetneq \Lambda[\bfx]$. 
Also
recall the back-stable Schubert polynomials $\bS_w$
from Definition~\ref{back-stable-def}.
If $w \in S_{p+q}$ then \[\bS_w \in \bLambda_{p+q}= \Lambda(\xleq)\otimes_\ZZ \ZZ[x_1,x_2,\dots,x_{p+q}].\] We extend the map $\eval_{p,q}$ to a homomorphism  
$
\eval_{p,q} : \bLambda_{p+q}\to\Lambda[\bfx]
$
by having it act on the variables $x_1,\dots,x_{p+q}$ by the formula \eqref{eval-eq} and on
symmetric functions as 
 \[
\textstyle  h_i(\xleq)
 \mapsto \sum_{r+s=i} (-1)^r\cdot h_{r} \cdot e_s(x_1,\dots,x_n) 
\]
where $h_r = \sum_{1\leq i_1\leq \dots \leq i_r} z_{i_1}\cdots z_{i_r} \in \Lambda$.
Note that $e_s(x_1,\dots,x_n)\in\ZZ[x_1,\dots,x_n]$ is zero if $s>n$.

\begin{remark}\label{eval-rmk}
The map $\eval_{p,q}$ sends 
$
\textstyle
\prod_{i=0}^\infty\frac{1}{1-x_{-i}t} \mapsto  \prod_{i=1}^\infty \frac{1}{1+z_i t}\prod_{i=1}^n (1+x_{i}t)
$
and therefore can be interpreted as the
following operation. First, substitute
\[
(\dots,x_{-1},x_0,x_1,\dots,x_{n-1},x_n) \mapsto (\dots,-x_{n+2},-x_{n+1},-x_n,\dots,-x_2,-x_1)
\]
along with $x_{p+q+1-i} \mapsto x_{n+1-i}$ for $i \in [n]$ and $x_{n+1}\mapsto 0$ in type BI.
This produces an element of $\Lambda(\bfx)\otimes_\ZZ\ZZ[\bfx]$
where $\Lambda(\bfx)$ means symmetric functions in the variables $x_1,x_2,x_3,\dots$. One then just applies the identification map $\Lambda(\bfx)\otimes_\ZZ\ZZ[\bfx] \xrightarrow{\sim} \Lambda(\bfz)\otimes_\ZZ\ZZ[\bfx] = \Lambda[\bfx]$.
\end{remark}

Define $\sh : \Lambda[\bfx]  \to \Lambda_Q[\bfx]$ to be the unique homomorphism with the formulas
\be\sh(x_i) = x_i\quand \sh(f) = (-1)^{\deg( f)}\cdot \nabla \circ (\omega \otimes \id) \circ \Delta(f)\ee
for each $i \in \PP$ and homogeneous  $f \in \Lambda$, where
\begin{itemize}
\item $\omega$ is the automorphism of $\Lambda$ interchanging $h_i$ and $e_i$,
\item $\Delta$ is the coproduct on $\Lambda$, and
\item $\nabla$ is multiplication on $\Lambda$.
\end{itemize}
The image of $\sh$ is exactly $\Lambda_Q[\bfx]$
and we have $\sh = \sh\circ (\omega \otimes \id_{\ZZ[\bfx]})$.
This follows since
\be\label{sh-e-eq}\textstyle \sh(e_i) = \sh(h_i) = (-1)^i \sum_{a+b=i} e_a h_b = (-1)^i q_i\ee
by 
\eqref{he-eq} and \eqref{q-eq},
and as the elements $q_i = Q_{(i)} = 2P_{(i)}$ generate $\Lambda_Q$ \cite[\S{III}, (8.5)]{Macdonald}.

\begin{lemma} \label{lem:sh}
Assume  $\groupType \in\{\Btype,\Ctype,\Dtype\}$
and let $\xi_i = \rho^\groupType_n(x_i)$.
Then we have 
\[\rho_n^\groupType\circ \sh\bigl(f(\bfz)  g(\bfx)\bigr) = f(\xi)g(\xi) \in H^*(\flags{\groupType}{n})
\]
for any $f(\bfz) \in \Lambda$ and $g(\bfx) \in \ZZ[\bfx]$,
where $f(\xi)$ and $g(\xi)$ are obtained by setting all $z_i=x_i=\xi_i$.
\end{lemma}

Both $f(\xi)$ and $g(\xi)$ are polynomials in $\xi_1,\dots,\xi_n$ since $\xi_i=0$ when $i>n$ by \eqref{rho-def-eq}.
\begin{proof}
It suffices to verify the claimed formula on the generators $e_i$ and $x_i$ of $\Lambda[\bfx]$. For $x_i$ this is immediate, and 
by Lemma~\ref{rho-e-lem} and \eqref{sh-e-eq} we have 
$\rho^\groupType_n\circ \sh(e_i ) = \rho^\groupType_n((-1)^i q_i) = e_i(\xi)$
as needed.
\end{proof}

Finally, one way to define the \defn{Schur $S$-function} $S_\lambda$
of any partition $\lambda$ is  as 
\be\label{S-lambda-def} S_\lambda = (-1)^{|\lambda|}\sh(s_\lambda) 
=
 \nabla \circ (\omega \otimes \id) \circ \Delta(s_\lambda)
\in \Lambda_Q.
\ee
As with $P_\lambda$ and $Q_\lambda$, this symmetric function
is a weight generating function for certain marked tableaux of shape $\lambda$ \cite[\S{III}.8, Ex.~7]{Macdonald}.
Since  
$\omega(s_\lambda) = s_{\lambda^\top}$, we have 
$ S_\lambda=S_{\lambda^\top}.$

\begin{theorem} \label{thm:symmetric-case}
Suppose $\symType \in \{\BItype, \CIItype, \DItype\}$ and $\gamma \in \Gamma^\symType_{p,q}$ is noncrossing with $P= P(\gamma')$.
Then
\[
 {\widehat \fS}^\symType_\gamma= \sh\circ \eval_{p,q}(\bS_{w})
 \quand
 {\iF}^\symType_\gamma = S_{\lambda}
 \] 
for the permutation $w=g_P^{-1} \in S_{p+q}$ from \eqref{d-eq}
and the partition $\lambda = \lambda_P^{p+q}$ from \eqref{lambda-eq}.

\end{theorem}

\begin{proof} 
For the first identity, choose $m \in \NN$, write $r=k_\symType m$, and define $I = P(\beta')$ 
for $\beta = \gamma\times 1_\symType^m$
as in Lemma~\ref{lem:symmetric-case}.  
The set $I$ is related to $P=P(\gamma')$ by
\[
I = (r + P)\sqcup \{p+q+r+1,p+q+r+2,\dots,p+q+2r\}
\]
and so   $g_I^{-1} = 1^r \times w \times 1^r \in S_{p+q+2r}$.
By Theorem~\ref{clan-sch-thm}
and Lemma~\ref{lem:symmetric-case},
it suffices to show that 
\be\label{bS-S-eq}
\rho_{n+r}^\symType\circ \sh\circ \eval_{p,q}(\bS_{w}) = \rho_{n+r}^\symType\circ \eval_{p+r,q+r}(\fS_{1^r\times w\times 1^r}).\ee
By Remark~\ref{eval-rmk} and Lemma~\ref{lem:sh},
the left side   
is obtained from $\bS_{w}$ by setting 
\be\label{sub-eq1}
(x_{-r+1},x_{-r+2},\dots,x_{p+q}) \mapsto (-\xi_{n+r},-\xi_{n+r-1},\dots,-\xi_1, (0), \xi_1,\dots,\xi_n)
\ee
and $x_i\mapsto 0$ for $i\leq -r$,
where $\xi_i = \rho_{n+r}^\symType(x_i)$ and where 
 the middle $0$ is present  just for $\symType=\BItype$.
On the other hand, since $\fS_{1^r\times w\times 1^r} = \fS_{1^r\times w} \in \ZZ[x_1,x_2,\dots,x_{p+q+r}]$ does not involve   the variables $x_i$ for $i>p+q+r$, the right side of \eqref{bS-S-eq}
is obtained from $\fS_{1^r\times w}$ by substituting 
\be\label{sub-eq2}
(x_1,x_2,\dots,x_{p+q+r}) \mapsto  (-\xi_{n+r},-\xi_{n+r-1},\dots,-\xi_1, (0), \xi_1,\dots,\xi_n).
\ee
The substitutions in \eqref{sub-eq1} and \eqref{sub-eq2} have the same outputs but are applied to sequences of variables that differ by an index shift.
Thus, to prove \eqref{bS-S-eq}, it is enough to check that 
$\fS_{1^r\times w}$ is obtained from $ \bS_w$ by setting $x_i \mapsto x_{i+r}$ for $-r<i\leq p+q$ and $x_i\mapsto 0$ for $i\leq -r$. This more general identity is clear by comparing the monomial expansions of $\fS_{1^r\times w}$ and $ \bS_w$ given in \cite[Thms.~2.5 and 3.2]{LLS},
noting that the reduced words for $1^r\times w$ are 
obtained by adding $r$ to all letters in the reduced words for $w$.

For the other identity, let $\varepsilon : \coh{\symType}\to\Lambda_P$ be the homomorphism setting $x_1=x_2=\dots=0$. Then 
        \[{\iF}^\symType_\gamma=\varepsilon({\widehat \fS}^\symType_\gamma)= \varepsilon \circ \sh\circ \eval_{p,q}(\bS_{w}) = \varepsilon \circ \sh\circ  \eval_{p,q}(F_w(\xleq))
        \]
        by   Definitions~\ref{f-def}, \ref{back-stable-def},
        and \ref{clan-sch-def}.
        As 
        \[\textstyle \varepsilon \circ \sh\circ \eval_{p,q}(h_i(\xleq))=\sum_{r+s=i} q_{r}   e_s(0,\dots,0) = q_i=(-1)^{i} \sh(h_i),\]
        the homomorphism $\varepsilon \circ \sh\circ \eval_{p,q}$ must 
        send $f(\xleq) \mapsto (-1)^{\deg f} \sh(f)$ whenever $f \in \Lambda$ is homogeneous.
      The desired identity therefore follows as \eqref{F-gr-eq} says that $F_w =s_\lambda\in \Lambda$ 
      for $\lambda = \lambda_{P}^{p+q}$.
\end{proof}

\begin{example}
    Suppose $\gamma = (+,-,-,+)$ in type $\CIItype$, so that $p=q=n = 2$. Then
   \[
    P=P(\gamma') = \{1,4\},\quad g_P = 2314,\quad w=g_P^{-1} = 3124,
    \quand \lambda=(2).
    \]
 Then $w=t_2t_1$ and it can be shown using \eqref{F-gr-eq} 
 and the formulas for $\fS_w$ in \cite[\S2.6.4]{Manivel} that
    \[ 
    \bS_{3124} = F_{3124}(\xleq) + F_{1324}(\xleq) \fS_{2134} + \fS_{3124}=h_2(\xleq) + x_1 h_1(\xleq) + x_1^2.
    \]
    In this setup, the evaluation homomorphism $\eval_{p,q}$ sends
    \[h_2(\xleq)\mapsto h_2 -(x_1+x_2)h_1 + x_1x_2,\quad x_1 \mapsto -x_2,\quand h_1(\xleq)\mapsto -h_1 + x_1 + x_2.
    \]
    Collecting these identities gives $\eval_{p,q}(\bS_{3124}) = h_2 - x_1h_1$, so
        \[ {\widehat \fS}^\CIItype_\gamma= \sh\circ \eval_{p,q}(\bS_{3124}) = q_2 +x_1 q_1\quand  {\iF}^\CIItype_\gamma = q_2=  S_{(2)} .
    \]
The results in \cite[\S6.4]{M2025} show that $ {\widehat \fS}^\CIItype_\gamma=\fS^{\Ctype}_{{\bar 2}1^{-1}}=\fS^{\Ctype}_{2{\bar 1}}$ which is also $q_2 +x_1 q_1$ by \cite[Table 2]{billey-haiman}.
\end{example} 

Applying Lemma~\ref{d-clan-schub-lem} to the previous theorem gives this corollary for type DI.

\begin{corollary}\label{d-clan-schub-cor}
Suppose $\gamma \in \Gamma^\DItype_{p,q}$ and $\gamma^\diamond$ is noncrossing. 
Let $P= P((\gamma^\diamond)')$.
Then
\[
 {\widehat \fS}^\DItype_\gamma= \sigmaD\circ \sh\circ \eval_{p,q}(\bS_{w})
 \quand
 {\iF}^\DItype_\gamma = S_{ \lambda}
 \] 
for the permutation $w=g_P^{-1} \in S_{p+q}$ and the partition $\lambda = \lambda_P^{p+q}$.
\end{corollary}

\section{Applications to enumeration}\label{app-sect}

This section discusses some enumerative applications of 
 the results above.
 Specifically, we extract closed formulas 
 that count the \defn{clan words} of any noncrossing $\gamma \in \GammaX$. We then
 calculate the (weighted) number of maximal directed paths in each weak order graph of classical type.

\subsection{Counting clan words}

Given a classical group type $\groupType \in \{\Atype,\Btype,\Ctype,\Dtype\}$
let $\cR^\groupType(w)$ denote the set of reduced words 
for $w \in \altX_n$. Our convention is that elements of this set are integer tuples 
$a=(i_1,i_2,\dots,i_k)$
of shortest possible length such that $w=t_{i_1}t_{i_2}\cdots t_{i_k}$ 
where for $1\leq i < n$ we define
\[
t_i =\begin{cases} 
(i,i+1) &\text{if $\groupType=\Atype$} \\
(i,i+1)(-i,-i-1) &\text{if $\groupType\neq\Atype$}
\end{cases}
\qquand
\ba t_0=(-1,1) &\in \altB_n=\altC_n \\
 t_{-1}=(-1,2)(1,-2) &\in \altD_n.
\ea
\]
We set $\ell(a) = k=\ell^\groupType(w)$ in all types,
writing $\ell^\groupType: \altX_n\to \NN$ for the Coxeter length function.
Also let $\ell_0(a)$ (respectively, $o(a)$)
be the number of entries in the tuple 
equal to $0$ (respectively, $\pm1$).
Notice that $\ell_0(a) = 0$ if $\groupType \notin\{\Btype,\Ctype\}$.

Now let $\symType $   be the type of a symmetric pair 
from Table~\ref{vv-fig}.
For each $\gamma \in \GammaX$,
let $\cR^\symType(\gamma)$ 
be the set of integer
tuples $a=(i_1,i_2,\dots,i_k)$ that label a directed path 
\[\gamma=\gamma^0 \xrightarrow{t_{i_1}}\gamma^1\xrightarrow{t_{i_2}} \cdots \xrightarrow{t_{i_k}}\gamma^k= \gammaDense\]
from $\gamma$ to the sink vertex $\gammaDense \in \GammaX$. 
If $\groupType$ is the classical group type consistent with $\symType$
from \eqref{consistent-eq},
then 
$\textstyle \cR^\symType(\gamma) = 
\bigsqcup_{w \in \cABrion^\symType(\gamma)} \cR^\groupType(w).
$
 We refer to the elements of $\cR^\symType(\gamma)$ as \defn{(reduced) clan words}.

For a homogeneous symmetric function $f \in \Lambda$ of degree $d$, define
$
\sqf(f)=[z_1z_2\cdots z_d]f \in \ZZ
$
to be the coefficient of any square-free monomial of degree $d$ in $f$.
Notice that if $f\in\Lambda$ is homogeneous of degree $d$ and $g \in\Lambda$ is homogeneous of degree $e$ then 
$
\sqf(fg) = \tbinom{d+e}{d} \sqf(f)\sqf(g).
$

The following identities are consequences of the well-known monomial expansions for classical Stanley symmetric functions.
The type A and C cases are mentioned in \cite[\S1]{MP2019},
and the others follow from \cite[Thms.~3 and 4]{billey-haiman}.

\begin{lemma}[\cite{billey-haiman}]
\label{sqf-lem0}
Suppose $u \in S_n$, $v \in \altB_n=\altC_n$, and $w \in \altD_n$. 
Then  
$\sqf(F_u^\Atype) = |\cR^\Atype(u)|$, while
\[
\sqf(F_v^\Btype)
=
2^{\ell^\Btype(v)-\ell_0(v)}|\cR^\Btype(v)|,
\quad
\sqf(F_v^\Ctype)
=
2^{\ell^\Ctype(v)}|\cR^\Ctype(v)|,
\quand
\sqf(F_w^\Dtype) = \sum_{a\in \cR^\Dtype(w)} 2^{\ell^\Dtype(w)-o(a)},
\]
where $\ell_0(v) = |\{ i \in [n] : v(i) < 0\}| =\ell_0(a)$ for any $a \in \cR^\Btype(v)= \cR^\Ctype(v)$.
\end{lemma}

When $\gamma$ is a symmetric or skew-symmetric $(p,q)$-clan
with $n=\lfloor\tfrac{p+q}{2}\rfloor$,
define
\be  \ba 
b(\gamma) &= \# \{ (i,j) : 0<i<j\text{ and }\{-j,i\},\{-i,j\} \in M(\gamma)\}, \\
t(\gamma) &= \# \{ i : 0<i\text{ and }\{-i,i\}\in M(\gamma)\}, \\
c(\gamma) &= n-t(\gamma)-b(\gamma), \\
d(\gamma) &= \tfrac{1}{2}\bigl(\min\{p,q\} -t(\gamma)\bigr).
\ea
\ee
Notice that $p$ and $q$ are uniquely determined by any one-line 
representation of $\gamma$.

\begin{table}
\begin{center}
\def\hhline{\\ & &&&&  \\ [-8pt]\hline & &&&& \\ [-8pt]}
\def\gap{\\[-8pt]&&&&&\\}
\begin{tabular}{| l | l | l | l | l | l |}
\hline&&&&& \\[-8pt]
Type $\symType$ & $\wt^\symType(a)$ & 
${\iF}^\symType_{\gammaNC}$ &  $\| \cR^\symType(\gammaNC)\|$ & $\sum_{\gamma \in \C^\symType} {\iF}^\symType_\gamma$ & $ \sum_{\gamma \in \C^\symType}\|\cR^\symType(\gamma)\| $
\hhline
AI & $ 2^{d(\gamma)} $ & $\text{---}$  &  $\text{---}$ & $Q_{\nu(n-1)}$ & $2^{\lfloor \frac{n-1}{2}\rfloor \lfloor\frac{n}{2}\rfloor}g^{\nu(n-1)}$
\gap
AII & $ 1 $ & $\text{---}$ &  $\text{---}$ & $P_{\nu(n-2)}$ & $2^{ (\frac{n}{2}-1)^2}g^{\nu(n-2)}$
\gap
AIII & $ 1 $ & $s_\lambda s_\mu$ &  $f^{(\lambda,\mu)}$ & $Q_{\nu(p,q)}$ & $2^{pq}g^{\nu(p,q)}$
\hhline
BI & $2^{\ell(a)+b(\gamma)} $ & $S_\lambda$ &  $f^\lambda$  & $S_{\eta} S_{\kappa}$ & $f^{(\eta,\kappa)}$
\hhline
CI & $2^{\ell(a)-\ell_0(a)+c(\gamma)}$ & $Q_\lambda Q_\mu$ & $h^{(\lambda,\mu)}$ & $2^n S_{\delta(n)}$ & $ f^{\delta(n)}$ 
\gap
CII & $2^{\ell(a)}$ & $S_\lambda$ & $f^\lambda$ & $S_{\eta} S_{\kappa}$ & $f^{(\eta,\kappa)}$
\hhline 
DI & $ 2^{\ell(a)-o(a)+d(\gamma)}$ & $S_\lambda$ & $2^{-r_{pq}(\lambda)} f^\lambda$ & $S_{\eta} S_{\kappa}$ & $2^{-\left\lfloor \min\{p,q\}/2\right\rfloor}f^{(\eta,\kappa)}$
\gap
DIII & $ 2^{\ell(a)-o(a)}$ & $P_\lambda P_\mu$ & $ h^{(\lambda,\mu)}$ & $S_{\delta(n-1)}$ &  $ f^{\delta(n-1)}$
\gap\hline
\end{tabular}
\end{center}
\caption{Formulas for Lemma~\ref{wt-lem} and Theorems~\ref{cR-cor} and \ref{closed-thm}. In the second column, $a$ is an element of $\cR^\symType(\gamma)$ for a clan $\gamma \in \Gamma^\symType$.
In the third and fourth columns,
$\gammaNC \in \Gamma^\symType$ is a noncrossing clan and $\lambda$ and $\mu$ are as defined in Theorem~\ref{cR-cor}.
The type AI and AII values in these columns are 
omitted 
since in type AI the only option for $\gammaNC $ is $\gammaDense$ 
and in type AII there is no relevant $\gammaNC $  for $n>0$.
In the fifth and sixth columns, the parameters $n$, $p$, $q$ and partitions $\delta(n)$, $\nu(n)$, $\nu(p,q)$, $\eta$, $\kappa$ are as specified before Theorem~\ref{closed-thm}.
 }
\label{enum-fig}
\end{table}

\begin{lemma}\label{wt-lem}
If 
 $\gamma \in \GammaX_n$ then 
$\textstyle
\sqf({\iF}_\gamma^\symType) = \sum_{a \in \cR^\symType(\gamma)} \wt^\symType(a)
$
for  $\wt^\symType(a)$ as defined in Table~\ref{enum-fig}.
\end{lemma}

\begin{proof}
\cite[Table~4]{M2025} provides a formula for $d^\symType_\gamma$
in each classical type.
From this information, the desired result is obtained by applying 
Lemma~\ref{sqf-lem0} to the definition of ${\iF}^{\symType}_\gamma = \sum_{w \in \cABrion^\symType(\gamma)} 2^{d^\symType_\gamma(w)}  F^{\symType}_{w^{-1}}$, using the fact that $\sqf( F^{\symType}_{w})= \sqf( F^{\symType}_{w^{-1}})$.
For example, in types AII, AIII, CII, and DIII we have $d^\symType_\gamma=0$ as mentioned earlier in 
\eqref{d-fn-eq}, and the result follows immediately.

In types AI and DI, it suffices by Lemma~\ref{sqf-lem0} to check that 
the function $d^\symType_\gamma$ takes constant value $d(\gamma)$
when $\gamma \in \Gamma^\symType$.
For $\symType=\AItype$, suppose $\gamma$ 
 is an involutive $(n,n)$-clan
and $z=z^{-1} \in S_n$ is the involution associated to $\gamma$ by \eqref{involutive-eq}. Then
\[
d(\gamma) = \tfrac{1}{2} (n-t(\gamma)) = \tfrac{1}{2}(n- \# \{ i \in [n]: z(i)=i\}) = \#\{ i \in [n] : z(i)<i\}.\] The last quantity 
matches the constant value of $d^\AItype_\gamma$ provided in \cite[Table~4]{M2025}.

For $\symType=\DItype$, suppose $\gamma$ is a symmetric $(p,q)$-clan
where $p+q=2n$.
Let $\pi_\gamma \in \altB_n$ be the involution sending $i \mapsto i$
for $i \in I_\pm(\gamma)$ and interchanging $i\leftrightarrow j$ for all blocks $\{i,j\} \in M(\gamma)$.
Then define $ \sigma_\gamma\in \altB_n$
to be the signed involution sending $i\mapsto -\pi_\gamma(i)$.
The information in \cite[Table~4]{M2025} shows that $d^\DItype_\gamma$ takes constant value
\be\label{d-DI-eq}
d^\DItype_\gamma(w)=  \tfrac{1}{2}  \cdot \#\{ i \in [\pm n] :   {\sigma_\gamma}(i) < i \} - \tfrac{|p-q|}{4}
\qquad\text{for all }w \in \cABrion^\DItype(\gamma).
\ee
Notice that 
\[
\#\{ i \in [\pm n] :   {\sigma_\gamma}(i) < i \} = \tfrac{1}{2}  | I_+(\gamma)| +  \tfrac{1}{2} | I_-(\gamma)| + | M(\gamma)| - t(\gamma) 
=  n - t(\gamma).
\]
Since $n - \frac{|p-q|}{2} = \frac{p+q - |p-q|}{2} = \min\{p,q\}$, it follows that $d^\DItype_\gamma = d(\gamma)$ as needed.

Finally, for $\symType \in \{\BItype,\CItype\}$, fix $\gamma \in \GammaX_n$ and define $ {\sigma_\gamma} \in \altB_n$ as above. Then \cite[Table~4]{M2025} gives 
\be\label{d-BI-CI-eq}
d^\symType_\gamma(w) =\begin{cases}
 \#\{ i\in [n] : 0 <  {\sigma_\gamma}(i) <i\} + \ell_0(w) 
 &\text{if $\symType=\BItype$}\\
  \#\{ i\in [n] :   {\sigma_\gamma}(i) <i\} - \ell_0(w)
  &\text{if $\symType=\CItype$}
  \end{cases}
\qquad\text{for all $w \in \cABrion^\symType(\gamma)$.}
\ee
Comparing with Lemma~\ref{sqf-lem0} shows that we just need to check that 
\[\#\{ i\in [n] : 0 <  {\sigma_\gamma}(i) <i\} = b(\gamma)\text{ in type BI}
\quand \#\{ i\in [n] :   {\sigma_\gamma}(i) <i\} = c(\gamma)\text{ in type CI}.
\]
Both identities are straightforward.
\end{proof}

As a consequence of the preceding lemma, the following weighted cardinality
of $\cR^\symType(\gamma)$ can be extracted as a coefficient of the homogeneous symmetric function
${\iF}^\symType_\gamma$.

\begin{definition}
For each clan $\gamma \in \GammaX$
let $\|\cR^\symType(\gamma)\| = \sum_{a \in \cR^\symType(\gamma)} \|a\|$ where
\be \|a\| :=
\begin{cases} 
 2^{-\ell_0(a)}&\text{if $\symType=\CItype$},
\\
2^{-o(a)}&\text{if $\symType\in \{\DItype, \DIIItype\}$},
\\
1 &\text{otherwise}.
 \end{cases}
\ee
Notice that $\|\cR^\symType(\gamma)\|=|\cR^\symType(\gamma)|$ is the usual cardinality when $\symType \in \{\AItype,\AIItype,\AIIItype,\BItype,\CIItype\}$.
\end{definition}

Lemma~\ref{wt-lem} implies the following identities.

\begin{proposition}\label{sqf-widehat-prop} If $\gamma \in \GammaX$ and $\deg = \deg {\iF}^\symType_{\gamma} =\ell(a)$ for any $a \in \cR^\symType(\gamma)$ then 
\[%\be\label{sqf-widehat-eq}
\sqf({\iF}^\symType_{\gamma}) = \begin{cases}
2^{d(\gamma)} \cdot |\cR^\AItype(\gamma) | & \text{if $\symType=\AItype$}
\\[-12pt]\\
  |\cR^\symType(\gamma) | & \text{if $\symType\in\{ \AIItype,\AIIItype\}$}
\\[-12pt]\\
2^{\deg+b(\gamma)} \cdot |\cR^\BItype(\gamma)|  & \text{if $\symType=\BItype$}
\\[-12pt]\\
2^{\deg+c(\gamma)} \cdot \|\cR^\CItype(\gamma)\| & \text{if $\symType= \CItype$}
\\[-12pt]\\
2^{\deg+d(\gamma)} \cdot\|\cR^\DItype(\gamma)\| &\text{if $\symType=\DItype$}
\\[-12pt]\\
2^{\deg} \cdot\|\cR^\symType(\gamma)\| &\text{if $\symType\in\{\CIItype,\DIIItype\}$}.
\end{cases}
\]
\end{proposition}

Given a partition $\lambda$ and a strict partition $\mu$,
let $f^\lambda$ be the number of standard tableaux of shape $\lambda$
and let $g^\mu$ be the number of (unmarked) standard shifted tableaux of shape $\mu$. 
Both quantities can be expressed as closed-form products via  
well-known \defn{hook length formulas} (see, e.g., \cite{Fischer}).
Moreover, from \cite[\S{I.5} and \S{III.8}]{Macdonald} we have the identities
\be\label{sqf-eq0}
\sqf(s_\lambda) = f^\lambda,
\qquad 
\sqf(S_\lambda)=2^{|\lambda|}f^\lambda,
\qquand
\sqf(Q_\mu)=2^{\ell(\mu)} \sqf(P_\mu)=2^{|\mu|}g^\mu.
\ee
We also define
\[ 
f^{(\lambda,\mu)} = \tbinom{|\lambda|+|\mu|}{|\lambda|} f^\lambda f^\mu,
\qquad
g^{(\lambda,\mu)} = \tbinom{|\lambda|+|\mu|}{|\lambda|} g^\lambda g^\mu,
\qquand
h^{(\lambda,\mu)}=2^{-\ell(\lambda)-\ell(\mu)}g^{(\lambda,\mu)},
\]
where in the first definition $\lambda$ and $\mu$ can be arbitrary partitions and in the second two definitions both $\lambda$ and $\mu$ must be strict. 
When $p,q \in \NN$ have the same parity and $\lambda$ is any partition,
let 
\be r_{pq}(\lambda) := \# \bigl\{ (i,j) \in D_\lambda : i-j =\tfrac{p-q}{2}\bigr\}\quad\text{where }D_\lambda = \{ (i,j) \in \PP\times \PP : 1 \leq j \leq \lambda_i\}.
\ee

If $\gamma$ is a clan with finite base set $X$ then let $\gamma' \in \Gamma^\AIIItype_{|X|}$ be the clan with the same one-line representation as $\gamma$. Notice that $\gamma=\gamma'$ if $X = \{1,2,\dots,|X|\}$.
Recall from Theorem~\ref{thm:richardson} that $P(\gamma) = I_+(\gamma)\sqcup R(\gamma)$ and $Q(\gamma) = I_-(\gamma) \sqcup R(\gamma)$. Define $\lambda_I^{p+q}$, $A(\gamma)$, and $B(\gamma)$ as in \eqref{lambda-eq} and \eqref{AB-eq0}.

\begin{theorem}\label{cR-cor}
Let $\gammaNC \in \GammaX$ be a noncrossing $(p,q)$-clan. Define $P=P(\gammaNC')$, $Q=Q(\gammaNC')$,
and
\[
\lambda = \begin{cases}
A(\gammaNC) & \text{when $\symType=\CItype$} \\
A(\gammaNC) - 1 & \text{when $\symType=\DIIItype$}  \\
\lambda_P^{p+q} & \text{otherwise}
\end{cases}
\qquand
\mu = \begin{cases}
B(\gammaNC) & \text{when $\symType=\CItype$} \\
B(\gammaNC) - 1 & \text{when $\symType=\DIIItype$} \\
\lambda_Q^{p+q} & \text{otherwise}.
\end{cases}
\]
Then  ${\iF}^\symType_{\gammaNC}$ and $\|\cR^\symType(\gammaNC)\|$ have the formulas given in Table~\ref{enum-fig} outside types AI and AII.
\end{theorem}

The type AI and AII cases are trivial, 
since there is only one noncrossing $\gammaNC \in \Gamma^\AItype_n$
(namely, the one with one-line representation $(1,2,\dots,n,n,\dots,2,1)$),
for which ${\iF}^\AItype_{\gammaNC} = 1$ and $\|\cR^\AItype(\gammaNC)\|=1$.
In type AII there are no noncrossing elements of $\Gamma^\AIItype_n$ for $n>0$.

\begin{proof}
 The formula for  ${\iF}^\AIIItype_{\gammaNC}$ holds by Theorem~\ref{AIII-thm}.
In the other types, 
notice that $b(\gammaNC ) = 0$
and that $c(\gammaNC) = |A(\gammaNC )|+ |B(\gammaNC )| = \ell(\lambda)+\ell(\mu)$ in type CI.
When $\gammaNC \in \Gamma^\DItype_{p,q}$ for parameters $p,q \in\NN$ 
with $p+q=2n$,
we also claim that 
\[ d(\gammaNC) = r_{pq}(\lambda)\quad\text{for $\lambda=\lambda_P^{p+q}$.}
\] To show this, note that $|P| = p$
since $|P|+|Q|=p+q$ and $|P|-|Q|=p-q$, so we can write $P=\{a_1<\dots<a_p\}$
and
$\lambda = (q+i-a_i : i=1,2,\dots,p).
$
Let $k_1 = |I_+(\gamma'_{\mathrm{nc}})\cap [n]|$ and let $k_2$ be the number of blocks $\{i,j\} \in M(\gamma'_{\mathrm{nc}})$ with $i,j \in [n]$.
Since $\gammaNC$ is symmetric and noncrossing,
the sum $k :=k_1+k_2$ is equal to $|P\cap [n]|$ and it holds that
 $p=  |P| = 2k + t(\gammaNC)$.
Therefore
\be\label{rpq-eq1}
d(\gammaNC) = \tfrac{\min\{p,q\}-t(\gammaNC)}{2} 
= \tfrac{\min\{p,q\}-(p-2k)}{2} 
= k - \max\bigl\{ \tfrac{p-q}{2}, 0\bigr\}.
\ee
On the other hand, since $a_i \leq n$ precisely when $\lambda_i \geq q +i-n = i -\tfrac{p-q}{2}$,
we have 
\[ k = \#(\{a_1,\dots,a_p\} \cap [n]) = |Y|\quad\text{for }Y:=\bigl\{ i \in [p] : \lambda_i \geq i -\tfrac{p-q}{2}\bigr\}.
\]
Let $Z := \bigr\{ (i,j) \in D_\lambda : i-j=\tfrac{p-q}{2}\bigr\}$.
The map $i\mapsto (i,i -\tfrac{p-q}{2})$ is a bijection $\{ i \in Y : i > \tfrac{p-q}{2}\} \to Z$ and the size of the domain for this map is $|Y| - \max\bigl\{ \tfrac{p-q}{2}, 0\bigr\}$. Thus we also have 
\be\label{rpq-eq2}
r_{pq}(\lambda) = |Z| = |Y|- \max\bigl\{ \tfrac{p-q}{2}, 0\bigr\} = k- \max\bigl\{ \tfrac{p-q}{2}, 0\bigr\}.
\ee
Comparing \eqref{rpq-eq1} and \eqref{rpq-eq2} gives the desired claim $d(\gammaNC)=r_{pq}(\lambda)$.

From these observations,
the remaining formulas for ${\iF}^\symType_{\gammaNC}$
are clear from 
Theorems~\ref{CI-thm}, \ref{DIII-thm}, and \ref{thm:symmetric-case},
and the weighted count of $\cR^\symType(\gammaNC)$
follows
by applying
 Proposition~\ref{sqf-widehat-prop} and \eqref{sqf-eq0}.
\end{proof}

\subsection{Counting weak order paths}

There is also a simple expression for the sum $\sum_{\gamma } {\iF}^\symType_\gamma$
over all indices $\gamma \in \GammaX$ for the closed $K$-orbits in $\cF^\symType$.
From \cite{WyserThesis}, the sets of such indices have the following descriptions.

\begin{definition} Recall that a clan $\gamma$ is \defn{matchless} if $M(\gamma)=\varnothing$.
\bei
\item[(a)] Let $\C^\symType_n$ be the set of matchless 
clans in $\Gamma^\symType_n$ when $\symType \in \{\CItype,\DIIItype\}$.

\item[(b)] Let $\CX_{p,q}$ be the set of matchless 
clans in $\GammaX_{p,q}$ when $\symType \in \{\AIIItype, \BItype, \CIItype\}$.

\item[(c)] Let $\C^\DItype_{p,q}$ be the set of clans $\gamma \in \Gamma^\DItype_{p,q}$ with $M(\gamma) \subseteq \{\{-1,1\}\}$.

\item[(d)] Let $\C^\AItype_n  = \{ \gammaClosed\}$
where $\gammaClosed$ is  the sign-free symmetric clan on $[\pm n]$
with \[M(\gammaClosed) = \{ \{i, i-n-1\} : i \in [n]\}.\]
When $n$ is even, also set $\C^\AIItype_n=\{\gammaClosed\}$.
\eei
\end{definition}

In type DI,  every $\gamma \in \C^\DItype_{p,q}$
is either matchless (when $p$ and $q$ are even) or has $M(\gamma) = \{\{-1,1\}\}$ (when $p$ and $q$ are odd).
We drop the subscripts and just write $\C^\symType$ when these are clear from context.
Besides indexing the closed $K$-orbits in $\cF^\symType$,
the set $\C^\symType$ also consists of all source vertices in the weak order graph
of type $\symType$ \cite{WyserThesis}.

For the next theorem, we fix  parameters  $n \in \PP$ and $p,q\in \NN$  for type $\symType$
as in Table~\ref{vv-fig}. 
This means $n$ is even in type AII, $n=p+q$ in type AIII, $2n+1=p+q$ in type BI, and $2n=p+q$ in types CII and DI. We set $p=q=n$ for types AI, AII, CI, and DIII
(as all elements of $\GammaX$ in these types are $(n,n)$-clans), 
and in type CII we require $p,q \in 2\NN$.
Now consider the partitions 
\be\label{delta-tau-eq}
\ba
\delta(n) &= (n,n-1,\dots,3,2,1),
\\
 \nu(n) &=(n,n-2,n-4,\dots),
 \\
\nu(p,q) &= (p+q-1,p+q-3,\dots,|p-q|+1).
\ea
\ee
We interpret $\delta(n)=\nu(n) =\emptyset$ when $n\leq 0$ and $\nu(p,q)=\emptyset$ when $\min\{p,q\}=0$.
Also let
\be
\eta=(\lfloor p/2\rfloor^{\lceil q/2\rceil})
\quand
 \kappa=(\lceil p/2\rceil^{\lfloor q/2\rfloor})\ee
where $(a^b)$ is the partition with $b$ parts of size $a$.

\begin{theorem}\label{closed-thm}
The sums  $\sum_{\gamma \in \C^\symType} {\iF}^\symType_\gamma$ and $ \sum_{\gamma \in \C^\symType}\|\cR^\symType(\gamma)\| $
have the formulas given in Table~\ref{enum-fig}.
\end{theorem}

Our expressions for the second sum give closed formulas for the number of 
maximal directed paths in the weak order graphs
of types AI, AII, AIII, BI, and CII, where paths are distinguished by their sequences of edge labels and starting vertex.

\begin{proof}
We just need to prove the formulas for 
$\sum_{\gamma \in \C^\symType} {\iF}^\symType_\gamma$
since the expressions 
for $ \sum_{\gamma \in \C^\symType}\|\cR^\symType(\gamma)\| $ then follow from Proposition~\ref{sqf-widehat-prop} and
\eqref{sqf-eq0} as ${\sqf({\iF}^\symType_\gamma)}/{\|\cR^\symType(\gamma)\|}$ is constant for  $\gamma \in \C^\symType$.

In type AI and in type AII when $n$ is even, we have
$\sum_{\gamma \in \C^\symType} {\iF}^\symType_\gamma = {\iF}^\symType_{\gammaClosed}$. The clan $\gammaClosed$ corresponds to $w^\Atype_0 \in S_n$ under the correspondence \eqref{involutive-eq},
and the  identities
${\iF}^\AItype_{\gammaClosed} = Q_{\nu(n-1)}$ and 
${\iF}^\AIItype_{\gammaClosed} = P_{\nu(n-2)}$ 
follow from  \cite[Cor.~1.14]{HMP4} and \cite[Thms.~1.3 and 1.4]{HMP5}.
(The symmetric functions $\hat F_{w^\Atype_0}$ and $\hat F^{\tt FPF}_{w^\Atype_0}$ in the cited results coincide with $2^{-\lfloor n/2\rfloor}{\iF}^\AItype_{\gammaClosed}$ and ${\iF}^\AIItype_{\gammaClosed}$
by \cite[Table~4 and Prop.~9.6]{M2025}.)

The formula for $\sum_{\gamma \in \C^\symType} {\iF}^\symType_\gamma$ in type AIII is \cite[Thm.~74]{BurksPawlowski}.
For types CI and DIII, we observe that Theorems~\ref{CI-thm} and \ref{DIII-thm} imply that
\[
\sum_{\gamma \in \C^\CItype_n} {\iF}^\CItype_\gamma=
\sum_{A\sqcup B= [n]} Q_A Q_B
\quand 
\sum_{\gamma \in \C^\DIIItype_n} {\iF}^\DIIItype_\gamma=
\sum_{\substack{A\sqcup B= [n] \\ |A| \in 2\NN}} P_{A-1} P_{B-1}
=
\sum_{A\sqcup B= [n-1]} P_{A} P_{B}.
\]
On the other hand, DeWitt proves in \cite[Lem.~V.4 and Eq.~(5.6)]{Dewitt} that
\be\textstyle
\sum_{A\sqcup B= [n]} P_A \otimes P_B=2^{-n}\sum_{A\sqcup B= [n]} Q_A \otimes Q_B = \Delta(s_{\delta(n)})
.\ee
Since the involution $\omega$ restricts to the identity on $\Lambda_P$ \cite[\S{III.8}, Ex.~3]{Macdonald}, it follows from \eqref{S-lambda-def} that 
\[\textstyle
\sum_{\gamma \in \C^\CItype_n} {\iF}^\CItype_\gamma=
 2^n\cdot \nabla \circ (\omega \otimes \id) \circ \Delta(s_{\delta(n)}) 
\quand
\sum_{\gamma \in \C^\DIIItype_n} {\iF}^\DIIItype_\gamma=
 \nabla \circ (\omega \otimes \id) \circ \Delta(s_{\delta(n-1)})
\]
 are respectively 
$2^n S_{\delta(n)}$
and 
$S_{\delta(n-1)}$, as desired.

To handle types BI, CII, and DI,
assume $p,q\in \NN$ are not both odd and define
\[
\Sigma_{p,q} := \sum_{ \substack{\{a_1<a_2<\dots<a_{q}\} \subseteq [p+q] \\ a_i + a_{q+1-i} = p+q+1\ \forall i \in [q]} } s_{(a_q-q,\dots,a_2-2,a_1-1)}.
\]
When $p,q\in\NN$ are both odd with $q=2k+1$, let 
\[
\Sigma_{p,q} := \sum_{ \substack{\{a_1<a_2<\dots<a_{q}\} \subseteq [p+q] \\ a_i + a_{q+1-i} = p+q+1\ \forall i \in [k] \\ a_{k+1}=n} } s_{(a_q-q,\dots,a_2-2,a_1-1)}.
\]
For the nearly identical rectangular partitions  $\eta$ and $\kappa$, the Littlewood-Richardson rule takes the simple form 
$s_\eta s_\kappa = \Sigma_{p,q}$ \cite[Thm.~2.4]{Okada}. On the other hand,
since $S_{\lambda} = S_{\lambda^\top}$,
 Theorem~\ref{thm:symmetric-case} gives
\[\textstyle
\sum_{\gamma \in \C^\symType_{p,q}} {\iF}^\symType_\gamma =  \nabla \circ (\omega \otimes \id) \circ \Delta(\Sigma_{p,q})
\]
for each $\symType \in \{\BItype,\CIItype,\DItype\}$, assuming $p,q\in 2\NN$ in type CII. Since $\nabla \circ (\omega \otimes \id) \circ \Delta$ is an algebra homomorphism $\Lambda \to \Lambda_Q$, we conclude that 
$\sum_{\gamma \in \C^\symType_{p,q}} {\iF}^\symType_\gamma = S_\eta S_\kappa$ for each $\symType \in \{\BItype,\CIItype,\DItype\}$.
\end{proof}

\section{Stanley symmetric functions for involutions}
\label{ssffi-sect}

In this final section,
we consider a natural algebraic definition of \defn{involution Schubert polynomials} and \defn{involution Stanley symmetric functions}
for any classical Weyl group. These objects
turn out to be special cases of clan Schubert polynomials and clan Stanley symmetric functions.
This connection lets us derive several related identities,
 resolving some conjectures from \cite{HM,MP2019}.

\subsection{Definitions and basic properties}

Choose a classical group type $\groupType \in \{\Atype,\Btype,\Ctype,\Dtype\}$.
Write $\circ$ for the Demazure product of $\altX_n$ as defined in Section~\ref{mot-sect}.

Fix $y,z \in \altX_n$ and suppose $\theta =\theta^{-1}\in \Aut(\altX_n)$  
 preserves the set of simple generators in $\altX_n$.
Then we define 
$ \cVX_\theta(y,z)$ to be the set of minimal-length elements $w \in \altX_n$
with $z = \theta(w)\circ y \circ w^{-1}$. 
Most of the time we will take $\theta=\id$ to be the identity map,
but there is a nontrivial choice of $\theta$ for types A and D,
which we denote by $\ast$ and $\diamond$, respectively. These automorphisms
satisfy
\be
\ba
t_i^\ast &= t_{n-i} = w^\Atype_0 t_i w^\Atype_0&&\text{when $i \in [n-1]$ and $\groupType=\Atype$},
\\
t_i^\diamond &= t_0 t_i t_0&&\text{when $i \in[n-1]\sqcup\{-1\}$ and $\groupType=\Dtype$}.
\ea
\ee
Thus $t_{ 1}^\diamond = t_{- 1}$ and $t_{-1}^\diamond=t_1$ while $t_i^\diamond=t_i$ for $i>1$. When $n=1$ both $\ast$ and $\diamond$ coincide with $\id$.

\begin{definition}\label{inv-sch-def}
Let $\widehat\fkS^{\groupType,\theta}_{y,z} =\textstyle \sum_{w \in \cVX_\theta(y,z)} \fkS^\groupType_{w^{-1}} \in \coh{\groupType}
$ and 
$\iF^{\groupType,\theta}_{y,z} =\textstyle \sum_{w \in \cVX_\theta(y,z)} F^\groupType_{w^{-1}} \in \Lambda$.
\end{definition}

 We primarily consider the following special cases of these objects.
When $n$ is even, define 
\be 1_\fpf^\Atype =1_\fpf^\Btype=1_\fpf^\Ctype=1_\fpf^\Dtype:= t_1t_3t_5\cdots t_{n-1}.\ee
 When $n$ is odd, we  set
\be
1_\fpf^\Btype=1_\fpf^\Ctype := 
t_0t_2t_4\cdots t_{n-1}
\quand
1_\fpf^\Dtype := 
t_2t_4\cdots t_{n-1} 
\ee
but leave $1_\fpf^\Atype$ undefined.
 
 Define
$
\cVfpf^\groupType(z)  := \cV^\groupType_\theta(1^\groupType_\fpf,z)
$
where $\theta$ is the automorphism $\diamond$ when $\groupType=\Dtype$ and $n$ is odd,
and $\id$ otherwise.
When $n$ is odd,
we 
set $\cVfpf^\Atype(z)=\varnothing$.
Now define
\be\label{fpf-eq}
\textstyle
\widehat\fkS^{\groupType,\fpf}_z := \sum_{w \in \cVfpf^\groupType(z)} \fkS^\groupType_{w^{-1}}
\qquand
\iF^{\groupType,\fpf}_z := \sum_{w \in \cVfpf^\groupType(z)} F^\groupType_{w^{-1}}. 
 \ee 
 For each automorphism $\theta$, 
 we further abbreviate by writing
\be\label{inv-eq}
\widehat\fkS^{\groupType,\theta}_{z}:=\widehat\fkS^{\groupType,\theta}_{1,z},
\qquad
\iF^{\groupType,\theta}_{z}:=\iF^{\groupType,\theta}_{1,z},
\qquad
\widehat\fkS^{\groupType}_z:=\widehat\fkS^{\groupType,\id}_{z},
\qquand \iF^{\groupType}_z:=\iF^{\groupType,\id}_{z}.
\ee
Likewise, set 
$\cVX(y,z):=\cVX_\id(y,z)$ along with $\cVX_\theta(z):=\cVX_\theta(1,z)$ and $\cVX(z):=\cVX(1,z)$.
Following \cite{BurksPawlowski,HMP1,MP2019}, 
we refer to $\widehat\fkS^{\groupType,\theta}_{z}$ and $\widehat\fkS^{\groupType,\fpf}_{z}$ as \defn{involution Schubert polynomials}, and to $\iF^{\groupType,\theta}_{z}$ and $\iF^{\groupType,\fpf}_{z}$ as
 \defn{involution Stanley symmetric functions}.

 \begin{remark}
 It is natural to consider the polynomials
$\widehat\fkS^{\groupType,\theta}_{z} $ and $\widehat\fkS^{\groupType,\fpf}_{z} $ since they turn out to give rescaled instances of Definition~\ref{clan-sch-def}. This accounts for why
 the summation indices are inverted in Definition~\ref{inv-sch-def}.
 This convention is mostly immaterial for involution Stanley symmetric functions.
In type A, if we fix $y=y^{-1} \in S_n$ and $z=z^{-1} \in S_n$ and let $\tilde y = w^\Atype_0 y$ and $\tilde z = w^\Atype_0 z$, then 
 \be\label{yzyzyz-eq}
 \textstyle 
 \iF^\Atype_{ y,z} = \sum_{w \in \cV^\Atype_\ast(\tilde z,\tilde y)} F^\Atype_{w} 
 \qquand
\iF^{\Atype,\ast}_{\tilde y, \tilde z}=  \sum_{w \in \cV^\Atype( z, y)} F^\Atype_{w}
 \ee
 by \cite[Cor.~3.9]{HMP2}.
 Moreover, it follows by taking $\beta=0$ in \cite[Lem.~5.3 and Cor.~5.10]{MarSp} that
 \be\label{yzyzyz-eq2}
 \textstyle
 \iF^{\Atype}_z 
 =\sum_{w \in \cV^\Atype(z)} F^\Atype_{w}
 = \iF^{\Atype}_{z^\ast} 
 \qquand
 \iF^{\Atype,\fpf}_z 
 = \sum_{w \in \cVfpf^\Atype(z)} F^\Atype_{w}
 = \iF^{\Atype,\fpf}_{z^\ast}.
 \ee
In addition, if $\groupType \in\{\Btype,\Ctype,\Dtype\}$ then $F^\groupType_{w} = F^\groupType_{w^{-1}}$ for all $w \in \altX_n$ by \cite[Cors.~3.5 and 3.11]{billey-haiman}. 
 \end{remark}
 
 The sums defining $\widehat\fkS^{\groupType,\theta}_{y,z} $ and $\iF^{\groupType,\theta}_{y,z}$ are often empty, though outside this situation 
 both objects are nonzero.
 We can classify  precisely when this happens
 for $y \in \{1,1^\groupType_\fpf\}$.
  Given $ v \in \altB_n$ 
let $\neg(v) = |\{ i \in [n] : v(i)=-i\}|$ and recall that $\ell_0(v) = |\{ i \in [n] : v(i)<0\}|$.
 
\begin{proposition}\label{fpf-prop}
Fix $z \in \altX_n$.
Then $\cVX_\theta(z)\neq \varnothing$ 
 if and only if 
\[
z \in \I_\theta(\altX_n) := \left\{ v \in \altX_n : v^{-1} = \theta(v)\right\}.
\]
Similarly,  $\cVfpf^\groupType(z)\neq \varnothing$ 
 if and only if $z \in \Ifpf(\altX_n)$ where
\bei
\item[(a)] if $\groupType \in \{\Atype,\Btype,\Ctype\}$, then $\Ifpf(\altX_n):= \Bigl\{ v \in \altX_n: v=v^{-1}\text{ and }v(i) \neq i\text{ for all }i \in [n]\Bigr\};$

\item[(b)] if $n$ is even, then $ \Ifpf(\altD_n):= \Bigl\{ v \in \Ifpf(\altB_n) \cap \altD_n : \neg(v) > 0 \text{ or }\ell_0(v)\equiv 0 \modu 4)\Bigr\}$;

\item[(c)] if $n$ is odd, then $ \Ifpf(\altD_n):= \Bigl\{ v \in \altD_n : t_0v \in \Ifpf(\altB_n)\Bigr\} \subseteq \I_\diamond(\altD_n)$.
\eei
\end{proposition}
 
 \begin{proof}
We have $\cVX_\theta(z) \neq \varnothing$ if and only if $z \in \I_\theta(\altX_n)$ by \cite[Cors.~2.2 and 2.3]{HMP2}.
The claim that
$\cVX_\fpf(z) \neq \varnothing$ if and only if $z \in \I_\fpf(\altX_n)$ holds in type A by \cite[Cor.~2.2]{HMP1} and in types B and C by \cite[Lem.~7.10 and Cor.~7.11]{HM}.

For type D, we have $\cV^\Dtype_\fpf(z) \neq \varnothing$ if 
$z \in \I_\fpf(\altD_n)$ by \cite[Props.~2.16 and 3.12]{M2025}.
Conversely, one can check that $\theta(w) \circ 1_\fpf^\Dtype \circ w^{-1}$
for $\theta=(\diamond)^n$ is always in $\I_\fpf(\altD_n)$ when $w \in \altD_n$ using the 
formulas in \cite[\S3.1.3]{M2025}.
This implies that $\cVfpf^\Dtype(z) \neq \varnothing$ only if 
$z \in \I_\fpf(\altD_n)$.
 \end{proof}

Define $\Jfpf(\altD_n)\subseteq \Ifpf(\altD_n)$ to be the set of ``negated- and fixed-point-free'' elements
\be
\Jfpf(\altD_n) = 
\Bigl\{v \in \Ifpf(\altD_n) : \neg((t_0)^nv) \leq 1\Bigr\}.
\ee
When $n$ is even, any $v \in \Ifpf(\altD_n)$ has $\neg(v) \in \{0,2,4,\dots\}$. When $n$ is odd and 
$v \in \Ifpf(\altD_n)$, the element $t_0 v$ is a fixed-point-free involution in $\altB_n$ with $\neg(t_0v) \in \{1,3,5,\dots\}$. 
Thus, $\Jfpf(\altD_n)$ consists of the elements of $\Ifpf(\altD_n)$ with as few negated points as possible.

\begin{proposition}\label{diamond-inv-prop}
Suppose $z \in \altD_n$ and define $\sigmaD$ as in \eqref{sigmaD-eq}. Then
\[
\widehat\fkS^{\Dtype,\theta}_{z^\diamond} = \sigmaD(\widehat\fkS^{\Dtype,\theta}_{z})
\qquand
\iF^{\Dtype,\theta}_{z^\diamond}=\iF^{\Dtype,\theta}_{z}\]
when $\theta \in \{\id,\diamond\}$ 
or when $n$ is odd and $\theta=\fpf$.
\end{proposition}

The case  $\theta=\fpf$ is excluded when $n$ is even
since then $\Ifpf(\altD_n)$ is not preserved by $\diamond$.

\begin{proof}
The sets $\cV^\Dtype(z^\diamond)$, $\cV_\diamond^\Dtype(z^\diamond)$, and (when $n$ is odd) $\cVfpf^\Dtype(z^\diamond)$
are given by applying $\diamond $ to all elements of 
$\cV^\Dtype(z)$, $\cV_\diamond^\Dtype(z)$, and $\cVfpf^\Dtype(z)$ as $(1_\fpf^\Dtype)^\diamond = 1_\fpf^\Dtype$ when $n$ is odd.
Now apply Lemma~\ref{d-schub-lem}.
\end{proof}

Going forward, we fix a symbol $\theta \in \{\id, \ast,\diamond,\fpf\}$.
We can only have $\theta=\ast$ when $\groupType=\Atype$
and we can only have $\theta=\diamond$ when $\groupType=\Dtype$.
We also assume that $n$ is even if $\theta=\fpf$ and $\groupType=\Atype$.
We refer to pairs $(\groupType,\theta)$ satisfying these conditions as \defn{admissible}.

Let  $z \in \I_\theta(\altX_n)$.
For the next definition and theorem, we assume that $z \in \Jfpf(\altD_n)$
when $\groupType=\Dtype$ and $\theta=\fpf$.
Now consider the element
\be\label{u-def}
\tilde z = \begin{cases} 
t_0z \in \altB_n &\text{if $\groupType=\Dtype$ and either $\theta=\diamond$ or ($\theta=\fpf$ and $n$ is odd)} \\
z \in \altX_n &\text{otherwise}.
\end{cases}
\ee
Define $M$ to
be the matching consisting of
\bei
\item when $\groupType=\Atype$ and $\theta=\ast$, the pairs $\{i,n+1 -  z(i)\}$ with $i + z(i)\neq n+1$ for $i \in [n]$;

\item when $\groupType=\Atype$ and $\theta\neq \ast$, the pairs $\{i,-z(i)\}$ for $i \in [n]$;

\item in all other cases, the pairs $\{i,-\tilde z(i)\}$ with $i+\tilde z(i)\neq 0$ for $i \in [\pm n]$. 
\eei
Next, let $X$ be the set
\[
X = \begin{cases}
[n] &\text{if $\groupType=\Atype$ and $\theta=\ast$}\\
[\pm n]\sqcup\{0\} &\text{if $\groupType=\Ctype$ and $\theta=\id$}\\
[\pm n] &\text{otherwise}.
\end{cases}
\]
Finally, we form the \defn{sign sequence} of a clan $\gamma$ 
by removing each integer entry $c_i \in \ZZ$ from an arbitrary one-line
representation $(c_1,c_2,\dots,c_{|X|})$.

\begin{definition} Let 
$\gamma^{\groupType,\theta}_+(z)$ be the clan with base set $X$, matching 
 $M$, and sign sequence
\[
\begin{cases} 
\emptyset &\text{if ($\groupType= \Atype$ and $\theta\neq \ast$) or ($\groupType=\Dtype$, $\theta=\fpf$, and $n\in 2\NN$)}, \\
(+,-) &\text{if $\groupType=\Dtype$, $\theta=\fpf$, $n\notin 2\NN$, and $\ell_0(t_0z) \equiv 1 \modu 4)$}, \\
(-,+) &\text{if $\groupType=\Dtype$, $\theta=\fpf$, $n\notin 2\NN$, and $\ell_0(t_0z) \equiv 3 \modu 4)$}, \\
(\dots, +,-, +, +, -,+,\dots)&\text{if ($\groupType\in \{\Btype,\Ctype\}$ and $\theta=\fpf$) or ($\groupType=\Dtype$ and $\theta\neq \fpf$)}, 
\\
(+, -, +, - ,\dots)&\text{otherwise}.
\end{cases}
\]
Let $\gamma^{\Dtype,\fpf}_-(z)=\gamma^{\Dtype,\fpf}_+(z)$ and in all other cases
set $\gamma^{\groupType,\theta}_-(z) = - \gamma^{\groupType,\theta}_+(z)$.
\end{definition}

 In type D when $\theta=\fpf$ and $n$ is odd,
 the set $M$ has exactly $n-1$ blocks and only one of the four sign sequences $(+,+)$, $(+,-)$, $(-,+)$, $(-,-)$ yields an even-strict skew-symmetric clan in $\Gamma^\DIIItype_n$.
 In the other types, the clans $\gamma^{\groupType,\theta}_\pm(z)$
 are formed by just taking the two possible sign sequences that alternate between $+$ and $-$, allowing one repetition in the center when we wish to make these clans symmetric. 
 
 Suppose $v$ is an element of $S_n$ or $\altB_n$. Then define
 \be\label{AB-eq}
 \cyc(v) =\#\{ i \in [n] :   v(i)<i\} 
 \quand 
\bcyc(v) = \#\{ i \in [n] : 0<v(i)<i\}.
 \ee
 When $v \in \altD_n$ we also set 
 \be\label{CD-eq}
\dcyc(v)= \tfrac{1}{2}\cdot \#\{ i \in [\pm n] : v(i) <i\}
\quand
\dcyc_\diamond(v)= \tfrac{1}{2}\cdot \#\{ i \in [\pm n] : t_0v(i) <i\}-\tfrac{1}{2}.
\ee

 \begin{table}
\begin{center}
\def\hhline{\\ & &&&&&&  \\ [-8pt]\hline & &&&&&& \\ [-8pt]}
\def\gap{\\[-8pt]&&&&&&&\\}
\begin{tabular}{| l | l | l| l | l | l | l | l |}
\hline&&&&&&& \\[-8pt]
Type $\groupType$ & Symbol $\theta$ & 
Type $\symType$ &  $p$ & $q$ & $N(z) $ & 
$\iF^{\groupType,\theta}_{\zVex}$ 
& $ \iF^{\groupType,\theta}_{w^\groupType_0}$  
\hhline
A & $ \id $ & AI &    $n$ & $n$ & $\cyc(z)$  & 

$P_{\lambda}$
& $P_{\nu(n-1)} $ 
\gap
A & $ \fpf $ & AII &  $n$ & $n$ & $0$ & 
$P_{\lambda}$
& $P_{\nu(n-2)}$
\gap
A & $ \ast $ & AIII &   $\lceil \frac{n}{2}\rceil$ & $\lfloor \frac{n}{2}\rfloor$ & $0$ & 
$s_{\lambda} s_{\mu} $
& $P_{\nu(n-1)}$
\hhline
B & $\id$ & CI &   $n$ & $n$ & $\cyc(z)$  & 
$ P_{\lambda} P_{\mu}$
&  $P_{\nu(n)}P_{\nu(n-1)} $
\gap
B & $\fpf$ & CII &    $2\lceil \frac{n}{2}\rceil$ & $2\lfloor \frac{n}{2}\rfloor$ & $\left\lfloor \tfrac{1}{2}\ell_0(z)\right\rfloor $  & 
 
$2^{-a} S_\lambda$
& $2^{-a}S_{\delta(n)\ominus b} $
\hhline
C & $\id$ & BI & $n+1$ & $n$ &$\bcyc(z)$ &   
$S_\lambda$
& $ S_{\delta(n)}$
\gap
C & $\fpf$ & CII & $2\lceil \frac{n}{2}\rceil$ & $2\lfloor \frac{n}{2}\rfloor$ & $0$ & 
 
$ S_\lambda$
& $S_{\delta(n)\ominus b}$
\hhline   
D & $ \id$ & DI & $n$ & $n$ & $\dcyc(z)$ & 
$2^{-e(\zVex)} S_\lambda$
& $2^{-a}S_{\delta(n)\ominus b}$
\gap 
D & $ \diamond$ & DI & $n+1$ & $n-1$ & $ \dcyc_\diamond(z)$ & 
$2^{-e_\diamond(\zVex)} S_\lambda $
 & $2^{-c}S_{\delta(n)\ominus d}$
\gap
D & $ \fpf$ & DIII & $n$ & $n$ & $ 0$  & 
$ P_{\lambda} P_{\mu}$
& $2^{-a}S_{\delta(n-1)}$
\gap\hline
\end{tabular}
\end{center}
\caption{Data for Theorems~\ref{alt-prop}, \ref{vex-thm}, and \ref{alt-thm2}.
We fix $z,\zVex \in \I_\theta(\altX_n)$
where $z \in \Jfpf(\altD_n)$ if
$(\groupType,\theta)=(\Dtype,\fpf)$
and where $\zVex$ is $(\groupType,\theta)$-vexillary.
Columns 3, 4, 5 give $\symType$ and $p,q\in \NN$
such that $\gamma_+^{\groupType,\theta}(z)$ is a $(p,q)$-clan
and $\gamma_-^{\groupType,\theta}(z)$ is a $(q,p)$-clan in $\GammaX$.
 The values 
 in Column 6
 are as in \eqref{AB-eq} and \eqref{CD-eq},
while
  $\lambda$, $\mu$ are as in Theorem~\ref{vex-thm}.
Finally, 
$a= \lfloor \frac{n}{2}\rfloor$, $b= \lceil \frac{n}{2}\rceil$, $c= \lfloor \frac{n-1}{2}\rfloor$, $d= \lceil \frac{n+1}{2}\rceil$.
 }
\label{iS-fig}
\end{table}

 \begin{theorem}\label{alt-prop}
 Fix an admissible pair  $(\groupType,\theta) \in \{\Atype,\Btype,\Ctype,\Dtype\}\times \{\id, \ast,\diamond,\fpf\}$. Choose
 $z \in \I_\theta(\altX_n)$ such that $z \in \Jfpf(\altD_n)$ when
 $\groupType=\Dtype$ and $\theta=\fpf$,
and suppose $\gamma = \gamma^{\groupType,\theta}_\pm(z)$. 
Then
 \[
 \gamma \in \Gamma^{\symType}_n,
 \qquad 2^{N(z)} \widehat\fkS^{\groupType,\theta}_z =  {\widehat \fS}^{\symType}_{ \gamma},
 \qquand 2^{N(z)} \iF^{\groupType,\theta}_z =  {\iF}^{\symType}_{ \gamma}
 \]
 for the type $\symType \in \{ \AItype,\AIItype,\AIIItype,\BItype,\CItype,\CIItype,\DItype,\DIIItype\}$ and integer $N(z) \in \NN$  specified in Table~\ref{iS-fig}. 
 \end{theorem}
 
 Notice that $\groupType$ is not always consistent with the type $\symType$
 in this result,
 in the sense of \eqref{consistent-eq}.
 
 \begin{proof}
Checking that $ \gamma \in \Gamma^{\symType}_n$ is routine.
The clan $\gamma$ is \defn{alternating} in  the terminology of \cite[\S9.2]{M2025},
and \cite[Prop.~9.6]{M2025} asserts that $\cVX_\theta(z)$ is equal to
the set $\cABrion^\symType(\gamma)$
in Definition~\ref{clan-sch-def}.
Since $\fS^\Ctype_w = 2^{\ell_0(w)} \fS^\Btype_w$ \cite[Thm.~3]{billey-haiman},
it remains to check  for all $w \in \cVX_\theta(z)$ that
\[d^\symType_\gamma(w) =\begin{cases} 
N(z)-\ell_0(w) &\text{if $(\groupType,\theta,\symType)=(\Btype,\id,\CItype)$}
 \\
 N(z)-\ell_0(w) &\text{if $(\groupType,\theta,\symType)=(\Btype,\fpf,\CIItype)$}
 \\
 N(z)+\ell_0(w) &\text{if $(\groupType,\theta,\symType)=(\Ctype,\id,\BItype)$}
 \\
 N(z) &\text{otherwise}.
 \end{cases}
 \]
This is immediate from \cite[Table~4]{M2025} outside the case when $(\groupType,\theta,\symType)=(\Btype,\fpf,\CIItype)$.
In the excluded case, the relevant tables reduce the displayed equation to 
the identity $0 = \left\lfloor \tfrac{1}{2}\ell_0(z)\right\rfloor - \ell_0(w)$.
This holds for all $w \in \cV^{\Btype}_\fpf(z)$ by \cite[Cor.~7.11 and Prop.~7.13]{HM} (noting that the set $\mathcal{A}_k^{\mathsf{FPF}}(z)^{-1}$ in \cite{HM}
coincides with $\cV^{\Btype}_\fpf(z)$ if we take $k=0$ when $n$ is even and $k=1$ when $n$ is odd).
 \end{proof}
 
  \subsection{Vexillary formulas}
  
 Our main theorems about ${\widehat \fS}^{\symType}_{ \gamma}$ and $  {\iF}^{\symType}_{ \gamma}$ apply when $\gamma$ is
 a noncrossing clan. These translate to identities for 
 $\widehat\fkS^{\groupType,\theta}_z$ and $ \iF^{\groupType,\theta}_z $
 when $\gamma^{\groupType,\theta}_+(z)$ is noncrossing. This property turns out to
 have a simple characterization.

As in earlier sections, let $w' \in S_{2n}$
 denote the image of $w \in \altB_n$ under the inclusion induced by the 
order-preserving map $[\pm n] \to [2n]$.
A permutation in $S_n$ is \defn{vexillary} if it is $2143$-avoiding.
Define $w \in \altB_n$ to be \defn{vexillary}
if $w'\in S_{2n}$ is vexillary.
This notion of vexillarity for signed permutations
was previously considered in \cite{AndersonFulton}; it
can be characterized by
pattern avoidance conditions directly in terms of the one-line representation \cite[Prop.~3.1 and Rem.~3.2]{AndersonFulton}.

Under our conventions,
a vexillary element of $S_n$
does not always correspond to a vexillary signed permutation
via the isomorphism $S_n\cong \altA_n\subseteq \altB_n$.
For example, 
although  $21 \in S_2$ is vexillary,
the signed permutation  $w=21 \in \altB_2$ is not vexillary 
since $w' = 2143 \in S_4$.

\begin{proposition}\label{vex-prop}
Let $\groupType$, $\theta$, and $z$ be as in Theorem~\ref{alt-prop}. 
Assume that $\theta=\ast$ when $\groupType=\Atype$, and 
define $\tilde z$ as in \eqref{u-def}. Then $\gamma^{\groupType,\theta}_\pm(z)$ is noncrossing if and only if $\tilde z $ is vexillary.
Moreover, if $\groupType=\Dtype$ then 
$\gamma^{\groupType,\theta}_\pm(z)^\diamond$ is noncrossing if and only if $\tilde z^\diamond := t_0 \cdot \tilde z \cdot t_0$ is vexillary.
\end{proposition}

The type A cases with $\theta \in\{\id,\fpf\}$ are excluded here since 
the only noncrossing element of $\Gamma^\AItype_n$ is the index of the 
dense orbit, while
$\Gamma^\AIItype_n$ has no noncrossing elements if $n>0$.

\begin{proof}
Let $v =z$ and $m=n$ in type A and set $v= (\tilde z)' $  and $m=2n$ otherwise, so   $v \in S_m$. 
Write $w_0 \in S_m$ for the longest element.
Then $\gamma^{\groupType,\theta}_\pm(z)$ is noncrossing precisely
when $w_0 v $ is an involution whose 2-cycles give
a noncrossing matching of its support.
This holds
if and only if $w_0 v$ is $3412$-avoiding, and multiplication by $w_0$
interchanges such permutations with vexillary elements.

For the second equivalence, suppose $\groupType=\Dtype$ and let $r=(t_0)' = (n,n+1) \in S_{2n}$. Then
the involution whose two-cycles give the matching of $\gamma_\pm^{\Dtype,\theta}(z)^\diamond$ is
$
r(w_0v)r=w_0\cdot rvr = w_0(\tilde z ^\diamond)'
$
since $r$ commutes with $w_0$. Thus, by the argument in the preceding paragraph,
$\gamma_\pm^{\Dtype,\theta}(z)^\diamond$
is noncrossing if and only if $ w_0(\tilde z ^\diamond)'$ is 3412-avoiding, which occurs precisely when  $(\tilde z ^\diamond)' \in S_{2n}$ is vexillary.
\end{proof}
 
 The previous result suggests the following as a natural definition.
 
 \begin{definition}\label{vex-def}
 Fix an admissible pair  $(\groupType,\theta) \in \{\Atype,\Btype,\Ctype,\Dtype\}\times \{\id, \ast,\diamond,\fpf\}$. We define an element
 $z \in \I_\theta(\altX_n)$ to be \defn{$(\groupType,\theta)$-vexillary} if the following conditions hold:
 \bei
 \item[(a)] when $\groupType \in \{\Atype,\Btype,\Ctype\}$,
 the element $z \in \altX_n $ is vexillary;

  \item[(b)] when $\groupType=\Dtype$, either $\tilde z$ or $\tilde z^\diamond $ is vexillary, with $\tilde z$ as in \eqref{u-def};
  
    \item[(c)] when $\groupType=\Dtype$ and $\theta=\fpf$, it holds that $z \in \Jfpf(\altD_n)$.
   
  \eei
 \end{definition}

  \begin{table}
\begin{center}
\def\hhline{\\ & &&  \\ [-8pt]\hline && & \\ [-8pt]}
\def\gap{\\[-8pt]&&&\\}
\begin{tabular}{| l | l | l | l |}
\hline&&& \\[-8pt]
Type $\groupType$ & Symbol $\theta$ & 
$\# \bigl\{ (\groupType,\theta)\text{-vexillary }z \in \I_\theta(\altX_n)\bigr\}$ for $n=1,2,3,\dots$ &OEIS
\hhline
A & $ \id $ & 1, 2, 4, 9, 21, 51, 127, 323, 835, 2188, \dots  & \href{https://oeis.org/A001006}{A001006}
\gap
A & $ \fpf $ & 0, 1, 0, 2, 0, 6, 0, 23, 0, 103, \dots & \href{https://oeis.org/A005802}{A005802} (even $n$)
\gap
A & $ \ast $ & 1, 2, 4, 9, 21, 51, 127, 323, 835, 2188, \dots  & \href{https://oeis.org/A001006}{A001006}
\hhline
B/C & $\id$ & 2, 5, 13, 35, 96, 267, 750, 2123, 6046, 17303, \dots  & \href{https://oeis.org/A005773}{A005773}
\gap
B/C & $\fpf$ & 1, 2, 4, 9, 21, 51, 127, 323, 835, 2188, \dots & \href{https://oeis.org/A001006}{A001006}
 
\hhline   
D & $ \id$ & 1, 4, 7, 25, 55, 186, 447, 1464, 3691, 11860, \dots & $\text{---}$
\gap 
D & $ \diamond$ & 1, 2, 9, 19, 67, 156, 519, 1282, 4155, 10654, \dots & $\text{---}$ 
\gap
D & $ \fpf$ & 1, 1, 5, 2, 18, 5, 65, 14, 238, 42, \dots  & \href{https://oeis.org/A000108}{A000108} (even $n$) \\ &&& \href{https://oeis.org/A051944}{A051944} (odd $n$)
\gap\hline
\end{tabular}
\end{center}
\caption{Counts of the $(\groupType,\theta)$-vexillary elements in  $\I_\theta(\altX_n)$. 
We did not find existing sequences in the OEIS
to match the rows for $(\Dtype,\id)$ and $(\Dtype,\diamond)$, but these have exact formulas.
Let $ E_n = \sum_{m\in 2\NN} C(m,n)$ and $ O_n = \sum_{m \in 1 + 2\NN} C(m,n)$ 
and $T_n = E_n+O_n$ where $C(m,n) = \binom{n}{m} \binom{n-m}{\lfloor (n-m)/2\rfloor}$. Then $T_n$ gives row $(\Btype/\Ctype,\id)$
while $2E_n - T_{n-1}$ and $2O_n-T_{n-1}$ give rows $(\Dtype,\id)$
and 
$(\Dtype,\diamond)$.
 }
\label{vex-counts-fig}
\end{table}

  Table~\ref{vex-counts-fig} provides counts of the elements 
 in $\I_\theta(\altX_n)$ that are $(\groupType,\theta)$-vexillary.
 There are simple formulas for $\iF^{\groupType,\theta}_z$ 
when $z $ is one of these elements.
These follow from
results in \cite{HMP4,HMP5} when $\groupType=\Atype$ and $\theta \in \{\id,\fpf\}$, and by
  composing Theorems~\ref{cR-cor} and \ref{alt-prop}
in the other cases.
 We introduce some notation below to express
 these formulas directly in terms of $z$.
 In the examples provided,
 recall from \eqref{longest-eq} that  $w^\groupType_0 \in \altX_n$ denotes the unique longest element.
 
 First
 when $z \in \I(S_n)$, let 
 $
 \part_\id^\Atype(z) $
 and
 $
 \part_\fpf^\Atype(z)$
 be the transposes of the partitions that respectively sort
 the sequences $(a_1,a_2,\dots,a_n)$ and $(b_1,b_2,\dots,b_n)$, where
  for each $i \in [n]$ we define
 \[
 a_i = \# \{ j \in [n] : z(i)> j\leq i < z(j)\}
 \quand 
 b_i = \# \{ j \in [n] : z(i)>j < i < z(j)\}.
 \]
When $z \in \I_\ast(S_n)$, 
set $R = \{i \in [n] :  z(i)>n+1- i\}$ and 
write
\[\{i \in [n] :  z(i) = n+1-i\} = \{t_1<t_2<\dots<t_k\}.\]
Then define 
$ P = R \sqcup\{t_1,t_3,t_5,\dots\}
$
and
$
Q= R \sqcup \{t_2,t_4,t_6,\dots\}
$,
and set 
\be
\part_\ast^{\Atype,+}(z) = \lambda_P^n\qquand
\part_\ast^{\Atype,-}(z) = \lambda_Q^n,
\ee
 where $\lambda_I^n$ is defined as in \eqref{lambda-eq}.
 \begin{example}
Suppose $z=w^\Atype_0 = n\cdots 321 \in S_n$ with $n=2k \in 2\NN$. Then  
\[ \ba (a_1,a_2,\dots,a_n) &= (1,2,3,\dots,k-1,k,k-1,\dots,3,2,1,0),
\\
(b_1,b_2,\dots,b_n)&= (0,1,2,3,\dots,k-1,k-1,\dots,3,2,1,0),
\ea
\]
so  $ \part_\id^\Atype(w^\Atype_0) = (n-1,n-3,\dots,5,3,1)$ and $ \part_\fpf^\Atype(w^\Atype_0) = (n-2,n-4,\dots, 6,4,2)$.
In this case 
\[ 
R = \varnothing\qquand \{i \in [n] :  z(i) = n+1-i\} =[n]
\]
so $P=\{1,3,5,\dots,n-1\}$ and $Q = \{2,4,6,\dots,n\}$,
giving
$
 \part_\ast^{\Atype,+}(w^\Atype_0) =\delta(k)
$
and
$
  \part_\ast^{\Atype,-}(w^\Atype_0) =\delta(k-1).
 $
 \end{example}
 
 Now suppose $z \in \I(\altB_n)$ has $\ell_0(z) =k$.
 Let $s(z) = (s_1\geq s_2 \geq \dots \geq s_k)$
 be the sequence that has 
 two copies of each $i \in [n]$ with $z(i)<-i$
 and one copy of each $i \in [n]$ with $z(i)=-i$.
 Let 
 \be
 \ba O(z) &= \{s_1,s_3,s_5,\dots\},\\
 E(z) &=\{s_2,s_4,s_6,\dots\},
 \ea
 \qquand 
 \ba O^c(z) &= [n]\setminus O(z),
\\
 E^c(z) &= [n]\setminus E(z).
 \ea
 \ee
 We regard the sets $O(z)$ and $E(z)$ as strict partitions to define 
 \be \part_\id^{\Btype,+}(z) = O(z)
 \qquand 
 \part_\id^{\Btype,-}(z) = E(z).
 \ee
  Also, when $z \in \Ifpf(\altD_n)$, 
 write $\tilde z = (t_0)^nz$ as above and then
 set 
 \be \part_\fpf^{\Dtype,+}(z) = O(\tilde z)-1
 \qquand 
 \part_\fpf^{\Dtype,-}(z) = E(\tilde z) - 1.
 \ee
 
 \begin{example}
For  $w^\Btype_0 = \bar1 \bar 2 \bar3 \cdots \bar n \in \I(\altB_n)$ we have $s(w^\Btype_0) = (n , \dots , 3 ,2 ,1)$ so 
\[\ba \part_\id^{\Btype,+}(w^\Btype_0) &= (n,n-2,n-4,\dots)=\nu(n)
 ,\\ 
 \part_\id^{\Btype,-}(w^\Btype_0) &= (n-1,n-3,n-5,\dots)=\nu(n-1).
 \ea
 \]
 \end{example}

 \begin{example}\label{dfpf-ex}
Suppose $v_0^{\Dtype} \in \Jfpf(\altD_n)$ is the element
 \be v_0^{\Dtype} = 
 \begin{cases} \bar 2\hs \bar 1\hs \bar4\hs \bar3\hs \bar6\hs \bar5 \cdots \overline{n} \hs \overline{n-1}&\text{when $n\equiv 0 \modu 4)$}
\\
2\hs 1\hs \bar4\hs \bar3\hs \bar6\hs \bar5 \cdots \overline{n} \hs \overline{n-1}&\text{when $n\equiv 2 \modu 4)$}
\\
\bar 2\hs 1\hs \bar4\hs \bar3\hs \bar6\hs \bar5 \cdots \overline{n-1} \hs \overline{n-2}\hs \overline{n}& \text{when $n>1$ is odd} \\
1 &\text{when }n=1.
 \end{cases}
 \ee
  Then $s(\tilde v^\Dtype_0)$ is $ (n-1,n-1,\dots,3,3,1,1)$ when $n\equiv 0 \modu 4)$,
  the same sequence with the last two entries omitted if $n\equiv 2\modu 4)$, or $(n,n-2,n-2,\dots,3,3,1,1)$ when $n$ is odd.
Thus 
\[\part_\fpf^{\Dtype,\pm}(v_0^{\Dtype} ) =\nu(n-2)\quad\text{if $n\in2\NN$}  \qquand 
 \part_\fpf^{\Dtype,\pm}(v_0^{\Dtype} ) =\nu(n-2\pm 1)\quad\text{if $n\notin 2\NN$.}\]
 Note when $n\equiv 2 \modu 4)$ that although the signed permutation
 $v_0^{\Dtype}=\tilde v_0^{\Dtype}$ is not vexillary, the element 
  $v_0^{\Dtype}$ is  $(\Dtype,\fpf)$-vexillary
  since  $(v_0^{\Dtype})^\diamond=\bar2\hs \bar1\hs \bar4\hs \bar3\hs \bar6\hs \bar5 \cdots \overline{n} \hs \overline{n-1}$ is vexillary.
 \end{example}

Assuming $z \in \I(\altB_n)$, we define 
\be
\part_\id^\Ctype(z) = \lambda^{2n+1}_I 
\qquand
\part_\fpf^\Btype(z)=\part_\fpf^\Ctype(z) = \lambda^{2n}_J
\ee
where if $\ell_0(z)$ is even
then
\[
 \ba I &= \bigl(n+1 - O(z) \bigr) \sqcup \bigl(n+1+  E^c(z)\bigr) \sqcup \{n+1\},
 \\
  J &=
  \bigl(n+1 - E(z) \bigr) \sqcup \bigl(n+O^c(z)\bigr),
 \ea\]
and if $\ell_0(z)$ is odd then
\[
 \ba I &= \bigl(n+1 - O(z) \bigr) \sqcup \bigl(n+1+  E^c(z)\bigr),
 \\
  J &=
 \bigl(n+1 - O(z) \bigr) \sqcup \bigl(n+  E^c(z)\bigr)  .
 \ea
\]
Recall that  when $\lambda $ is a strict partition and 
$a \in \NN$, we write $\lambda\ominus a$
for the partition formed from $\lambda$ by removing $a$ from its set of nonzero parts. If $a$ is not a nonzero part of $\lambda$ then $\lambda\ominus a=\lambda$.

 \begin{example}
 If $z = w^\Btype_0$ then $I= \{1,3,5,\dots,2n+1\}$  
so $\part_\id^\Ctype(w^\Btype_0) = \delta(n)$, but 
\[
J = \begin{cases}
\{2,4,6,\dots,n\} \sqcup\{n+1,n+3,\dots,2n-1\}&\text{if $n$ is even}\\ 
\{1,3,5,\dots,n\}\sqcup\{n+1,n+3,\dots,2n\}&\text{if $n$ is odd} 
\end{cases}
\]
so we have $\part_\fpf^\Btype(w^\Btype_0)=\part_\fpf^\Ctype(w^\Btype_0) = 
(n,n-1,\dots,\lceil\frac{n}{2}\rceil+1,\lceil\frac{n}{2}\rceil-1,\dots,2,1)^\top=
(\delta(n)\ominus \lceil\frac{n}{2}\rceil)^\top
$.
 \end{example}

Finally, suppose $y \in \I(\altD_n)$ is $(\Dtype,\id)$-vexillary and  $z \in \I_\diamond(\altD_n)$
is $(\Dtype,\diamond)$-vexillary. Let
\be\label{sf-eq}
y^\sharp = \begin{cases} y &\text{if $y \in \altD_n$ is vexillary} \\
y^\diamond&\text{otherwise}
\end{cases}
\qquand
z^\flat = \begin{cases} t_0z &\text{if $t_0z \in \altB_n$ is vexillary} \\
zt_0&\text{otherwise}.
\end{cases}
\ee
We now define
  \be
    \qquad
  e(y) = \tfrac{1}{2}\ell_0(y^\sharp),
  \qquad
  e_\diamond(z) =  \tfrac{1}{2}(\ell_0(z^\flat) - 1),
  \qquad
  \part_\id^\Dtype(y) =\lambda^{2n}_K,
  \qquad
  \part_\diamond^\Dtype(z) =\lambda^{2n}_L,
  \ee for the sets
$  K = \bigl(n+1 - E(y^\sharp) \bigr) \sqcup \bigl(n+  O^c(y^\sharp)\bigr) 
$ and $
  L =   \bigl(n+1 - O(z^\flat) \bigr) \sqcup \bigl(n+ E^c(z^\flat)\bigr) .
$

 \begin{example}\label{sharp-flat-ex}
 If $n$ is even then  $y=\bar 2\hs \bar1\hs \bar4\hs \bar3\hs \bar6\hs \bar5 \cdots \overline{n} \hs \overline{n-1} \in \I(\altD_n)$ has 
 \[O(y)=E(y)= \{n-1,n-3,\dots,3,1\}\quand K =\{2,4,\dots,n\}\sqcup \{n+2,n+4,\dots,2n\}, \]
so $e(y) = \frac{n}{2}$ and $\part_\id^\Dtype(y) = \delta(n-1)$. If $n$ is odd 
  then  $z=\bar 2\hs 1\hs \bar4\hs \bar3\hs \bar6\hs \bar5 \cdots \overline{n-1} \hs \overline{n-2}\hs\overline{n} \in \I_\diamond(\altD_n)$ has 
   \[
   \ba O(t_0z)&=\{n,n-2,\dots,3,1\},
   \\
    E(t_0z)&= \{n-2,n-4,\dots,3,1\},
    \\
     L &=\{1,3,5,\dots,n\}\sqcup \{n+2,n+4,\dots,2n-1,2n\}, 
     \ea\]
     so $e_\diamond(z) = \frac{n-1}{2}$ and $\part_\diamond^\Dtype(z)=\delta(n-1)$.
 One can similarly check for $w^\Dtype_0 \in \altD_n$ (for any $n$) that 
 \[
\ba
 e(w^\Dtype_0) &=\lfloor \tfrac{n}{2}\rfloor
 \\
  e_\diamond(w^\Dtype_0) &= \lfloor\tfrac{n-1}{2}\rfloor
  \ea
 \qquand
 \ba
 \part^\Dtype_\id(w^\Dtype_0)& = (\delta(n)\ominus \lceil \tfrac{n}{2}\rceil)^\top
\\
 \part^\Dtype_\diamond(w^\Dtype_0) &= (\delta(n)\ominus \lceil \tfrac{n+1}{2}\rceil)^\top.
 \ea\]
 \end{example}
  
 \begin{theorem}\label{vex-thm}
  Fix an admissible pair  $(\groupType,\theta)$ and suppose $\zVex \in \I_\theta(\altX_n)$ is $(\groupType,\theta)$-vexillary.
  Let  
\[ \lambda = \part_\theta^{\groupType,+}(\zVex)\quand
\mu = \part_\theta^{\groupType,-}(\zVex)
\qquad\text{if $(\groupType,\theta)\in\{(\Atype,\ast), (\Btype,\id),(\Dtype,\fpf)\}$},\]
and set $\lambda = \part_\theta^\groupType(\zVex)$ in all other types.
Then  $ \iF^{\groupType,\theta}_{\zVex} $ has the formula given in Table~\ref{iS-fig}.
\end{theorem}
 
 \begin{proof}
The formulas for $\groupType= \Atype$
and $\theta \in \{\id,\fpf\}$ follow from \cite[Thms.~1.13 and 1.15]{HMP4} and \cite[Thm.~1.4 and Cor.~7.9]{HMP5}.
The formulas in most of the remaining cases follow by
combining Theorems~\ref{cR-cor} and \ref{alt-prop},
using Proposition~\ref{vex-prop} and the identity
$S_{\lambda} = S_{\lambda^\top}$ noted before Theorem~\ref{thm:symmetric-case}.

In   more detail, let $ \gamma=\gamma^{\groupType,\theta}_\pm(\zVex)$. In the remaining cases when $\groupType\neq \Dtype$,
the clan $ \gamma$ is noncrossing and 
 the partitions associated to $\zVex$ in this theorem (or their transposes) match the ones associated by  Theorem~\ref{cR-cor} to $ \gamma$.
 Multiplying $2^{N(\zVex)}$ with
the scalar factors in the seventh column of Table~\ref{iS-fig} produces the relevant scalar factors in Table~\ref{enum-fig}. Indeed, 
if $y\in\altB_n$ is a vexillary involution then $y$ has no positive 2-cycles,
so $
\cyc(y)=\ell_0(y)
=|O(y)|+|E(y)|$ and $ \bcyc(y)=0$,
and if $y$ is also fixed-point-free then $\ell_0(y)=n$.
 
When $\groupType=\Dtype$,
either $\tilde z$ or $\tilde z^\diamond$
is vexillary, where $\tilde z$ is defined from $z=\zVex$ by \eqref{u-def}. If $\theta \in \{\id, \diamond\}$ then Proposition~\ref{diamond-inv-prop} lets
us replace $\zVex$ by $\zVex^\diamond$
in the latter case without changing the associated symmetric function, and
then we may apply the argument in the preceding paragraph.
The two cases in the definitions of $y^\sharp $ and $z^\flat$ in \eqref{sf-eq} correspond exactly to this interchange.

Finally, when $(\groupType,\theta)=(\Dtype,\fpf)\), Proposition~\ref{vex-prop} shows that $\gamma$ or $\gamma^\diamond$ is noncrossing. We may therefore invoke Theorems~\ref{DIII-thm} and \ref{alt-prop} to get the desired formula, as $N(\zVex)=0$ in this case. \end{proof}
 
 \subsection{Long element formulas}
 
 Simple formulas for $\iF^{\Atype}_{w^\Atype_0}$,
 $\iF^{\Atype,\fpf}_{w^\Atype_0}$, and $\iF^{\Ctype}_{w^\Ctype_0}$ are known from \cite{HMP4,HMP5,MP2019}.
 We can extend such identities to all classical types.
   Recall the definitions of $\delta(n) $ and $\nu(n)$ from \eqref{delta-tau-eq}.

 \begin{theorem}\label{alt-thm2}
  For each admissible pair  $(\groupType,\theta) \in \{\Atype,\Btype,\Ctype,\Dtype\}\times \{\id, \ast,\diamond,\fpf\}$,
  the symmetric function
  $\iF^{\groupType,\theta}_{z} $ 
  for the longest element $z = w^\groupType_0 \in \altX_n$
   has the formula in Table~\ref{iS-fig}.

 \end{theorem}

  \begin{proof}
  When $(\groupType,\theta)\neq (\Dtype,\fpf)$
  the longest element $w^\groupType_0 \in \I_\theta(\altX_n)$ is $(\groupType,\theta)$-vexillary
  and the desired formulas are special cases of Theorem~\ref{vex-thm}. The examples preceding that theorem compute the relevant partitions.
  From this explanation, one expects the 
   value listed for $(\groupType,\theta)=(\Atype,\ast)$ to be a product of Schur functions. Using \eqref{yzyzyz-eq} and \eqref{yzyzyz-eq2}, however, one can check that this value also coincides with the single Schur $P$-function listed for $(\groupType,\theta)=(\Atype,\id)$.

The case  $(\groupType,\theta)=(\Dtype,\fpf)$
requires a separate argument since if $n\geq 2$ then $w^\Dtype_0 \notin \Jfpf(\altD_n)$ is not $(\Dtype,\fpf)$-vexillary.
Instead, we show that 
$\iF^{\Dtype,\fpf}_{w^\Dtype_0}$ is a multiple of $\sum_{\gamma \in \C^{\DIIItype}_n} {\iF}^{\DIIItype}_\gamma$ from Theorem~\ref{closed-thm}. 
The constructions in \cite[\S7.2]{M2025}
assign a certain \defn{shape}
to each  $v \in \cVfpf^\Dtype(w^\Dtype_0)$, which consists of a 
symmetric perfect matching $\sh(v)$ on the set $[\pm n]$. 
By \cite[Thm.~8.36]{M2025} and \eqref{d-fn-eq},
for each matchless clan $\gamma \in  \C^{\DIIItype}_n$ one has
${\widehat \fS}^{\DIIItype}_\gamma = \sum_{v} \fS^\Dtype_{v^{-1}}$
where the sum is over all $v \in\cVfpf^\Dtype(w^\Dtype_0)$ whose shapes are \defn{$\gamma$-aligned} in the sense of having no nontrivial blocks that are subsets of $I_+(\gamma)$ or $I_-(\gamma)$.

When $v \in \cVfpf^\Dtype(w^\Dtype_0)$ is fixed, it is straightforward to see from the definitions in \cite[\S7.2]{M2025} 
that the number of clans $\gamma \in  \C^{\DIIItype}_n$ for which $\sh(v)$ is $\gamma$-aligned is exactly $2^{\lfloor n/2 \rfloor}$. Thus 
\be\label{closed-sum}\textstyle 
 \sum_{\gamma \in \C^{\DIIItype}_n} {\widehat \fS}^{\DIIItype}_\gamma = 2^{\lfloor n/2 \rfloor} \sum_{v \in \cVfpf^\Dtype(w^\Dtype_0)} \fS^\Dtype_{v^{-1}} = 2^{\lfloor n/2 \rfloor} {\widehat \fS}^{\Dtype,\fpf}_{w^\Dtype_0}.\ee
Setting $\bfx=0$ gives 
 ${\iF}^{\Dtype,\fpf}_{w^\Dtype_0} = 2^{-\lfloor n/2 \rfloor}\sum_{\gamma \in \C^{\DIIItype}_n} {\iF}^{\DIIItype}_\gamma=2^{-\lfloor n/2 \rfloor}S_{\delta(n-1)}$ by Theorem~\ref{closed-thm}.
 \end{proof}
 
 \begin{remark}
 The identity \eqref{closed-sum} can be generalized.
 Fix $\symType$ 
 and let $\groupType\in\{\Atype,\Btype,\Ctype,\Dtype\}$ be the type of the corresponding group.
 Then \cite[Table~2]{M2025} identifies a certain \defn{Richardson--Springer map} $\psi^G_K : \Gamma^\symType\to W^{\groupType}_n$.
Assume $z$ is in the image of $\psi^G_K$
and let $\Gamma^\symType(z) = \{\gamma \in \Gamma^\symType :\psi^G_K (\gamma)=z\}$ be its preimage.  In types AI and AII we have 
$\Gamma^\symType(z)= \{\gamma\}$ for $\gamma$ as in \eqref{involutive-eq},
along with
\be
{\widehat \fS}^{\AItype}_{\gamma}=
2^{\cyc(z)}{\widehat \fS}^{\Atype}_{z}
\qquand
{\widehat \fS}^{\AIItype}_{\gamma}=
{\widehat \fS}^{\Atype,\fpf}_{z} .
\ee
In the remaining types, 
let $m=\frac{|p-q|}{2}$ and set $y = \psi^G_K(\gammaDense) \in W^{\groupType}_n$  (cf.~\cite[Table~3]{M2025}). 
Then
\be\label{con-eq}
\textstyle
 \sum_{\gamma \in \Gamma^\symType(z)} {\widehat \fS}^\symType_{\gamma}
 =
 2^{c^\symType_z}\cdot {\widehat \fS}^{\groupType,\theta}_{y,z}
\ee
where $\theta \in \{\id,\ast,\diamond\}$ and $c^\symType_z \in \NN$ are given by
\[
\theta = \begin{cases} 
\ast &\text{if }\symType=\AIIItype \\
\diamond &\text{if }\symType=\DItype\text{ and $m$ is odd} \\
\diamond &\text{if }\symType=\DIIItype\text{ and $n$ is odd} \\
\id &\text{otherwise}
\end{cases}
\qquand
c^\symType_z= \begin{cases} 
\tfrac{\mathrm{twist}(z)}{2} -m &\text{if }\symType=\AIIItype \\[-12pt]\\
K(z)-m+\tfrac{1}{2} &\text{if }\symType=\BItype \\[-12pt]\\
K(z) &\text{if }\symType=\CItype \\[-12pt]\\
\tfrac{ \neg(z) - m}{2} &\text{if }\symType=\CIItype \\[-12pt]\\
K\bigl(\varepsilon_m z\bigr)-m &\text{if }\symType=\DItype \\[-12pt]\\
\left\lfloor \tfrac{1}{2}\neg\bigl(\varepsilon_n z\bigr)\right\rfloor &\text{if }\symType=\DIIItype,
\end{cases}
\]
with 
$\mathrm{twist}(v) = \#\{i \in [n] : v(i) =n+1-i \}$,
$K(v) = \#\{ i \in [n] : -i\leq v(i)<i\}$, and
$\varepsilon_m = (t_0)^m$.
One can prove \eqref{con-eq} using the main results in \cite{M2025}
by an argument similar to the derivation of \eqref{closed-sum}. 
Specifically, it suffices to show that for each $v \in \cV^\groupType_\theta(y,z)$
one has 
\be
\#\bigl\{ \gamma \in \Gamma^\symType(z) : \sh^\symType(v)\text{ is $\gamma$-aligned}\bigr\}\cdot 2^{d^\symType_z(v)} = 2^{c^\symType_z}
\ee
for the shape operators $\sh^\symType$ and maps $d^\symType_z$ specified in \cite[\S5-\S7 and Table~4]{M2025}.
As the case analysis is straightforward but fairly involved, 
we will not present the relevant
details here. 
 \end{remark}

We mention a few other identities
which do not fit in Table~\ref{iS-fig}.
Define $v_0^{\Btype} \in \Ifpf(\altB_n)$ by
\be\label{vB0-eq}
v_0^{\Btype} :=  \begin{cases} \bar 2\hs \bar 1\hs \bar4\hs \bar3\hs \bar6\hs \bar5 \cdots \overline{n} \hs\hs \overline{n-1}&\text{when $n$ is even}\\[-12pt]
\\
\bar 2\hs \bar1\hs \bar4\hs \bar3\hs \bar6\hs \bar5 \cdots \overline{n-1} \hs \overline{n-2}\hs \overline{n}& \text{when $n$ is odd}.
 \end{cases}
 \ee

\begin{corollary}\label{PPS-cor}
If $z \in \I(\altB_n)$ has $\neg(z)\leq 1$ then $2^{-\lceil \ell_0(z)/2\rceil}\iF^{\Ctype}_{z}=\iF^{\Btype}_{z}.$ Consequently
\[
2^{-b} S_{\delta(n) \ominus a}
 = \begin{cases} 
 P_{\nu(n-1)}^2& \text{if $n$ is even} \\
 P_{\nu(n)}P_{\nu(n-2)}& \text{if $n$ is odd} 
 \end{cases} 
 \quand
 2^{-a} S_{\delta(n) \ominus b}
 = \begin{cases} 
 P_{\nu(n)}P_{\nu(n-2)}& \text{if $n$ is even} \\
  P_{\nu(n-1)}^2 & \text{if $n$ is odd} 
 \end{cases} 
 \]
 for $a=\lfloor n/2\rfloor$ and $b=\lceil n/2\rceil$.
\end{corollary}

The symmetric function identities recover special cases of 
\cite[\S{III.8}, Ex.~10(b)]{Macdonald}.
\begin{proof}
The first claim holds by \cite[Cors.~5.9 and 5.10]{HM}.
For the remaining identities, use Theorem~\ref{vex-thm} to evaluate both sides of 
$2^{-\lceil \ell_0(z)/2\rceil}\iF^{\Ctype}_{z}=\iF^{\Btype}_{z}$
for $z=v^\Btype_0\in\altB_n$ and $z= 1\times v^\Btype_0\in\altB_{n+1}$.
\end{proof}
 
\begin{corollary}\label{v-cor} 
The following identities hold:
\bei
\item[(a)] $\iF^{\Btype}_{v^\Btype_0}
=2^{-b}S_{\delta(n)\ominus a}$
and
$
\iF^{\Ctype}_{v^\Btype_0} = S_{\delta(n)\ominus a}$ for  $a = \lfloor \frac{n}{2}\rfloor$ and  $b = \lceil \frac{n}{2}\rceil$.

\item[(b)] $ \iF^{\Btype,\fpf}_{v^\Btype_0}=   2^{-a}S_{\delta(n-1)}$
and 
$  \iF^{\Ctype,\fpf}_{v^\Btype_0} = S_{\delta(n-1)}$ for  $a = \lfloor \frac{n}{2}\rfloor$.

\item[(c)] 
$\iF^{\Dtype}_{v^\Dtype_0} = 2^{-n/2} S_{\delta(n-1)}$
when $n$ is even 
and 
$\iF^{\Dtype,\diamond}_{v^\Dtype_0} = 2^{-(n-1)/2} S_{\delta(n-1)}$ when $n$ is odd.

\item[(d)] 
$\iF^{\Dtype,\fpf}_{v^\Dtype_0}=2^{-c} S_{\delta(n-1)\ominus e}$ for $c = \lfloor\frac{n-1}{2}\rfloor$ and $e= \lceil \frac{n-1}{2}\rceil$.

\eei
\end{corollary}

\begin{proof}
Let  $a = \lfloor \frac{n}{2}\rfloor$ and $v=v^\Btype_0$.
If $n$ is even then 
$ O(v) =E(v) = \{n-1,n-3,\dots,3,1\},$
so $I = \{2,4,6,\dots,n\} \sqcup\{ n+1,n+3,n+5,\dots,2n+1\}$
and $J = \{2,4,6,\dots,2n\}$. In this case 
\[
\lambda^{2n+1}_I = (n-1,n-2,n-3,\dots,\tfrac{n}{2}, \tfrac{n}{2},\dots,3,2,1)= (\delta(n)\ominus \tfrac{n}{2})^\top
\quand \lambda^{2n}_J = \delta(n-1).
\]
If $n$ is odd then 
$O(v) =\{n,n-2,\dots,3,1\}$ and $ E(v) = \{n-2,n-4,\dots,3,1\},$
so $I = \{1,3,5,\dots,n\} \sqcup\{ n+3,n+5,\dots,2n\}\sqcup\{2n+1\}$
and $J = \{1,3,5,\dots,2n-1\}\sqcup\{2n\}$. In this case 
\[
\lambda^{2n+1}_I = \delta(n)\ominus \lfloor\tfrac{n}{2}\rfloor
\quand \lambda^{2n}_J = \delta(n-1).
\]
Theorem~\ref{vex-thm} therefore gives
$
\iF^{\Ctype,\id}_{v} = S_{\delta(n)\ominus a}
$
and
$ 2^{a}\iF^{\Btype,\fpf}_{v}=  \iF^{\Ctype,\fpf}_{v} = S_{\delta(n-1)}$.
The identity $2^{\lceil n/2\rceil}   \iF^{\Btype}_{v} =
\iF^{\Ctype}_{v}$ holds by Corollary~\ref{PPS-cor}, so we have verified 
all  formulas in parts (a) and (b).

Part (c) follows from Example~\ref{sharp-flat-ex} and Theorem~\ref{vex-thm},
combined with Proposition~\ref{diamond-inv-prop} when $n\equiv 2 \modu 4)$.
Part (d) follows by combining Example~\ref{dfpf-ex}, Theorem~\ref{vex-thm},
and Corollary~\ref{PPS-cor}.
\end{proof}

\subsection{Counting involution words}\label{invword-sect}

Continue to assume that $(\groupType,\theta)\in \{\Atype,\Btype,\Ctype,\Dtype\}\times \{\id, \ast,\diamond,\fpf\}$ is an admissible pair.
Finally, we derive some tableau formulas for the sizes of the sets of
\defn{(fpf)-involution words} 
\be\textstyle\iR^{\groupType}_\theta(z) := \bigsqcup_{w \in \cVX_\theta(z)} \cR^\groupType(w^{-1})\quad\text{for $z \in \I_\theta(\altX_n)$.}
\ee
When $\theta=\id$ we just write $\iR^{\groupType}(z)$ for this set. 
If $\deg = \deg {\iF}^{\groupType,\theta}_{z} =\ell(a)$ for any $a \in \iR^{\groupType}_\theta(z)$, then 
\be\label{sqf-eq3}
  \sqf({\iF}^{\Atype,\theta}_{z})=|\iR^{\Atype}_\theta(z)|
\quand 
 \sqf({\iF}^{\Ctype,\theta}_{z})= 2^{\deg} |\iR^{\Ctype}_\theta(z)|  
\ee
by Lemma~\ref{sqf-lem0}, which also implies that 
 in types B and D one has 
\be\label{bd-sqf-inv-stan-eq}
\textstyle
 \sqf({\iF}^{\Btype,\theta}_{z})= \sum_{a \in \iR^{\Btype}_\theta(z)} 2^{\deg-\ell_0(a)} 
\quand 
\sqf({\iF}^{\Dtype,\theta}_{z})
=
 \sum_{a \in \iR^{\Dtype}_\theta(z)} 2^{\deg-o(a)} .\ee

\begin{corollary}
Suppose $z \in \I_\theta(\altX_n)$ is $(\groupType,\theta)$-vexillary for an admissible pair $(\groupType,\theta)$.
\bei
\item[(a)] If $\groupType=\Atype$ and $\theta \in\{\id,\fpf\}$ then $|\iR_\theta^\Atype(z)| = 2^{|\lambda|-\ell(\lambda)}g^\lambda$ for $\lambda = \part_\theta^{\Atype}(z)$.

\item[(b)] If $\groupType=\Atype$ and $\theta = \ast$ then $|\iR_\ast^\Atype(z)| = f^{(\lambda,\mu)}$ for $\lambda = \part_\ast^{\Atype,+}(z)$ and $\mu = \part_\ast^{\Atype,-}(z)$.

\item[(c)] If $\groupType \in \{\Btype,\Ctype\}$ then $|\iR_\theta^\Btype(z)|=|\iR_\theta^\Ctype(z)|=f^\lambda$ for $\lambda = \part_\theta^{\Ctype}(z)$.

\eei
\end{corollary}

\begin{proof}
This is immediate from Theorem~\ref{vex-thm}
and \eqref{sqf-eq3} given \eqref{sqf-eq0}.
\end{proof}

The following result confirms two previously conjectural identities \cite[Conjs.~7.14 and 7.15]{HM}.

\begin{corollary}\label{size-cor}
Let $w^\Atype_0=n\cdots 321 \in S_n$ and $w^\Btype_0 = \bar 1\bar 2\bar 3\cdots \bar n \in \altB_n$,
and define $v_0^\Btype \in \altB_n$ as in \eqref{vB0-eq}.
Then the sizes of $\iR^{\groupType}_\theta(z)$ have the following formulas in types A and B:
\bei
\item[(a)] 
$
|\iR^{\Atype}(w^\Atype_0)|
=|\iR^{\Atype}_\ast(w^\Atype_0)|
=2^{\lfloor \frac{n-1}{2}\rfloor \lfloor\frac{n}{2}\rfloor}g^{\nu(n-1)}
=f^{(\lambda,\mu)}$
for $\lambda=\delta(\lfloor \frac{n-1}{2}\rfloor)$ and $\mu=\delta(\lceil \frac{n-1}{2}\rceil)$.

\item[(b)]
$|\iR^{\Atype}_\fpf(w^\Atype_0)|
= 2^{ (\frac{n}{2}-1)^2}g^{\nu(n-2)}
=f^{(\lambda,\lambda)}$ for $\lambda = \delta(\frac{n}{2}-1)$ when $n$ is even.

\item[(c)] $|\iR^{\Btype}(w^{\Btype}_0)|=f^{\delta(n)}$.

\item[(d)]
$|\iR^{\Btype}_\fpf(w^{\Btype}_0)|= f^{\delta(n)\ominus \left\lceil n/2\right\rceil} = |\cR^\Atype(\sigma_{n+1})|$
for $\sigma_n := w^\Atype_0\cdot (1,2,3,\dots,\lfloor \frac{n}{2}\rfloor +1) \in S_n$.

\item[(e)] $|\iR^{\Btype}_\fpf(v^{\Btype}_0)|= f^{\delta(n-1)} = |\cR^\Atype(w^\Atype_0)|$.
\eei
 \end{corollary}
 
Note that the type B results here also cover type C as 
$\iR^{\Btype}(w)=\iR^{\Ctype}(w)$ and $\iR_\fpf^{\Btype}(w)=\iR_\fpf^{\Ctype}(w)$.
 \begin{proof}
 The first tableau expressions in each part  are 
 immediate from \eqref{sqf-eq3} given \eqref{sqf-eq0}, Theorem~\ref{alt-thm2}, and Corollary~\ref{v-cor}.
 The rest of (a) and (b)
 is included in \cite[Thm.~1.4]{HMP1} (while part (c) is \cite[Thm.~1.2]{MP2019}). For part (d), we have  $|\cR^\Atype(\sigma_{n+1})| = f^{\delta(n)\ominus \left\lceil n/2\right\rceil}$  by \cite[Thm.~4.1]{Stanley}
 as $\sigma_{n+1}$ is dominant of shape $(\delta(n)\ominus \left\lceil n/2\right\rceil)^\top$. 
 Finally, in part (e) we have 
$ |\cR^\Atype(w^\Atype_0)|=f^{\delta(n-1)}$  by \cite{Stanley}.
 \end{proof}
 
 There are similar counting 
 formulas in type D involving ``flattened'' involution words,
 which are defined in the same way as the
 \defn{flattened reduced words} considered in \cite[\S3]{billey-haiman}.
 Specifically, if $a$ is a reduced word for an element of $\altD_n$,
 viewed as a tuple of integers in $\{-1,1,2,\dots,n-1\}$,
 then let $\underline a$ be the tuple formed by replacing every instance of $-1$ by $1$.
 For example, if $a=(-1,1,2,-1)$ then $\underline a = (1,1,2,1)$.
Let $\iRD_\theta(z) = \left\{\underline a : a \in \iR_\theta^\Dtype(z)\right\}$
for $\theta \in \{\id,\diamond,\fpf\}$
and $z \in \altD_n$.
 
 A \defn{positive 2-cycle} of a signed involution $z \in \I(\altB_n)$ 
 is a pair $(i,j) \in [n]\times [n]$ with $i<j=z(i)$.
 The following result is an involution word version
 of \cite[Prop.~3.7]{billey-haiman}. The idea of the proof is similar,
 but will require a small technical digression.
 
 \begin{proposition}\label{d-prop1}
 Suppose $z\in \I(\altD_n)$ has no positive 2-cycles.
Choose any
$
b\in
\iRD(z)
$.
Then
\[
\#\left\{
 a\in\iR^\Dtype(z):
\underline a= b
\right\}
=
2^{o( b)-\ell_0(z)/2}.
\]
\end{proposition}

We need a few lemmas to prove this statement.
Given integers $1\leq i<j \leq n$, we refer to $t^+_{ij}  :=(i,j)(-i,-j) \in \altD_n$ as a \defn{positive cycle}, to $t^-_{ij} := (i,-j)(-i,j)\in\altD_n$ as a \defn{negative cycle}, and to $d_{ij} := (i,-i)(j,-j) \in \altD_n$ as a \defn{double negation}. We define the \defn{support} of these elements
to be the set $\{i,j\}$,
while the support of $1 \in \altD_n$ is the empty set. Each involution $z \in \I(\altD_n)$ can be expressed as a product of these three types of elements with pairwise disjoint supports, though this product is not necessarily unique.
For $q \in [n-1]$, write $i' = t_q(i)$ and $j'=t_q(j)$ and let 
\be
\emptyset \odot \pm q = \emptyset
\qquand 1 \odot \pm q = t_{\pm q} := t^{\pm}_{q,q+1},
\ee
where
$\emptyset$ is a distinguished null element that is not in $\altD_n$,
along with 
\be\label{ttd-eq}
\ba
t^\pm_{ij} \odot q &= \begin{cases} 
t^\pm_{i'j'}= t_q t^\pm_{ij} t_q  &\text{if }|\{i,j\}\cap \{q,q+1\}| = 1 \\
\emptyset  &\text{if $\{i,j\}= \{q,q+1\}$ and $\pm = +$} \\
d_{ij} =t^-_{ij} t_q=t_q t^-_{ij} &\text{if $\{i,j\}= \{q,q+1\}$ and $\pm = -$} \\
 t^\pm_{ij}= t_q t^\pm_{ij} t_q  &\text{otherwise},
\end{cases}
\\[-12pt]\\
t^\pm_{ij} \odot {-q} &= \begin{cases} 
t^\mp_{i'j'} = t_{-q} t^\pm_{ij} t_{-q} &\text{if }|\{i,j\}\cap \{q,q+1\}| = 1 \\
d_{ij}=t^+_{ij} t_{-q}=t_{-q}t^+_{ij}  &\text{if $\{i,j\}= \{q,q+1\}$ and $\pm = +$} \\
\emptyset  &\text{if $\{i,j\}= \{q,q+1\}$ and $\pm = -$} \\
t^\pm_{ij}= t_{-q} t^\pm_{ij} t_{-q} &\text{otherwise},
\end{cases}
\\[-12pt]\\
d_{ij}\odot \pm q &= \begin{cases}  
\emptyset &\text{if }\{i,j\}= \{q,q+1\} \\
d_{i'j'}=  t_{\pm q} d_{ij} t_{\pm q}&\text{otherwise}.
\end{cases}
\ea
\ee
We will only need to consider the formulas for $1 \odot -q$, $t^\pm_{ij}\odot -q$, and $d_{ij}\odot -q$ when $q=1$.

Now fix $z \in \I(\altD_n)$ 
and a sequence $a=(a_1,a_2,\dots,a_k)\in \{-1,1,2,\dots,n-1\}^k$.
Let 
\be\label{z-ltimes-eq} z_0 = 1\quand z_{j} = \begin{cases} z_{j-1} t_{a_j} &\text{if }z_{j-1}t_{a_j} = t_{a_j} z_{j-1} \\
t_{a_j} z_{j-1} t_{a_j} &\text{otherwise}\end{cases}
\quad\text{for $j=1,2,\dots,k$.}
\ee
Define $C(a)$ to be the set of indices $i \in [k]$ 
 such that $|a_i|$ and $|a_i|+1$ are fixed by $z_{i-1}$.
For each $i \in C(a)$, we form the corresponding 
\defn{cycle trajectory} of $a$ as the sequence 
\[
(\sigma_{1}(a,i),\dots,\sigma_{k}(a,i)) := (\underbrace{1,\  1,\ \dots,\  1}_{i-1\text{ terms}},\  1\odot a_{i},\ \  1\odot a_i \odot a_{i+1}, \ \ \dots,\ \  1\odot a_i \odot a_{i+1}
\odot \cdots \odot a_k),
\]
where $1\odot a_i \odot a_{i+1}
\odot \cdots \odot a_j$ is an abbreviation for $(\cdots ((1\odot a_i) \odot a_{i+1})
\odot \cdots)\odot a_j$. Notice that this element is either a positive or negative cycle, a double negation, or the null element $\emptyset$.
For $i \in [k]\setminus C(a)$, we also define 
$
\sigma_{j}(a,i)=1$ for all $j \in [k]$.

Let $\ellinv^\Dtype(z)$ be the common length of all elements of  $\iR^\Dtype(z)$.
Then define the word $a$ to be \defn{quasi-reduced}
if $\sigma_k(a,i)\neq \emptyset$ for all $i \in [k]$ and there
is no $j \in [k]$ such that both $|a_j|$ and $|a_j|+1$ are negated points of $z_{j-1}$.

\begin{lemma}\label{flat-lem1}
Relative to the preceding setup, the following properties hold:
\bei
\item[(a)] If $a$ is quasi-reduced, then for each $j \in [k]$
 the elements $\sigma_j(a,1),\sigma_j(a,2),\dots,\sigma_j(a,k) \in \altD_n$  have pairwise disjoint supports, and their commuting product is  $z_j  \in \I(\altD_n)$.

\item[(b)]  $a\in \iR^\Dtype(z)$ if and only if $a$ is quasi-reduced with length
  $k=\ellinv^\Dtype(z)$ and $z=\prod_{i \in [k]} \sigma_k(a,i)$.
\eei
\end{lemma}

\begin{proof}
We prove part (a) by induction on $j$.
There is nothing to show when $k=0$.
Assume that $k>0$ and $a$ is quasi-reduced. Then we must have $\sigma_j(a,i)\neq \emptyset$ for all $i,j \in [k]$.
Fix $j \in [k]$, define $\sigma_0(a,i) = 1$, and 
suppose $\sigma_{j-1}(a,1),\sigma_{j-1}(a,2),\dots,\sigma_{j-1}(a,k) $  have pairwise disjoint supports and product  $z_{j-1}$.

If $z_{j-1}$ commutes with $t_{a_j}$, then $\{|a_j|,|a_j|+1\}$ is the support of some $\sigma_{j-1}(a,i)$
or disjoint from the support of  $\sigma_{j-1}(a,i)$ for all $i \in [k]$.
In the first case,  $1\neq \sigma_{j-1}(a,i) \in \altD_n$
and we have
\[
\sigma_j(a,i) = \sigma_{j-1}(a,i) \odot a_j = \sigma_{j-1}(a,i) t_{a_j}\quand
\sigma_{j}(a,h)= \sigma_{j-1}(a,h)\text{ for all }h \in [k]\setminus\{i\}.
\]
Then the support of $\sigma_j(a,h)$ is the same as $\sigma_{j-1}(a,h)$ for all $h \in[k]$, and the product of these elements is $z_{j-1}t_{a_j} = z_j$.
In the second case, $\sigma_{j-1}(a,j)=1\in \altD_n$ by definition and we have
\[
\sigma_j(a,j) = 1 \odot a_j =   t_{a_j}\quand
\sigma_{j}(a,h)= \sigma_{j-1}(a,h)\text{ for all }h \in [k]\setminus\{j\}.
\]
Here, $\sigma_j(a,1),\sigma_j(a,2),\dots,\sigma_j(a,k)$ again have pairwise disjoint supports and product $z_{j-1}t_{a_j} = z_j$.

Alternatively, if $z_{j-1}$ does not commute with $t_{a_j}$, then $\{|a_j|,|a_j|+1\}$ intersects the support of each $\sigma_{j-1}(a,i)$ in at most one point, 
so $\sigma_j(a,i) = t_{a_j} \sigma_{j-1}(a,i) t_{a_j}$ for all $i \in [k]$.
These elements then also have pairwise disjoint supports and product $t_{a_j} z_{j-1} t_{a_j} = z_j$.
This proves part (a) by induction.

Now suppose $a  \in \iR^\Dtype(z)$. Then $k=\ellinv^\Dtype(z)$   by definition, and we have $z_k = z$ and $\ell^\Dtype(z_{j-1}) <\ell^\Dtype(z_{j-1}t_{a_j})$ for all $j \in [k]$ by \cite[Cors.~2.5 and 2.6]{HMP2}. The length condition implies (e.g., via \cite[Eq.~(3.9)]{M2025}) that
there
is no $j \in [k]$ such that both $|a_j|$ and $|a_j|+1$ are negated points of $z_{j-1}$.
In turn,
if $j \in [k]$ is the first index where $\sigma_j(a,i) =\emptyset$ for some $i \in [k]$, then $t_{a_j}$ must commute with 
\[z_{j-1} = \sigma_{j-1}(a,1) \sigma_{j-1}(a,2)\cdots  \sigma_{j-1}(a,k),\]
so by \eqref{ttd-eq} either $z_{j-1}(a_j) > z_{j-1}(a_j+1)$ when $a_j \in [n-1]$ or $z_{j-1}(1) + z_{j-1}(2)<0$ when $a_j=-1$.
This would contradict the fact that $z_j=z_{j-1}t_{a_j}$ exceeds $z_{j-1}$ in length \cite[Eq.~(3.9)]{M2025}. Hence no such $j$ can exist, 
so $a$ is quasi-reduced,
and by part (a) we have $z=z_k = \prod_{i \in [k]}\sigma_k(a,i)$.

Conversely, if the conditions in part (b) hold then it follows from part (a) that $z=z_k$, so $a  \in \iR^\Dtype(z)$ again follows from \cite[Cors.~2.5 and 2.6]{HMP2}.
\end{proof}

Now assume $a$ is quasi-reduced.
For each $j \in [k]$ with $a_j \neq \pm 1$ set $\tilde a_j = a_j$ and $x_j=0$. For each $j \in [k]$ with $a_j = \pm 1$ set $\tilde a_j =(-1)^{x_j} a_j$ where $x_j \in \{0,1\}=\FF_2$ is arbitrary.
We consider the word \[\tilde a=(\tilde a_1,\tilde a_2,\dots,\tilde a_k).\]
For each $i \in C(a)$,
let $m(a,i)$ be the first index $j \in [k]$ where $\sigma_j(a,i)$ is a double negation, or set $m(a,i)=k+1$ if no such $j$ exists.
Notice that $\sigma_j(a,i)$ is $1$ for $1\leq j <i$, a cycle for $i\leq j <m(a,i)$, and a double negation for $m(a,i)\leq j \leq k$.
Let $J(a,i)$ be the set of indices $j \in[k]$
such that 
\[ i \leq j\leq m(a,i),\quad a_j=\pm1,\quand \text{$\sigma_j(a,i)$ has support intersecting $\{1,2\}$.}\] Notice that if $a_j=\pm 1$ for some $m(a,i) < j \leq k$ then $\sigma_{j-1}(a,i) \odot a_j = \sigma_{j-1}(a,i) \odot -a_j  $.

\begin{lemma}\label{linsys-lem}
If $a \in \iR^\Dtype(z)$, then  $\tilde a \in \iR^\Dtype(z)$ if and only if $\sum_{j \in J(a,i)} x_j=0 \in \FF_2$ for all $i \in C(a)$.
\end{lemma}

  \begin{proof}
Assume $a \in \iR^\Dtype(z)$.
Let $l \in[k+1]$ be maximal such that $\sigma_j(\tilde a,i)\neq \emptyset$ for all $(i,j)\in [k]\times [l-1]$. Then for all $(i,j) \in [k]\times [l-1]$,
it follows by induction using 
\eqref{ttd-eq} that $\sigma_j(\tilde a,i)$ only differs from $\sigma_j(a,i)$  when the two are cycles of opposite sign, which occurs 
precisely when $\sum_{h \in J(a,i)\cap[j]}x_h\neq 0 \in \FF_2$.
If $l\leq k$ and $i \in C(a)$ is an index such that $\sigma_l(\tilde a,i)=\emptyset$, then by considering the formulas in \eqref{ttd-eq}, one sees that 
 we must have $l =m(a,i)$ and $\sum_{h \in J(a,i)\cap[l-1]}x_h\neq x_l \in \FF_2$. Since in this case $J(a,i)\subseteq [l]$ and $x_l=0$ if $l \notin J(a,i)$, 
it would follow that $\sum_{j \in J(a,i)} x_j\neq 0 \in \FF_2$.

Alternatively, if $l=k+1$, then $\sigma_k(\tilde a,1)$, $\sigma_k(\tilde a,2)$, \dots, $\sigma_k(\tilde a,k)$ are all elements of $\altD_n$ with pairwise disjoint supports. Therefore, 
by the reasoning in the previous paragraph,
we must have  
$\sum_{j \in J(a,i)} x_j= 0 \in \FF_2$ for each $i \in C(a)$ with $m(a,i) \leq k$. 
Moreover, 
the product $\prod_{i \in[k]} \sigma_k(\tilde a,i)$ is equal to $z$ precisely when each $\sigma_k(\tilde a,i)$ that  gives a cycle has the same sign as $\sigma_k(a,i)$. This occurs 
if and only if $\sum_{j \in J(a,i)} x_j= 0 \in \FF_2$ for each $i \in C(a)$ with $m(a,i) = k+1$.

Thus, either $\tilde a$ fails to be quasi-reduced and 
$\sum_{j \in J(a,i)} x_j\neq 0 \in \FF_2$ for some $i \in C(a)$,
or $\sigma_k(\tilde a,i)\neq \emptyset$ for all $i \in C(a)$,
and in the latter case we have $z=\prod_{i \in[k]} \sigma_k(\tilde a,i)$
if and only if $\sum_{j \in J(a,i)} x_j= 0 \in \FF_2$ for all $i \in C(a)$.
Since replacing $a$ by $\tilde a$ 
does not change the negated points of any $z_j$ when $\sigma_k(\tilde a,i)\neq \emptyset$ for all $i\in[k]$,
we conclude that  $\sum_{j \in J(a,i)} x_j= 0 \in \FF_2$ for all $i \in C(a)$
if and only if $\tilde a$ is quasi-reduced with
$ \prod_{i \in[k]} \sigma_k(\tilde a,i)=z$. These conditions, finally, are equivalent to $\tilde a \in \iR^\Dtype(z)$ by Lemma~\ref{flat-lem1}(b) 
as $k = \ellinv^\Dtype(z)$.
 \end{proof} 
 
 \begin{proof}[Proof of Proposition~\ref{d-prop1}]
Choose $a=(a_1,a_2,\dots,a_k) \in\iR^\Dtype(z)$ with $\underline a = b$.
Then we have $z = \prod_{i \in C(a)} \sigma_k(a,i)$ by Lemma~\ref{flat-lem1}.
Since the elements $\sigma_k(a,i)$ for $i \in C(a)$ are each positive or negative cycles or double negations with pairwise disjoint supports, it follows that \[|C(a)| = \tfrac{1}{2}\neg(z) + \# \{ i \in [n] : i < -z(i)\}+\# \{ i \in [n] : i<z(i)\} .\]
As we assume that $z$ has no positive 2-cycles, the last term in this sum is zero and the total sum is $|C(a)|=\frac{1}{2}\ell_0(z)$.
For the same reason, the set $J(a,i)$ must be nonempty for each $i \in C(a)$, so the homogeneous linear system in Lemma~\ref{linsys-lem}
has $\frac{1}{2}\ell_0(z)$ nontrivial equations in $o(a)=o(b)$ variables.

We claim that the coefficient matrix of this linear system has 
linearly independent rows over $\FF_2$.
This holds as we cannot have $\min J(a,i_1) = \min J(a,i_2)$
for distinct $i_1,i_2 \in C(a)$. Indeed, if $j$ were this common minimum,
then the disjoint supports of $\sigma_{j-1}(a,i_1)$ and $\sigma_{j-1}(a,i_2)$
would each intersect $\{1,2\}$, so without
loss of generality one can assume the support of $\sigma_{j-1}(a,i_1)$ contains $1$ but not $2$. But the first nonempty support of $\sigma_{h}(a,i_1)$ for $h \in [k]$
must have the form $\{q,q+1\}$, which is impossible  in view of \eqref{ttd-eq}
if $J(a,i_1)$ has no values less than $j$.
We conclude that the relevant coefficient matrix has a nonzero $|C(a)|\times |C(a)|$ minor, so has  rank $|C(a)| = \frac{1}{2}\ell_0(z)$.
Lemma~\ref{linsys-lem} and the rank--nullity theorem 
therefore give $\#\{
 \tilde a\in\iR^\Dtype(z):
\underline {\tilde a}= \underline a
\}
=2^{o(a)-|C(a)|}=
2^{o( b)-\ell_0(z)/2}$.
 \end{proof}

The $\diamond$-twisted version of Proposition~\ref{d-prop1}
 follows by a simpler proof.
 
 \begin{proposition}\label{d-prop2}
  Suppose $z\in \I_\diamond(\altD_n)$ 
and $t_0z$ has no positive 2-cycles.
Fix
$
b\in
\iRD_\diamond(z)
$.
Then
\[
\#\left\{
 a\in\iR^\Dtype_\diamond(z):
\underline a= b
\right\}
=
2^{o( b)-(\ell_0(t_0z)-1)/2}.
\]
\end{proposition}

 \begin{proof}
Let $1^\vee = \bar 123\cdots n\,\overline{n+1} \in \altD_{n+1}$.
Also let $z^\vee \in \I(\altD_{n+1})$ be the involution that maps 
$i \in[n]$ to $t_0z(i)$ while negating $n+1$.
Then \cite[Lem.~8.25]{M2025} implies that
\[\textstyle
\iR^\Dtype_\diamond(z) = \iR^\Dtype(1^\vee,z^\vee) := \bigsqcup_{w \in \cV^\Dtype(1^\vee,z^\vee)} \cR^\Dtype(w^{-1})
\]
since no words in the right hand set may have any letters equal to $n$ in view of the Demazure conjugation formulas in \cite[\S3.1]{M2025}.
Let $p = (-1,1,2,3,\dots,n) \in  \iR^\Dtype(1^\vee)$
and choose any $a \in  \iR^\Dtype_\diamond(z)$ with $\underline a=b$. Then the concatenation $pa$ is in $\iR^\Dtype(z^\vee)$ and $z^\vee$ has no positive 2-cycles. Proposition~\ref{d-prop1}
therefore implies that the set 
\[ X := \left\{ c \in  \iR^{\Dtype}(z^\vee) : \underline c = \underline{p}b \right\}
\]
has size $|X| = 2^{o(pb)-\ell_0(z^\vee)/2} = 2^{2+o(b)-(\ell_0(t_0 z) + 1)/2}=2^{o(b)-(\ell_0(t_0z)-1)/2+1}$. Each  $c\in  \iR^{\Dtype}(z^\vee)$ with $\underline c = \underline{p}b$ must begin with $(-1,1,2,3,\dots,n)$ or $(1,-1,2,3,\dots,n)$. Deleting these prefixes defines a 2-to-1
map $X\to \left\{ c \in  \iR_\diamond^{\Dtype}(z) : \underline c = b\right\}$, so the latter set has size $\frac{1}{2}|X|=2^{o(b)-(\ell_0(t_0z)-1)/2}$.
 \end{proof}

Finally, we record a fixed-point-free analogue of the preceding identities.

\begin{proposition}\label{d-prop3}
Suppose $z\in \Jfpf(\altD_n)$ is such that
$
 (t_0)^n z \in \I(\altB_n)
$ has no 
positive 2-cycles
 $(i,j)$ with $1<i<j\leq n$.
Choose any $b\in\iRD_\fpf(z)$. Then
$
\#\left\{ a\in\iR^\Dtype_\fpf(z):
      \underline a= b\right\}
=
2^{o( b)-\lfloor(n-1)/2\rfloor}.
$
\end{proposition}

 \begin{proof}
Our argument is   similar to the proof of Proposition~\ref{d-prop2}.
When $n$ is even, let $\theta=\id$ and $p=(1,3,5,\dots,n-1)$,
and when $n$ is odd, let $\theta=\diamond$ and $p=(2,4,6,\dots,n-1)$.
Then $p \in \iR^\Dtype_\theta(1_\fpf^\Dtype)$ so $pa \in  \iR^\Dtype_\theta(z)$ whenever $a \in  \iR^\Dtype_\fpf(z)$.
Consider the sets 
\[ X := \left\{ a \in  \iR^{\Dtype}_\theta(z) : \underline a = \underline{p}b\right\}\quand
Y := \left\{ a \in  \iR^{\Dtype}_\theta(z^\diamond) : \underline a = \underline{p}b\right\}.
\]
Interchanging $1$ and $-1$ defines a bijection between these sets, so $|X|=|Y|$. We claim that every element of $X$
begins with $p$. This is clear when $n$ is odd. For even $n$,  the only other prefix is $(-1,3,5,\dots,n-1)$, and if any $a \in 
\iR^{\Dtype}(z)$ began with this word then $z$ would be conjugate to $(1_\fpf^\Dtype)^\diamond$ in $\altD_n$ since $\neg(z)=0$,
which is impossible since $\ell_0(z)\equiv 0 \modu 4)$ by Proposition~\ref{fpf-prop}.

Deleting $p$ is therefore a bijection   $X\to\left\{ a\in\iR^\Dtype_\fpf(z):
      \underline a= b\right\}$.
      If $n$ is even then either  $z$ or $z^\diamond$ has no positive 2-cycles. In these cases, one respectively has  
      $\ell_0(z) = n$ or $\ell_0(z^\diamond)=n$ and 
      Proposition~\ref{d-prop1} 
      implies directly that either 
     $ |X|$ or $|Y|$ is $ 2^{o(pb)-n/2} =  2 ^{o(b) - (n/2-1)}$.
      Similarly, if  $n$ is odd then either  $t_0z$ or $zt_0$ has no positive 2-cycles, in which case  
      $\ell_0(t_0z) = n$ or $\ell_0(zt_0)=n$ and 
      Proposition~\ref{d-prop2} 
      implies directly that  
     $ |X|$ or $|Y|$ is $ 2^{o(pb)-(n-1)/2} =  2 ^{o(b) - (n-1)/2}$.
Combining these calculations gives
$
\#\left\{ a\in\iR^\Dtype_\fpf(z):
      \underline a= b\right\}
=|X|=|Y|=
2^{o( b)-\lfloor(n-1)/2\rfloor}.
$
 \end{proof}
 
 Our main application of these propositions is the following theorem counting $ \iRD_\theta(z)$.
 
 \begin{theorem}\label{flat-thm}
 Suppose $\theta \in \{\id,\diamond,\fpf\}$ and $\zVex \in \I_\theta(\altD_n)$ is $(\Dtype,\theta)$-vexillary. 
 \bei
 \item[(a)] If $\theta \in \{\id,\diamond\}$ then $|\iRD_\theta(\zVex)| = f^\lambda$ for $\lambda = \part_\theta^{\Dtype}(\zVex)$.
 
 \item[(b)] If $\theta=\fpf$ then $|\iRD_\fpf(\zVex)| = 2^{-\ell(\mu)} g^{(\lambda,\mu)}$ for $\lambda = \part_\fpf^{\Dtype,+}(\zVex)$ and $\mu = \part_\fpf^{\Dtype,-}(\zVex)$.

 \eei
 \end{theorem}
 
 \begin{proof}
 Suppose $\theta\in\{\id,\diamond\}$. 
 Define $\tilde z$ to be $\zVex$ when $\theta=\id$ or $t_0 \zVex$ when $\theta=\diamond$. Then $\tilde z$ or $\tilde z^\diamond$ is a vexillary signed involution by Definition~\ref{vex-def}.
  As $|\iRD_\theta(\zVex)|=|\iRD_\theta(\zVex^\diamond)|$
 and 
$ \part_\theta^{\Dtype}(\zVex)=\part_\theta^{\Dtype}(\zVex^\diamond)$
we may assume that $\tilde z$ is vexillary.
Then $\tilde z$ has no positive 2-cycles, and we have
$e_\id(\zVex):=e(\zVex)=\tfrac{1}{2}\ell_0(\zVex)$ when $\theta=\id$ 
and $e_\diamond(\zVex)=\tfrac{1}{2}(\ell_0(t_0\zVex)-1)$ when $\theta=\diamond$.

Theorem~\ref{vex-thm}
implies that $\iF^{\Dtype,\theta}_{\zVex} = 2^{-e_\theta(\zVex)} S_\lambda$
for $\lambda = \part_\theta^{\Dtype}(\zVex)$. 
Since $o(a) = o(\underline a)$ for any word $a$,
 taking $\sqf$ of both sides and applying \eqref{sqf-eq0} and Propositions~\ref{d-prop1} and \ref{d-prop2} gives
\[
\ba
2^{|\lambda|-e_\theta(\zVex)} f^\lambda
& =\textstyle \sum_{a\in \iR_\theta^{\Dtype}(\zVex)} 2^{|\lambda|-o(a)}
\\&=\textstyle
 \sum_{b\in \iRD_\theta(\zVex)} 2^{|\lambda|-o(b)} \cdot 2^{o(b)-e_\theta(\zVex)}
 =2^{|\lambda|-e_\theta(\zVex)} |\iRD_\theta(\zVex)|.
 \ea
\]
Cancelling the powers of 2 gives part (a).

For part (b), assume $\theta=\fpf$ and redefine $\tilde z = (t_0)^n\zVex$.
Then $\tilde z$ or $\tilde z^\diamond$ is again vexillary by Definition~\ref{vex-def}.
If $\tilde z$ has any positive 2-cycles
then $\tilde z^\diamond$ must have no such cycles, since in this case 
$\tilde z^\diamond$ must be vexillary as $\tilde z$ is not.
It follows that  $\tilde z$ has no positive 2-cycles $(i,j)$ with $1<i<j\leq n$ as such 2-cycles are shared by $\tilde z^\diamond$.

Theorem~\ref{vex-thm}
implies that $\iF^{\Dtype,\theta}_{\zVex} = P_\lambda P_\mu$
for $\lambda = \part_\fpf^{\Dtype,+}(\zVex)$ and $\mu = \part_\fpf^{\Dtype,-}(\zVex)$. Taking the square-free term  of both sides and applying \eqref{sqf-eq0} and Proposition~\ref{d-prop3} (which is valid by the observations in the preceding paragraph) therefore gives
\[
\ba
2^{|\lambda|+|\mu|-\ell(\lambda)-\ell(\mu)}g^{(\lambda,\mu)}
& =\textstyle \sum_{a\in \iR_\fpf^{\Dtype}(\zVex)} 2^{|\lambda|+|\mu|-o(a)}
\\&=\textstyle
 \sum_{b\in \iRD_\fpf(\zVex)} 2^{|\lambda|+|\mu|-o(b)} \cdot 2^{o(b)-\lfloor (n-1)/2\rfloor}
 =2^{|\lambda|+|\mu|-\lfloor (n-1)/2\rfloor} |\iRD_\fpf(\zVex)|.
 \ea
\]
It remains only to check that $\ell(\lambda) = \lfloor (n-1)/2\rfloor$. Since $\ell(\lambda)$ is the number of nonzero elements of $O(\tilde z) - 1$, which is exactly $\# \{ i \in [n] : i>1\text{ and }\tilde z(i)\leq -i\}$,
this identity follows from the fact that $\zVex \in \Jfpf(\altD_n)$
and $\tilde z$ has no positive 2-cycles except possibly one of the form $(1,j)$.
 \end{proof}
 
 \begin{theorem}\label{size-cor2}
 The sizes of $\iRD_\theta(z)$ for $z = w^\Dtype_0 \in \altD_n$ have the following formulas:
\[
|\iRD(w^\Dtype_0)| = f^{\delta(n)\ominus \left\lceil n/2\right\rceil},
\qquad
|\iRD_\diamond(w^\Dtype_0)| = f^{\delta(n)\ominus \left\lceil (n+1)/2\right\rceil},
\qquand
|\iRD_\fpf(w^\Dtype_0)| = f^{\delta(n-1)}.
\]
  \end{theorem}

  \begin{proof}
  The first two identities follow from Theorem~\ref{flat-thm}
  using the computation of $ \part_\theta^{\Dtype}(w^\Dtype_0)$
  for $\theta \in \{\id,\diamond\}$ in Example~\ref{sharp-flat-ex}
  (and the fact that $f^\lambda = f^{\lambda^\top}$).

We cannot immediately deduce the third from Theorem~\ref{flat-thm}
since if $n\geq 2$ then
$w^\Dtype_0 \notin \Jfpf(\altD_n)$ is not $(\Dtype,\fpf)$-vexillary.
Instead, first suppose $n$ is even. 
Let $p=(1,3,5,\dots,n-1)$ and choose any $a \in \iR_\fpf^{\Dtype}(w^\Dtype_0)$. Then the concatenation $pa $ is in $ \iR^{\Dtype}(w^\Dtype_0)$ and Proposition~\ref{d-prop1} implies that the set 
\[ X := \left\{ b \in  \iR^{\Dtype}(w^\Dtype_0) : \underline b = \underline{pa}\right\}
\quad\text{has size}\quad |X| = 2^{o(pa)-\ell_0(w^\Dtype_0)/2} = 2^{1+o(a)-n/2}.\]
Each element of   $X $ must begin with $(1,3,5,\dots,n-1)$ or $(-1,3,5,\dots,n-1)$. In fact, this alternative divides $X$ into subsets of equal cardinality, since 
 $w^\Dtype_0$ is fixed by $\diamond$ so interchanging $-1$ and $1$
defines an involution of $X$ with no fixed points. 
On the other hand, deleting $(1,3,5,\dots,n-1)$ gives a bijection from the set of elements of $X$ that begin with this prefix to 
$ \left\{ b \in  \iR_\fpf^{\Dtype}(w^\Dtype_0) : \underline b = \underline{a}\right\}$. The latter set must therefore have 
size $\frac{1}{2}|X| = 2^{o(a)-n/2}$.
Given this fact and the identity $\iF^{\Dtype,\fpf}_{w^\Dtype_0}=2^{-n/2}S_{\delta(n-1)}$ from Theorem~\ref{alt-thm2},
we obtain 
$|\iRD_\fpf(w^\Dtype_0)| = f^{\delta(n-1)}$
in the usual way by taking square-free terms and using
 \eqref{sqf-eq0} and \eqref{bd-sqf-inv-stan-eq}.

Finally, suppose  $n$ is odd.
Let $q=(2,4,6,\dots,n-1)$ and choose any $a \in \iR_\fpf^{\Dtype}(w^\Dtype_0)$. Then the concatenation $qa $ is in $ \iR_\diamond^{\Dtype}(w^\Dtype_0)$ and Proposition~\ref{d-prop2} implies that the set 
\[ Y := \left\{ b \in  \iR_\diamond^{\Dtype}(w^\Dtype_0) : \underline b = \underline{qa}\right\}
\quad\text{has size}\quad |Y| = 2^{o(qa)-(\ell_0(t_0 w^\Dtype_0)-1)/2} = 2^{o(a)-(n-1)/2}.\]
Now every element of $Y$ must begin with $(2,4,6,\dots,n-1)$ and deleting this prefix gives a bijection to $ \left\{ b \in  \iR_\fpf^{\Dtype}(w^\Dtype_0) : \underline b = \underline{a}\right\}$.
The latter set therefore has size  $2^{o(a)-(n-1)/2}$, and from 
Theorem~\ref{alt-thm2}
we have $\iF^{\Dtype,\fpf}_{w^\Dtype_0}=2^{-(n-1)/2}S_{\delta(n-1)}$. Taking square-free terms and using
 \eqref{sqf-eq0} and \eqref{bd-sqf-inv-stan-eq} again gives 
 the desired identity $|\iRD_\fpf(w^\Dtype_0)| = f^{\delta(n-1)}$.
  \end{proof}
  
  \begin{remark}
Since $f^{\lambda} =f^{\lambda^\top}$ and as
$\delta(n)\ominus \left\lceil n/2\right\rceil$ and 
$\delta(n)\ominus \left\lceil (n+1)/2\right\rceil$
have transposes
\[
(n - 1, n - 2, \dots , \lfloor \tfrac{n}{2}\rfloor,  \lfloor \tfrac{n}{2}\rfloor, \dots , 2, 1)
\quand (n - 1, n - 2, \dots , \lceil \tfrac{n}{2}\rceil-1, \lceil \tfrac{n}{2}\rceil-1, \dots, 2, 1),\]
respectively,
the first two identities in Theorem~\ref{size-cor2}
confirm \cite[Conj.~6.2]{MP2019}.
\end{remark}


\begin{thebibliography}{99}
 
\bibitem{AndersonFulton} 
D. Anderson and W. Fulton, Vexillary signed permutations revisited, \emph{Algebr. Comb.} \textbf{3} (2020), no. 5, 1041--1057.

%\bibitem{BilleyTransitions} S. Billey, Transition equations for isotropic flag manifolds, \emph{Discrete Math.} \textbf{193} (1998), 69--84.
%


\bibitem{billey-haiman} S. Billey and M. Haiman, Schubert polynomials for the classical groups, \emph{J. Amer. Math. Soc.} \textbf{8} (1995), 443--482.

\bibitem{Brion2001} M. Brion, On orbit closures of spherical subgroups in flag varieties, \emph{Comment. Math. Helv.} \textbf{76} (2001), no. 2, 263--299.


%\bibitem{Buch2002} A. S. Buch, A Littlewood-Richardson rule for the $K$-theory of Grassmannians, \emph{Acta Math.} \textbf{189} (2002), no. 1, 37--78.
%
%\bibitem{BKSTY} A. S. Buch, A. Kresch, M. Shimozono, H. Tamvakis, and A. Yong,
%Stable Grothendieck polynomials and $K$-theoretic factor sequences, 
%\emph{Math. Ann.} \textbf{340} (2) (2008), 359--382.
%
%

\bibitem{BurksPawlowski} B. Burks and B. Pawlowski, Reduced words for clans, 
\emph{Electron. J. Comb.}, \textbf{33} (2026), no. 2, \#P2.60.
%

\bibitem{CJW} M. B. Can, M. Joyce, and B. Wyser, Chains in Weak Order Posets Associated to Involutions, \emph{J. Combin. Theory Ser. A} \textbf{137} (2016), 207--225.

\bibitem{CFXY} Y. Chen, N. J. Y. Fan, R. Xiong, and M. Yao, 
Bumpless Pipe Dream Fragments -- Equivariant Geometry of Clans,
preprint (2025), {\tt arXiv:2511.00980}.

\bibitem{Dewitt} E. A. DeWitt, \emph{Identities Relating Schur s-Functions and Q-Functions}, PhD thesis, University of Michigan, 2012.

\bibitem{EG} P. Edelman and C. Greene, Balanced tableaux, \emph{Adv. Math.} \textbf{63} (1987), 42--99.


%\bibitem{FK1994}
%S. Fomin and A. Kirillov, Grothendieck polynomials and the Yang-Baxter equation, Proceedings of the
%Sixth Conference in Formal Power Series and Algebraic Combinatorics, DIMACS (1994), 183--190.
%

\bibitem{Fischer} I. Fischer, A bijective proof of the hook-length formula for shifted standard tableaux, preprint (2001), {\tt arXiv:math/0112261}.

\bibitem{FultonYoung} W. Fulton, \emph{Young Tableaux: with applications to representation theory and geometry},
London Mathematical Society Student Texts \textbf{35}, Cambridge University Press, 1997.

\bibitem{Fulton} W. Fulton, \emph{Intersection Theory},
Volume~2 of \emph{Ergebnisse der Mathematik und ihrer Grenzgebiete. 3. Folge. A Series of Modern Surveys in Mathematics},
Springer-Verlag, Berlin, 2nd edition, 1998.

\bibitem{FP} W. Fulton and P. Pragacz, \emph{Schubert Varieties and Degeneracy Loci}, Lecture Notes in Mathematics 1689, Springer-Verlag, Berlin, 1998.

\bibitem{Haiman} M. D. Haiman, Dual equivalence with applications, including a conjecture of Proctor, \emph{Discrete Math.} \textbf{99} (1992), 79--113.

%
%\bibitem{HKPWZZ} Z. Hamaker, A. Keilthy, R. Patrias, L. Webster, Y. Zhang, and S. Zhou,
%Shifted Hecke insertion and the $K$-theory of OG$(n,2n+1)$,
% \emph{J. Combin. Theory Ser. A} \textbf{151} (2017), 207--240.
% 

\bibitem{HM} Z. Hamaker and E. Marberg, Atoms for signed permutations, \emph{European J. Combin.}  \textbf{94} (2021), 103288.


 \bibitem{HMP1} Z. Hamaker, E. Marberg, and B. Pawlowski, Involution words: counting problems and connections to Schubert calculus for symmetric orbit closures, \emph{J. Combin. Theory Ser. A} \textbf{160} (2018), 217--260.
%

\bibitem{HMP2} Z. Hamaker, E. Marberg, and B. Pawlowski, Involution words II: braid relations and atomic structures, \emph{J. Algebr. Comb.} \textbf{45} (2017), 701--743.
%
% \bibitem{HMP3} Z. Hamaker, E. Marberg, and B. Pawlowski, Transition formulas for involution Schubert polynomials,  \emph{Selecta Math.} \textbf{24} (2018), 2991--3025.
%
\bibitem{HMP4} Z. Hamaker, E. Marberg, and B. Pawlowski, Schur $P$-positivity and involution Stanley symmetric functions, 
\emph{IMRN} (2019), no. 17, 5389--5440.
%
\bibitem{HMP5} Z. Hamaker, E. Marberg, and B. Pawlowski, Fixed-point-free involutions and Schur $P$-positivity, 
\emph{J. Combinatorics} \textbf{11} (2020), no. 1, 65--110.
%

\bibitem{HMP6} Z. Hamaker, E. Marberg, and B. Pawlowski, Involution pipe dreams,
\emph{Canad. J. Math.} \textbf{74} (2022), no. 5, 1310--1346.
%

\bibitem{HH} M. Hansson and A. Hultman, A word property for twisted involutions in Coxeter groups,
\emph{J. Combin. Theory Ser. A} \textbf{161} (2019), 220--235.

\bibitem{HuZhang1} J. Hu and J. Zhang, On involutions in symmetric groups and a conjecture of Lusztig, \emph{Adv. Math.} \textbf{287} (2016), 1--30.

\bibitem{HuZhang2} J. Hu and J. Zhang, On involutions in Weyl groups, \emph{J. Lie Theory} \textbf{27} (2017), 671?706.

\bibitem{H2} A. Hultman, The combinatorics of twisted involutions in Coxeter groups,
\emph{Trans. Amer. Math. Soc.} \textbf{359} (2007), 2787--2798.


%\bibitem{IkedaNaruse}
%{T. Ikeda and H. Naruse},
%{$K$-theoretic analogues of factorial Schur $P$- and $Q$-functions},
%\emph{Adv. Math.}
%\textbf{243} (2013),
%{22--66}.
%
%
%
%\bibitem{KM}
%A. Knutson and E. Miller, Gr\"obner geometry of Schubert polynomials,
%\emph{Annals of Math.} \textbf{161} (2005), 1245--1318.
%	
%\bibitem{LamShimozono} T. Lam and M. Shimozono, A Little bijection for affine Stanley symmetric
%functions, \emph{Seminaire Lotharingien de Combinatoire} \textbf{54A} (2006), B54Ai.
%

\bibitem{LLS} T. Lam, S. J. Lee, and M. Shimozono,
Back Stable Schubert Calculus, \emph{Compos. Math.} \textbf{157} (2021), no. 5, 883--962.

%\bibitem{Lascoux1990} 
%A. Lascoux, Anneau de Grothendieck de la vari\'et\'e de drapeaux, in: The Grothendieck Festschrift, Vol. III, Progress on Mathematics, Birkha\"user, Boston, 1990, pp. 1–34.
%
%\bibitem{Lascoux2000}
%A. Lascoux, 
%Transition on Grothendieck polynomials, 
%A. Kirillov, N. Liskova (Eds.), Proceedings of Nagoya Workshop on Physics and Combinatorics (2000), 
%World Scientific, Singapore, 2001, pp. 164--179.
%
%
%\bibitem{LS1983} A. Lascoux and M.-P. Sch\"utzenberger, Symmetry and flag manifolds, in: Invariant Theory,
%\emph{Lect. Notes in Math.} \textbf{996} (1983), 118--144.
%
%\bibitem{LS1985} A. Lascoux and M.-P. Sch\"utzenberger, Schubert polynomials and the
%Littlewood-Richardson rule, \emph{Lett. Math. Phys.} \textbf{10}  (1985), no. 2, 111--124.
%
%\bibitem{Lenart} 
%C. Lenart,
%A $K$-theory version of Monk's formula and some related multiplication formulas,
%\emph{J. Pure Appl. Alg.} \textbf{179} (2003), 137--158.

%
\bibitem{Macdonald} I. G. Macdonald, Symmetric Functions and Hall Polynomials, 2nd ed. Oxford University Press, New York, 1995.

\bibitem{Manivel} L. Manivel, \emph{Symmetric Functions, Schubert Polynomials, and Degeneracy Loci}, American Mathematical Society, 2001.
%
%
 
 \bibitem{MarSp} E. Marberg, A symplectic refinement of shifted Hecke insertion, \emph{J. Combin. Theory Ser. A} \textbf{173} (2020), 105216.

\bibitem{M2025} E. Marberg, Brion atoms for classical types, preprint (2025), {\tt arXiv:2512.19034v3}.

\bibitem{MP2019} E. Marberg and B. Pawlowski, Stanley symmetric functions for signed involutions, \emph{J. Combin. Theory Ser. A} \textbf{168} (2019), 288--317.

\bibitem{MP2020} E. Marberg and B. Pawlowski, $K$-theory formulas for orthogonal and symplectic orbit closures, \emph{Adv. Math.} \textbf{372} (2020), 107299.

%\bibitem{MP2021} E. Marberg and B. Pawlowski, On some properties of symplectic Grothendieck polynomials, \emph{J. Pure Appl. Algebra} \textbf{225} (2021), no. 1, 106463.
%
%
%
%
%
%

\bibitem{Okada}
S. Okada, Applications of Minor Summation Formulas to Rectangular-Shaped Representations of Classical Groups, \emph{J. Algebra} \textbf{205} (1998), no. 2, 337--367.

% \bibitem{PylPat} R. Patrias and P. Pylyavskyy,
% Combinatorics of $K$-theory via a $K$-theoretic Poirier-Reutenauer bialgebra,
% \emph{Discrete Math.} \textbf{339} (3) (2016), 1095--1115.
% 

\bibitem{Pawlowski} B. Pawlowski, Universal graph Schubert varieties, \emph{Transform. Groups} \textbf{26} (2021), 1417--1461.

\bibitem{PechenikWeigandt} O. Pechenik and A. Weigandt,
An Inverse Grassmannian Littlewood--Richardson Rule and Extensions,
\emph{Forum Math. Sigma} \textbf{12} (2024), Article e114. 
%	

\bibitem{RichSpring} R. W. Richardson and T. A. Springer, The Bruhat order on symmetric varieties,
\emph{Geom. Dedicata} \textbf{35} (1990), 389--436. 


\bibitem{Stanley} R. P. Stanley, On the number of reduced decompositions of elements of Coxeter groups, \emph{European J. Combin.} \textbf{5} (1984), 359--372.



\bibitem{WyserThesis} B. J. Wyser, \emph{Symmetric subgroup orbit closures on flag varieties: Their equivariant geometry,
combinatorics, and connections with degeneracy loci}, PhD thesis (2012), {\tt arXiv:1201.4397}.

\bibitem{Wyser2012} B. J. Wyser, $K$-orbits on $G/B$ and Schubert constants for pairs of signed shuffles in types C and D, \emph{J. Algebra} \textbf{364} (2012), 67--87.

\bibitem{Wy13} B. Wyser, $K$-orbit closures on $G/B$ as universal degeneracy loci for flagged vector bundles with symmetric or skew-symmetric bilinear form, \emph{Transform. Groups} \textbf{18} (2013), no. 2, 557--594.

\bibitem{Wyser2013} B. J. Wyser, Schubert calculus of Richardson varieties stable under spherical Levi subgroups, \emph{J. Algebraic Comb.} \textbf{38} (2013), no. 4, 829--850.

\bibitem{Wy16} B. J. Wyser, $K$-orbit closures on $G/B$ as universal degeneracy loci for flagged vector bundles splitting as direct sums, \emph{Geom. Dedicata} \textbf{181} (2016), 137--175.

\bibitem{WyserYong0} B. J. Wyser and A. Yong, Polynomials for $\text{GL}_p\times \text{GL}_q$ orbit closures in the flag variety,
\emph{Selecta Math.} \textbf{20} (2014), 1083--1110.

\bibitem{WyserYong} B. J. Wyser and A. Yong, Polynomials for symmetric orbit closures in the flag variety,  
\emph{Transform. Groups} \textbf{22} (2017), 267--290.

\end{thebibliography}
\end{document}